\documentclass[a4paper,10pt]{article}
\usepackage{cmap,needspace}
\usepackage[T1]{fontenc}
\usepackage{lmodern}
\usepackage[margin=25mm]{geometry}
\usepackage{amsmath,amssymb,amsthm,mathtools}
\numberwithin{equation}{section}
\usepackage{enumitem,etoolbox}
\usepackage{microtype}
\usepackage{xcolor}
\usepackage[pagebackref]{hyperref}
\allowdisplaybreaks[2]
\hypersetup{
 colorlinks=true,
 linkcolor=blue,
 citecolor=blue,
 urlcolor=blue,
 pdftitle={Synthetic Geometry of Measure-Valued Maps},
 pdfauthor={Bang-Xian Han},
 pdfkeywords={Measure-valued maps, curvature-dimension condition, isoperimetric profile, optimal transport, Brenier rearrangement, total variation, multi-bubble problem}
}
\renewcommand*{\backrefalt}[4]{%
 \ifcase #1\relax
 \or \unskip\nobreak\hspace{.4em}%
     \mbox{\footnotesize\textup{[p.~#2]}}%
 \else \unskip\nobreak\hspace{.4em}%
     {\footnotesize\textup{[cited on pp.~#2]}}%
 \fi}
\hypersetup{bookmarksdepth=2,bookmarksopen=true,bookmarksopenlevel=1}
\newtheorem{theorem}{Theorem}[section]
\newtheorem{proposition}[theorem]{Proposition}
\newtheorem{lemma}[theorem]{Lemma}
\newtheorem{corollary}[theorem]{Corollary}
\newtheorem{maintheorem}{Theorem}

\theoremstyle{definition}
\newtheorem{definition}[theorem]{Definition}
\theoremstyle{remark}
\newtheorem{remark}[theorem]{Remark}
\newtheorem{example}[theorem]{Example}
\theoremstyle{plain}

\newcommand{\Prof}{\mathcal{I}}
\newcommand{\R}{\mathbb R}
\newcommand{\E}{\mathbb E}
\newcommand{\one}{\mathbf 1}
\newcommand{\dist}{{\mathsf d}}
\newcommand{\mm}{{\mathfrak m}}
\newcommand{\dd}{\,\mathrm d}
\newcommand{\Var}{\operatorname{Var}}
\newcommand{\tr}{\operatorname{tr}}
\DeclareMathOperator{\Hess}{Hess}
\newcommand{\hs}[2]{\langle #1,#2\rangle_{\mathrm{HS}}}
\newcommand{\Id}{\operatorname{Id}}
\newcommand{\A}{\mathcal A}
\newcommand{\Sval}{\mathcal S}
\newcommand{\Diss}{\mathcal D}
\newcommand{\diff}{\mathrm d}
\newcommand{\BE}{\mathrm{BE}}
\newcommand{\RCD}{\mathrm{RCD}}
\newcommand{\Ch}{\mathrm{Ch}}
\newcommand{\CD}{\mathrm{CD}}
\newcommand{\CDmv}{\CD_{\mathrm{mv}}}
\newcommand{\Sp}{\mathbb S}
\newcommand{\supp}{\operatorname{supp}}
\newcommand{\eps}{\varepsilon}
\setlist[enumerate]{itemsep=3pt,topsep=4pt}

\title{\bfseries Synthetic Geometry of Measure-Valued Maps}
\author{Bang-Xian Han\thanks{School of Mathematics, Shandong University, Jinan 250100, China. Email: hanbx@sdu.edu.cn.}}
\date{}
\begin{document}
\maketitle

\setlength{\abovedisplayskip}{6.5pt plus 2pt minus 4pt}
\setlength{\belowdisplayskip}{6.5pt plus 2pt minus 4pt}
\begin{abstract}
We study a class of variational problems aimed at minimizing the total variation of maps with a given distribution.  To this end, we consider more general measure-valued maps with a prescribed average. Our approach is based on the interplay between the heat flow on the source metric measure space, and a convex energy on the target Wasserstein space. 

Taking the squared Wasserstein distance to a Gaussian or generalized Cauchy measure as the energy, we prove a sharp two-sided differential inequality for measure-valued maps on RCD spaces. The proof combines
second variations in optimal transport with the Bochner inequality on the source. Conversely, the normalized inequality on two-point distributions alone determines the curvature-dimension condition on
the source, the Euclidean structure of the target and the base measure up to translation and dilation.

Our theory has numerous applications. In optimal transport, we show that
for any prescribed distribution in $\mathcal P_2(\R^n)$, the Brenier map
minimizes total variation on $(\R^n,\gamma_n)$ and is unique
up to orthogonal transformations of the source. On the round
sphere $\Sp^n$,  a minimizer is given by scaled
stereographic projection followed by a Brenier map.
In geometric analysis, we extend the L\'evy--Gromov and Gaussian
isoperimetric inequalities from sets to maps with a prescribed
distribution and give a unified proof of the Gaussian and spherical
multi-bubble inequalities, with rigidity and quantitative stability.
In convex geometry, we show that contracting the edges of a convex polytope at fixed exterior angles cannot increase its mean width, with equality only for congruent polytopes.

\end{abstract}



\begingroup
\hypersetup{linkcolor=black}
\makeatletter
\patchcmd{\l@section}{1.0em \@plus\p@}{.32em \@plus\p@}{}{}
\makeatother
\tableofcontents
\endgroup

\section{Introduction}
The classical isoperimetric problem asks for the least perimeter
of a set with prescribed volume. In terms of indicator functions,
this amounts to minimizing total variation under a prescribed distribution.   What happens if we prescribe
the distribution of a vector-valued map?  On an infinitesimally Hilbertian metric probability
space $(X,\dist,\mm)$ the two problems give the profiles
\[
 I_X(p)=\inf_{\mm(A)=p}\operatorname{Per}(A),\qquad
 \Prof_X(\eta)=\inf_{f_\#\mm=\eta}V_\mm(f),\qquad
 \eta\in\mathcal P_2(\R^d).
\]
Here $V_\mm$ is the $L^2$ relaxation of
$\int_X\|\diff_X f\|_*\dd\mm$ as in \eqref{bv:relax}.
We take the Sobolev differential $\diff_X$ in the sense of
Gigli~\cite[\S\S2.2 and 2.6]{GigliCalc}, componentwise for Euclidean-valued
maps. The nuclear norm $\|\cdot\|_*$ is the sum of the singular values.

The second formulation recovers the classical isoperimetric problem
with $f=\one_A$ and the multi-bubble problem with
$f=\sum_i a_i\one_{E_i}$, where the $E_i$ form a partition
of $X$ and the $a_i$ are the vertices of a regular simplex
of side one (Section~\ref{bv:partitions}). 
The same variational problems of prescribing the distribution of a map also arises in the Gauss image problem~\cite[\S1.1]{Bertrand} and Alexandrov's
problem in convex geometry~\cite[Theorem~1.2]{Bertrand}, and in particular,  Monge's problem in optimal transport. 
A natural but non-trivial problem is: can an optimal transport map also minimize total variation among
all maps with the same (target) distribution?

\subsection*{From a prescribed distribution to a prescribed average}

One classical approach to isoperimetric inequalities is to study
the evolution of indicator functions under the heat flow.
How can we adapt this approach to maps with a prescribed distribution?   For a partition $f=\sum_i a_i\one_{E_i}$,
if we applied the heat flow directly to $f$, it  only gives  the mean of the local distribution
$
 P_tf(x)=\sum_i a_i P_t\one_{E_i}(x)
$ and we lost some information.
However, if we interpret $P_t\one_{E_i}(x)$ as the probability of the label $a_i$ at $x$, we obtain
\begin{equation}\label{intro1}
 (P_t\delta_f)_x:=\sum_i P_t\one_{E_i}(x)\,\delta_{a_i},\qquad
 \int_X(P_t\delta_f)_x\dd\mm(x)=f_\#\mm.
\end{equation}
More generally, let $Y$ be a complete separable metric space.
By a measure-valued map we mean a measurable map
$u\colon X\to\mathcal P_2(Y)$, $x\mapsto u_x$. We prescribe its average
\[
 \bar u:=\int_Xu_x\dd\mm(x)=\eta\in\mathcal P_2(Y).
\]
 This formulation has the advantage that the constraint on the average $\bar u$ is linear and is preserved by any Markov operator $P$ preserving $\mm$, acting by
\begin{equation}\label{intro2}
 (Pu)_x=\int_Xu_z\,P(x,\dd z).
\end{equation}
In  contrast to Sturm~\cite{SturmMaps} who
 took a barycenter at the averaging step in the study of harmonic maps,  here we keep the whole distribution.

In particular,  identifying a map $f\colon X\to Y$  with
its graph kernel $(\delta_f)_x=\delta_{f(x)}$, we have $\bar \delta_f=
f_\#\mm=\eta$. For the heat kernel $p_t$, $(P_t\delta_f)_x=f_\#p_t(x,\cdot)$, so the notation in \eqref{intro1} is compatible with \eqref{intro2} and  the evolution of the measure-valued map $\delta_f$ under heat flow preserves its average.
Moreover, 
for a Lipschitz map $\Phi\colon Y\to\R^m$, put
$m_\Phi(\nu):=\int_Y\Phi\dd\nu$,  and we use the same notation for its pointwise action on measure-valued maps $m_\Phi(u)(x):=m_\Phi(u_x)$.
Then
\begin{equation}\label{intro3}
 m_\Phi(P_tu)=P_t m_\Phi(u),\qquad
 m_\Phi(P_t\delta_f)=P_t(\Phi\circ f).
\end{equation}
When $Y=\R^d$, taking $\Phi=\Id$ gives the usual mean
$m=m_{\Id}$ and hence $m(P_t\delta_f)=P_tf$.

\subsection*{From the isoperimetric profile to optimal transport}

On a metric probability space satisfying the Riemannian
curvature-dimension condition $\RCD(K,N)$, with lower Ricci
curvature bound $K>0$ and upper dimension bound $2<N\le\infty$,
the classical isoperimetric comparison reads
\[
 I_X(p)\ge I_{K,N}(p),\qquad 0\le p\le1,
\]
where $I_{K,N}$ is the isoperimetric profile of the corresponding
one-dimensional model~\cite{AMiso,CMiso}.
For $\Prof_X$ we first look for the corresponding bound on distributions
on the line. The  remaining question is how to express it in a form that
also makes sense in higher dimensions. We shall also see how this question leads naturally
to an optimal transport problem.

\paragraph{The one-dimensional models.}
Since scaling distances by $K^{-1/2}$ gives
$I_{K,N}=\sqrt K\,I_N$, where $I_N=I_{1,N}$, it suffices
to describe the models with  curvature $K=1$.
For $N=\infty$ the model is the standard Gaussian line, with
density $\varphi_1$ and distribution function $\Phi_{\rm G}$.
For finite $N$ it is the interval $[0,\pi]$ endowed with the
distance $\sqrt{N-1}\,|\theta-\theta'|$ and the probability
measure with distribution function
\[
 V_N(\theta)=c_N\int_0^\theta\sin^{N-1}s\dd s,\qquad V_N(\pi)=1.
\]
Since initial intervals are isoperimetric in both models, we obtain
\[
 \begin{aligned}
 I_\infty(p)&=\varphi_1(\Phi_{\rm G}^{-1}(p)),&
 I_\infty'(p)&=-\Phi_{\rm G}^{-1}(p),\\
 I_N(V_N(\theta))&=V_N'(\theta)/\sqrt{N-1},&
 I_N'(V_N(\theta))&=\sqrt{N-1}\cot\theta ,
 \end{aligned}
\]
for $0<p<1$ and $0<\theta<\pi$.
Both profiles are symmetric about $1/2$ and vanish at the endpoints.
Differentiating once more and restoring the curvature parameter
$K$, we find that both profiles satisfy
\begin{equation}\label{intro:ode}
 -I_{K,N}I_{K,N}''=K+\frac{(I_{K,N}')^2}{N-1},\qquad 0<p<1 ,
\end{equation}
with the convention $1/(N-1)=0$ for $N=\infty$.

\paragraph{A profile for laws on the line.}
Let $X$ be an $\RCD(K,N)$ probability space with $K>0$.
If $f$ has distribution $\eta\in\mathcal P_2(\R)$, then the volume of
$\{f>s\}$ is prescribed for every $s$. By coarea and the preceding isoperimetric comparison, we have
\begin{equation}\label{intro:coarea}
 V_\mm(f)=\int_\R\operatorname{Per}(\{f>s\})\dd s
 \ge\int_\R I_{K,N}\big(\eta((s,\infty))\big)\dd s
 =:\Prof_{K,N}(\eta).
\end{equation}
On the model, increasing rearrangement attains this bound since all
its superlevel sets are terminal intervals. Thus $\Prof_{K,N}(\eta)$
is the least variation on the model at the prescribed law.
Write $\Prof_N=\Prof_{1,N}$. Then $\Prof_{K,N}=\sqrt K\,\Prof_N$.
In particular, for $\eta_p=(1-p)\delta_0+p\delta_1$ we have $\Prof_{K,N}(\eta_p)=I_{K,N}(p)$.

Applying to  a scalar map, we have
$
 \Prof_N((P_t\delta_f)_x)=
 \int_\R I_N\big(P_t\one_{\{f>s\}}(x)\big)\dd s$.
How can we express this integral without ordering the values of $f$?

\paragraph{One coupling for all superlevel sets.}
Let $\omega$ be a random variable with the uniform distribution
on $(0,1)$ and put $Z=I_N'(\omega)$. Since $I_N'$ is decreasing,
among all events $A$ of probability $p$, the expectation
$\E[Z\one_A]$ is maximized when $A=\{\omega<p\}$. Thus for any $V\sim\eta$,
\[
 \E[Z\one_{\{V>s\}}]\le\E[Z\one_{\{\omega<p\}}]=I_N(p),\qquad p=\eta((s,\infty)).
\]
Let $Q_\eta$ be the increasing  rearrangement of $\eta$. For
$V=Q_\eta(1-\omega)$ the events $\{V>s\}$ and
$\{\omega<\eta((s,\infty))\}$ agree up to negligible sets. This 
optimal (monotone) coupling gives equality at every level, even when $\eta$ has atoms. Integrating the preceding inequality we obtain the following representation
of $\Prof_N(\eta)$ in terms of optimal transport.

The random variable $Z$ has the standard Gaussian distribution for $N=\infty$
and, by the change of variables $\omega=V_N(\theta)$, a density
proportional to $(1+z^2/(N-1))^{-(N+1)/2}$ for finite $N$.
In particular, $\E Z=0$ and $\E Z^2<\infty$ for $N>2$.
Using the representation
$
 V=\int_\R\big(\one_{\{V>s\}}-\one_{\{0>s\}}\big)\dd s,
$
 \eqref{intro:coarea},  and Fubini's theorem, we obtain
\[
 \E[ZV]=\int_\R\E[Z\one_{\{V>s\}}]\dd s
 \le\int_\R I_N\big(\eta((s,\infty))\big)\dd s
 =\Prof_N(\eta)
\]
 with equality for $V=Q_\eta(1-\omega)$.
Thus
\[
 \Prof_N(\eta)=\sup_{V\sim\eta}\E[ZV],
\]
where the supremum is taken over all couplings of $Z$ and $V$.

\paragraph{Which measure should we transport in higher dimensions?} In the preceding optimal transport problem, one marginal is the
prescribed distribution $\eta$, while the other is the distribution
of $I_N'(\omega)$ and depends only on the one-dimensional model.
To extend this representation to $\eta\in\mathcal P_2(\R^d)$,
we want to find a \emph{base measure} $\rho_d$ such that 
$
 \sup_{Z\sim\rho_d,\,V\sim\eta}\E[Z\cdot V]
$
agrees with the one-dimensional profile on every line.

In fact, agreement on two-point distributions alone determines
$\rho_d$. Let $e\in\R^d$ be a unit vector and take
$\eta=(1-p)\delta_0+p\delta_e$. Writing $V=e\one_A$ with
$\mathbb{P}(A)=p$, we obtain
\[
 I_N(p)=\sup_{\mathbb{P}(A)=p}\E[(Z\cdot e)\one_A]
       =\int_{1-p}^1 Q_e(v)\dd v,
\]
where $Q_e$ is the increasing rearrangement of $Z\cdot e$.
Here the supremum is taken over all couplings of $Z$ and $\one_A$,
and every coupling of $Z\cdot e$ and $\one_A$ lifts to such a
coupling by disintegration. Differentiating in $p$, we find that
$Q_e(1-p)=I_N'(p)$ almost everywhere. Hence every unit projection
of $\rho_d$ must be the distribution of $I_N'(\omega)$, which
uniquely determines $\rho_d$ by the Cram\'er--Wold theorem.

To construct this measure, let $G_d\tilde \gamma_d$ be a standard Gaussian vector in $\R^d$,  and let
$\chi_N$ be an independent random variable having the chi
distribution with $N$ degrees of freedom. Put
\begin{equation}\label{intro:model}
 Z_{\infty,d}=G_d,\qquad Z_{N,d}=\sqrt{N-1}\,G_d/\chi_N\quad(N<\infty),
 \qquad \rho_d=\operatorname{Law}(Z_{N,d}).
\end{equation}
For finite $N$, conditional on $\chi_N$, every unit projection is Gaussian with mean zero and variance $(N-1)/\chi_N^2$.
Integrating out $\chi_N$ gives precisely the
generalized Cauchy density obtained in the one-dimensional case.

We thus arrive at the following model profile for probability
distributions $\eta\in\mathcal P_2(\R^d)$,
\begin{equation}\label{intro:S}
 \Prof_N(\eta)=\sup_{Z\sim\rho_d,\,V\sim\eta}\E[Z\cdot V],
 \qquad \Prof_{K,N}(\eta)=\sqrt K\,\Prof_N(\eta),
\end{equation}
where the supremum is taken over all couplings of $Z$ and $V$.
Since the measures $\rho_d$ are centered and their orthogonal
projections onto lower-dimensional subspaces give the corresponding
base measures, the same coupling argument shows that $\Prof_N$
is invariant under isometric embeddings. In particular,
\[
 \Prof_N(p\delta_y+(1-p)\delta_z)=|y-z|I_N(p).
\]

\paragraph{From the model profile to an energy.}
For the base measure $\rho_d$ determined above, put
\[
 E_{\rho_d}(\nu):=\tfrac12 W_2^2(\rho_d,\nu),~\qquad \nu\in  \mathcal P_2(\R^d).
\]
With both marginals fixed,  maximizing
the correlation amounts to minimizing the mean squared distance.
Thus the independent coupling has zero
correlation.  Expanding the square in
the transport cost, we have
\[
 \Prof_N(\nu)
 =\int_{\R^d}E_{\rho_d}(\delta_y)\dd\nu(y)-E_{\rho_d}(\nu).
\]
Thus the model profile measures how much we save in transport
cost by replacing the independent coupling with an optimal one.

For a measure-valued map $u$ with prescribed average $\bar u=\eta$, put
\[
 \mathcal F_{\rho_d}(u)
 =\frac12\int_X W_2^2(\rho_d,u_x)\dd\mm(x).
\]
By the convexity of $E_{\rho_d}$ under linear interpolation, it holds
\begin{equation}\label{intro:gap}
 0\le U_0:=\int_X\Prof_N(u_x)\dd\mm(x)
 =\int_{\R^d}E_{\rho_d}(\delta_y)\dd\eta(y)-\mathcal F_{\rho_d}(u)
 \le\Prof_N(\eta).
\end{equation}
So every graph kernel with average $\eta$ attains the maximum energy,
while the constant map $u_x=\eta$ attains the minimum.
For comparison, Lavenant~\cite{Lavenant} studies a Dirichlet
energy for measure-valued maps with prescribed boundary values.

How does the energy distinguish maps with the same prescribed law?
Consider the heat flow on a Gaussian space and $\rho_d=\gamma_d$. Write
$U(t)=\int_X\Prof_\infty(P_tu)\dd\mm$ and
$U_\eta=\Prof_\infty(\eta)$. Since the heat flow preserves
the average, we obtain from \eqref{intro:gap} and ergodicity
\[
 \mathcal F_{\gamma_d}(u)-\mathcal F_{\gamma_d}(P_tu)
 =U(t)-U_0,\qquad U(0)=U_0,\quad U(\infty)=U_\eta.
\]
For a graph kernel $u=\delta_f$, the prescribed law fixes both
the initial and the limiting energy. The short-time energy loss,
however, recovers the total variation of $f$. We shall prove
in Section~\ref{sec:flux} that
\[
 \lim_{t\downarrow0}
 \frac{\mathcal F_{\gamma_d}(\delta_f)
       -\mathcal F_{\gamma_d}(P_t\delta_f)}{\sqrt{2t}}
 =V_\mm(f).
\]
This leads us to study the rate of energy dissipation at each
point and time.

\subsection*{A two-sided inequality for measure-valued maps}

Let $u\colon X\to\mathcal P_2(\R^d)$ be a measure-valued map
with $\bar u\in\mathcal P_2(\R^d)$. For any Lipschitz map
$\Phi\colon\R^d\to\R^m$, the mean $m_\Phi$ is linear in the measure.
Thus for $v(x,t)=(P_tu)_x$, by \eqref{intro3},  we have 
\[
 m_\Phi(v)=P_t m_\Phi(u),\qquad (L-\partial_t)m_\Phi(v)=0,
\]
where $L$ is the generator of the heat flow on $X$.
How does the same operator act on the concave functional
$\Prof_\infty(v)$?

We seek an operator $\A$ for which the dissipation $-\A\Prof_N(v)$
is bounded above by $\Prof_N(v)$, with equality on model half-spaces
and hemispheres.
These equality cases guide our choice of normalization. Let $K\in\R$, $2<N\le\infty$ and $a=1/(N-1)$,
with $a=0$ for $N=\infty$.

We use the Bakry--\'Emery calculus for diffusion operators.
The carr\'e du champ $\Gamma_\A$ determines the pointwise inner
product of differentials, while its iterate $\Gamma_2^\A$ enters
the Bochner inequality (Section~\ref{sec:lift}).
For a scalar test function $g$ of $x\in X$ and a second variable,
time $t$ or radius $r$, we write
\[
 |\diff_{\A} g|^2=\Gamma_\A(g):=\tfrac12\A(g^2)-g\A g .
\]
For vector-valued $g$ we take $\diff_{\A}$ componentwise.

For two-point data $u_x=\eta_{p(x)}$, we seek an extension
$v=\eta_q$ with $\A q=0$. Then $\Prof_N(v)=I_N(q)$.
On $\{0<q<1\}$ put $b=-I_N'(q)$.
By the chain rule and \eqref{intro:ode} at curvature one,
\[
 \frac{-\A I_N(q)}{I_N(q)}
 =\frac{-I_N''(q)}{I_N(q)}|\diff_{\A} q|^2
 =\frac{|\diff_{\A} b|^2}{1+ab^2}.
\]
Thus we seek an extension for which $|\diff_{\A} b|^2=1+ab^2$ in the
equality cases.

For $N=\infty$ consider the Gaussian line with generator
$L=\partial_{xx}-Kx\partial_x$, $K>0$. For $q=P_t\one_{(0,\infty)}$,
Mehler's formula gives
$b=\Phi_{\rm G}^{-1}(q)=x/\sqrt{T_K(t)}$.
Since the time derivative contributes nothing to $\Gamma_{L-\partial_t}$,
we obtain $|\diff_{\A} b|=1$ by taking
\begin{equation}\label{clock}
 \A=T_K(t)(L-\partial_t),\qquad
 \diff_{\A} g=s\,\diff_X g,\qquad
 s^2=T_K(t)=2\int_0^t e^{2K\tau}\dd\tau .
\end{equation}
We use this normalization for all $K\in\R$.

For finite $N$ no such rescaling of the heat operator works even
on the unit sphere. At each positive time the heat extension of a
hemisphere indicator has critical points, where $\diff_X b=0$.
To obtain $|\diff_{\A} b|^2=1+ab^2$ there, we need a derivative in
another direction.

For an integer $N\ge3$ we view $\Sp^N$ as the boundary at infinity
of hyperbolic space with metric $\mathrm dr^2+\sinh^2 r\,g_{\Sp^N}$.
For the harmonic extension $q$ of $\one_{\{x_1>0\}}$ we have
$b=-I_N'(q)=x_1\sinh r/\sqrt a$ by \eqref{fin:ext}.
Since $|\diff_X x_1|^2=1-x_1^2$, the radial and tangential
derivatives together give
\[
 a\left(|\partial_r b|^2+\frac{|\diff_X b|^2}{\sinh^2 r}\right)
 =x_1^2\cosh^2 r+1-x_1^2=1+ab^2 .
\]

For general $K$ and $2<N<\infty$ we replace $\sinh r$ by a warping
function $w$ satisfying $w''=w$ and $(w')^2-w^2=aK$.
These identities preserve the curvature-dimension term on $X$
in the Bochner formula on the warped product
(Section~\ref{sec:lift}). We take
\[
 w(r)=
 \begin{cases}
  \sqrt{aK}\sinh r & K>0,\quad r\in(0,\infty),\\
  e^r & K=0,\quad r\in\R,\\
  \sqrt{-aK}\cosh r & K<0,\quad r\in\R.
 \end{cases}
\]
Let $v(x,r)=(H_ru)_x$ be the harmonic extension constructed in
Section~\ref{sec:mult}, with boundary value $u$ at $r=+\infty$,
and put
\begin{equation}\label{ext:warp}
 \A=a\widehat L,\qquad
 \widehat L=\partial_{rr}+N\frac{w'}w\partial_r+w^{-2}L,\qquad
 \diff_{\A} g=(s\,\diff_X g,\sqrt a\,\partial_r g),\qquad s^2=a/w^2 .
\end{equation}
For $K<0$ we take the even extension in $r$.

We write $I$ for the open interval over which $t$ or $r$ ranges.
In both cases $\A m_\Phi(v)=0$. The dissipation of the profile
controls the differential of each observed mean and is itself
bounded by the profile.

\Needspace{11\baselineskip}
\begin{maintheorem}\label{thm:comparison}
Let $(X,\dist,\mm)$ be an $\RCD(K,N)$ probability space,
where $K\in\R$ and $2<N\le\infty$. Let
$u\colon X\to\mathcal P_2(\R^d)$ be a measure-valued map
with $\bar u\in\mathcal P_2(\R^d)$, and let $v$ be its
extension defined above. Put
\[
 \Sval=\Prof_N(v),\qquad \Diss=-\A\Sval .
\]
Then for every $1$-Lipschitz map $\Phi\colon\R^d\to\R^m$, $m\ge1$,
\begin{equation*}\tag{D}\label{eq:D}
 \big\|\diff_{\A}\big(m_\Phi(v),\sqrt a\,\Sval\big)\big\|_*^2
 \le \Sval\Diss,\qquad
 0\le\Diss\le\Sval
\end{equation*}
almost everywhere on $X\times I$.
\end{maintheorem}

Section~\ref{sec:forward} gives the precise weak formulation of
\eqref{eq:D} and the regularity of the quantities involved.

\paragraph{Connections with classical inequalities.}
The classical differential inequality for isoperimetric profiles
\[
 -II''\ge K+\frac{(I')^2}{N-1}
\]
is attained with equality by the model profile $I_{K,N}$
by \eqref{intro:ode}. For the general inequality see
Bayle~\cite{Bayle} and Antonelli, Pasqualetto, Pozzetta
and Semola~\cite{APPS}.

For $v=\eta_q$ take $\Phi=\Id$, so $m_\Phi(v)=q$.
On $\{0<q<1\}$ the two rows of the augmented differential
are proportional. Hence
\[
 \|\diff_{\A}(q,\sqrt a\,I_N(q))\|_*^2
 =(1+aI_N'(q)^2)|\diff_{\A} q|^2
 =-I_N(q)\A I_N(q).
\]
The extra coordinate $\sqrt a\,\Sval$ thus accounts for the dimension
term in \eqref{intro:ode} and makes the lower bound in \eqref{eq:D}
an equality.

Now let $N=\infty$. The following estimates hold for each
$t>0$ almost everywhere on $X$. On two-point laws the upper
bound in \eqref{eq:D} gives
$T_K(t)|\diff_X P_tp|^2\le I_\infty(P_tp)^2$.
Retaining the initial profile as in Theorem~\ref{thm:refined},
we recover the Bakry--Ledoux inequality~\cite{BakryLedoux}
\[
 (P_t I_\infty(p))^2+T_K(t)|\diff_X P_tp|^2
 \le I_\infty(P_tp)^2 .
\]
For an arbitrary measure-valued map $u$ with
$\bar u\in\mathcal P_2(\R^d)$, the corresponding inequality is
\begin{equation*}\tag{BL}\label{intro:bl}
 (P_t\Prof_\infty(u))^2+T_K(t)\|\diff_X P_t m(u)\|_*^2
 \le \Prof_\infty(P_tu)^2 .
\end{equation*}

For $u=\delta_f$ the first term on the left vanishes. With
$\beta_K(t)=e^{-2Kt}T_K(t)$ we obtain the left inequality below
for $f\in W^{1,2}(X;\R^d)$,
\begin{equation*}\tag{G}\label{eq:G}
 e^{Kt}\|\diff_X P_tf\|_*
 \le \frac{\Prof_\infty(P_t\delta_f)}{\sqrt{\beta_K(t)}}
 \le P_t\|\diff_X f\|_* .
\end{equation*}
In Section~\ref{sec:flux} we prove the right inequality and show
that the middle term tends to $\|\diff_X f\|_*$ in $L^2$ as
$t\downarrow0$. For scalar $f$ the two bounds give the classical
Bakry--\'Emery gradient estimate.

\subsection*{Isoperimetric comparison and Brenier rearrangement}

We return to the least variation $\Prof_X(\eta)$ at a prescribed
law. On every nontrivial $\RCD(K,N)$ probability space with $K>0$
and $2<N\le\infty$, Theorem~\ref{thm:comparison} implies
\begin{equation}\label{intro:bv}
 \Prof_X(\eta)\ge\Prof_{K,N}(\eta)
 \qquad\text{for every }\eta\in\mathcal P_2(\R^d).
\end{equation}
For laws supported on two points at unit distance this is the
classical isoperimetric comparison.

On standard Gaussian space the Brenier map attains this bound.
It therefore minimizes both the quadratic transport cost and the
leading term of the short-time energy loss. Does it minimize the
loss at \emph{every} positive time? For general measure-valued maps we fix both
the average and the initial energy, or equivalently $\eta$ and $U_0$
by \eqref{intro:gap}.

\Needspace{12\baselineskip}
\begin{maintheorem}[Brenier rearrangement]\label{thm:distribution}
Let $\eta\in\mathcal P_2(\R^d)$ be  a (non-Dirac) measure and let $T$ be
the Brenier map from $\gamma_d$ to $\eta$. Put
$U_\eta=\Prof_\infty(\eta)$.

\begin{enumerate}[label=\textup{(\roman*)}]
\item Among all maps $f\colon\R^d\to\R^d$ with
$f_\#\gamma_d=\eta$,
\[
 \min_{f_\#\gamma_d=\eta}V_{\gamma_d}(f)
 =\Prof_\infty(\eta)
 =\max_{f_\#\gamma_d=\eta}
   \int_{\R^d}x\cdot f(x)\dd\gamma_d(x).
\]
The map $T$ attains both extrema. The minimizers of the total
variation are precisely $T\circ O$, up to null sets, with
$O\in O(d)$.

\item Among all measure-valued maps $u$ on $(\R^d,\gamma_d)$
with $\bar u=\eta$ and prescribed
$U_0=\int_{\R^d}\Prof_\infty(u_x)\dd\gamma_d(x)$, the minimum
energy loss at time $t>0$ is
\[
 \min_u\big(\mathcal F_{\gamma_d}(u)
             -\mathcal F_{\gamma_d}(P_tu)\big)
 =\sqrt{e^{-2t}U_0^2+(1-e^{-2t})U_\eta^2}-U_0 .
\]
For $0\le U_0<U_\eta$ the minimizers are precisely
\[
 u=P_\tau\delta_{T\circ O},\qquad
 e^{-2\tau}=1-\frac{U_0^2}{U_\eta^2},\qquad O\in O(d),
\]
independently of $t$. For $U_0=U_\eta$ the only admissible measure-valued
map is the constant kernel $u_x=\eta$.
\end{enumerate}
\end{maintheorem}

In particular, when $U_0=0$ the admissible measure-valued maps are exactly
the graph kernels of maps with law $\eta$. In this case
\textup{(ii)} gives
\[
 \int_{\R^d}\Prof_\infty(P_t\delta_f)\dd\gamma_d
 \ge\sqrt{1-e^{-2t}}\,\Prof_\infty(\eta),
\]
with equality at any one positive time precisely for the
minimizers in \textup{(i)}.

For general $U_0$ the minimizers in \textup{(ii)} are also
precisely the measure-valued maps attaining equality in
\[
 \left\|\int_{\R^d}m(u)(x)x^\top\dd\gamma_d(x)\right\|_*^2
 \le U_\eta^2-U_0^2 .
\]
Equivalently, they attain equality in \eqref{intro:bl} at
a single point and a single positive time with $K=1$
(Proposition~\ref{br:point}).

\paragraph{Linear maps and Brenier rearrangement.}
Consider first a linear map $f(x)=Ax$ on $(\R^d,\gamma_d)$.
Its Brenier rearrangement is $T(x)=\sqrt{AA^\top}\,x$, and the
representation $f=T\circ O$ in Theorem~\ref{thm:distribution}
is precisely the polar decomposition of $A$.
More generally, for any linear map $A\colon\R^m\to\R^d$,
$\sqrt{AA^\top}$ transports $\rho_d$ optimally to $A_\#\rho_m$.
Hence
\begin{equation}\label{intro:linear}
 \Prof_N(A_\#\rho_m)=\E[Z_{N,1}^2]\,\tr\sqrt{AA^\top},
 \qquad \E[Z_{N,1}^2]=\frac{N-1}{N-2},
\end{equation}
with variance one at infinity.

For a general Brenier map $T$ the distributional derivative is
again positive semidefinite, now as a matrix measure. Its nuclear
variation is therefore its trace.
Integrating by parts against the Gaussian density, we obtain
$V_{\gamma_d}(T)=\int x\cdot T(x)\dd\gamma_d(x)=\Prof_\infty(\eta)$
by Brenier's theorem~\cite{Brenier}.

For $d\ge2$ this minimizing property for a single lognormal law
characterizes the nuclear norm up to scale among norms on $\R^{d\times d}$
invariant under left and right orthogonal multiplication
(Proposition~\ref{br:normprop}).

The assertion about all positive times comes from concavity.
On an $\RCD(K,\infty)$ probability space with $K>0$, $U(t)^2$
is concave as a function of $1-e^{-2Kt}$ (Section~\ref{sec:rearrangement}).
For $u=\delta_f$ with $f_\#\mm=\eta$, the curve starts at
the origin. Its chord slopes give the monotone interpolation
\begin{equation}\label{intro:interpolation}
 V_\mm(f)
 \xleftarrow{\ t\downarrow0\ }
 \frac{\sqrt K\,U(t)}{\sqrt{1-e^{-2Kt}}}
 \xrightarrow{\ t\to\infty\ }\Prof_{K,\infty}(\eta).
\end{equation}
The middle term decreases from the variation to the model value.
If the two agree, $f$ minimizes the energy loss at every $t>0$.
For example, on standard Gaussian space with $K=1$ the local law
of $f(x)=Ax$ has mean $e^{-t}Ax$ and covariance $(1-e^{-2t})AA^\top$.
It is Gaussian, so the quotient in \eqref{intro:interpolation}
equals $\|A\|_*$ by \eqref{intro:linear}.

\subsection*{Optimal partitions and common coordinates}

Can equality for a single partition give us coordinates in which
to solve the variation problem for every prescribed law?

\Needspace{12\baselineskip}
\begin{maintheorem}[Optimal partitions and common coordinates]\label{thm:coordinates}
Let $X$ be a nontrivial $\RCD(N-1,N)$ probability space with
$2<N<\infty$. Put $E_N=\ker(-L-N)$.
\begin{enumerate}[label=\textup{(\roman*)}]
\item Let $\eta$ be a law on $k+1$ affinely independent sites,
each of positive mass. Then
\[
 \Prof_X(\eta)=\sqrt{N-1}\,\Prof_N(\eta)
 \quad\Longleftrightarrow\quad \dim E_N\ge k .
\]
\item Suppose that equality in \eqref{intro:bv} holds for one
law on $d+2$ affinely independent sites of positive masses.
Then there exists a map $Z\colon X\to\R^d$ with $Z_\#\mm=\rho_d$
such that, for \emph{every} $\eta\in\mathcal P_2(\R^d)$,
\[
 V_\mm(T_\eta\circ Z)=\Prof_X(\eta)
 =\sqrt{N-1}\,\Prof_N(\eta),
\]
where $T_\eta$ is the Brenier map from $\rho_d$ to $\eta$.
\end{enumerate}
\end{maintheorem}

Indeed, the $d+2$ sites in \textup{(ii)} span an affine space of
dimension $d+1$. By \textup{(i)} we can choose $d+1$ orthogonal
eigenfunctions $(x_1,\ldots,x_d,u)$ in $E_N$, each of squared
$L^2$ norm $1/(N+1)$. With $x=(x_1,\ldots,x_d)$ put
\[
 Z=\sqrt{N-1}\,\frac{x}{1-u}.
\]
We fix $Z$ once and for all. Only $T_\eta$ changes with the prescribed
law, and $Z$ need not be injective (Section~\ref{guided:common}).
On the unit sphere $\Sp^n$ with normalized volume, take $N=d=n\ge3$
and use the ambient coordinates for $(x,u)$. Then $Z$ is scaled
stereographic projection and has the generalized Cauchy law $\rho_n$.

\paragraph{Why the sphere allows one more cell.}
For a finite-valued map on a smooth or finite-dimensional
$\RCD$ source, the total variation counts each interface with
weight equal to the distance between its labels
(Section~\ref{bv:partitions}). On standard Gaussian $\R^n$,
equality in \eqref{intro:bv} for $k+1$ affinely independent
sites is possible precisely when $k\le n$, by
Theorem~\ref{thm:rearrangement}\textup{(ii)}. On $\Sp^n$, $n\ge3$, the
corresponding condition is $k\le n+1$. Taking the vertices of
a regular simplex of side one, we recover the Gaussian and
spherical multi-bubble theorems through $n+1$ and $n+2$ cells,
respectively~\cite{MN,MNstructure,WangSullivan,LuWangXiaZhang,XuMultiBubble}.
For regular simplex sites on a smooth manifold our proof of
\eqref{eq:D} shares the Bochner calculation and radial integration
underlying the Schwarz lemma of Lu, Wang, Wang, Xia and
Zhang~\cite{LuWangWangXiaZhang}.

On a complete Riemannian manifold without boundary with smooth
positive density satisfying $\RCD(N-1,N)$, equality for two
cells already forces the round sphere~\cite[Theorem~3]{LW}.
Among $\RCD$ spaces, two quotients of $\Sp^4$ have the same
minima for all laws on at most three sites, but different minima
for four affinely independent sites (Section~\ref{fin:sphere}).
For an integer $N=n\ge3$, equality for $n+2$ affinely independent
sites determines the round sphere, and the probabilities of
the labelled cells at one radius determine all distances
by \eqref{fin:distance}.

\paragraph{Stability and first moments.}
Fix $k+1$ affinely independent sites and positive masses. In finite
dimension a small slope of the normalized profile between two positive
radii in the scale \eqref{obs:mean} forces the first $k$ positive eigenvalues close
to $N$. To estimate distance to a model partition, when one exists,
we also use the gap above $N$ (Corollary~\ref{stab:theorem}).
At complete averaging the slope depends only on first moments and
gives stability without this gap (Corollary~\ref{mom:uniform}).
On Gaussian $\R^n$ with $k\le n$, \eqref{qu:stability} gives a
sharp square root bound on the distance to the minimizing measure-valued maps
at fixed initial energy.

\subsection*{Recovering the source and the target from two-point laws}

In Theorem~\ref{thm:comparison} we prescribed a curvature bound
on the source, a Euclidean target and a particular base measure.
How much of this information can we recover by testing
\eqref{eq:D} on two-point laws alone?

Let $Y$ be a complete separable geodesic space and let
$\rho\in\mathcal P_2(Y)$ be non-Dirac.
We can still define the profile as the saving in transport cost.
For $\nu\in\mathcal P_2(Y)$ put
\[
 E_\rho(\nu)=\tfrac12 W_2^2(\rho,\nu),\qquad
 \Prof_\rho(\nu)=\int_Y E_\rho(\delta_y)\dd\nu(y)-E_\rho(\nu).
\]
In particular, $\Prof_{\rho_d}=\Prof_N$ on $\mathcal P_2(\R^d)$.
For $y\ne z$ put
\[
 I_{y,z}(p)=\Prof_\rho(p\delta_y+(1-p)\delta_z),\qquad
 J_{y,z}(p)=I_{y,z}(p)/\dist_Y(y,z).
\]
To account for dilation, we normalize the profile by the
common scale
\begin{equation}\label{local:scale}
 c_\rho^2=(1-a)\sup_{y\ne z}\int_0^1 |J_{y,z}'(p)|^2\dd p .
\end{equation}
In the standard model $J_{y,z}=I_N$ and $c_\rho=1$.

\Needspace{17\baselineskip}
\begin{maintheorem}[Converse]\label{thm:characterization}
Fix $K\in\R$ and $2<N\le\infty$. Let $X$ be a nontrivial complete
separable length space with a full-support probability measure,
quadratic Cheeger energy and the Sobolev-to-Lipschitz property.
The following are equivalent.
\begin{enumerate}[label=\textup{(\roman*)}]
\item $X$ is $\RCD(K,N)$ and an isometry of $Y$ onto $\R^d$,
$1\le d<\infty$, sends $\rho$ to the law of $m_0+\sigma Z_{N,d}$
for some $m_0\in\R^d$ and $\sigma>0$.
\item $0<c_\rho<\infty$ and \eqref{eq:D} holds with
$\Prof_N$ replaced by $\Prof_\rho/c_\rho$, for every measure-valued map $u$
with $\bar u\in\mathcal P_2(Y)$ and every $1$-Lipschitz
$\Phi\colon Y\to\R^m$, $m\ge1$.
\item The same condition holds for all pairs $y\ne z$ with just
\[
 u_x=p(x)\delta_y+(1-p(x))\delta_z,\qquad \Phi=\dist_Y(\cdot,z),
\]
where $p$ ranges over measurable functions taking values in compact
subintervals of $(0,1)$.
\end{enumerate}
In this case $\sigma=c_\rho$ and $\Prof_\rho/c_\rho=\Prof_N$ in the recovered
coordinates.
\end{maintheorem}

For each $J=J_{y,z}$ we deduce from the lower bound in \eqref{eq:D} that
$-JJ''\ge c_\rho^2+a(J')^2$ weakly (Lemma~\ref{inv:profile}). Thus
$c_\rho^2\le(1-a)\int_0^1(J')^2\dd p\le c_\rho^2$ and every $J=c_\rho I_N$.
We then construct Euclidean coordinates from the squared distance differences
and identify $\rho$ (Section~\ref{inv:reconstruct}). For this step
we may fix a single bounded nonconstant Lipschitz function $f$ on
$X$ and vary the constant $b$ and the amplitude $\eps$ in
$p=b+\eps f$. Once the profile is known, the upper bound on one
fixed pair, tested for all interior weights as in \textup{(iii)},
recovers $\RCD(K,N)$ (Corollary~\ref{inv:separate}).

If the model target is known in advance, it suffices to check \eqref{inv:gradient} on indicators
along a single sequence $t\downarrow0$ or $r\to+\infty$
(Proposition~\ref{inv:source}). For $K>0$ we can then apply
the isoperimetric comparison \eqref{intro:bv} to \emph{every} prescribed law.

\subsection*{A curvature-dimension condition for convex energies}

The energy enters \eqref{eq:D} only through its profile. For a
convex energy $E$ on $\mathcal P_2(Y)$ put
\[
 \Prof_E(\nu)=\int_Y E(\delta_y)\dd\nu(y)-E(\nu).
\]
This is the Jensen gap for mixing point masses. Define $c_E$ by
\eqref{local:scale} with $\Prof_E$ in place of
$\Prof_\rho$. For $0<c_E<\infty$ we say that $(X,(Y,E))$ satisfies
$\CDmv(K,N)$ if \eqref{eq:D} holds for all measure-valued maps and observations as in
Theorem~\ref{thm:characterization}\textup{(ii)}, with
$\Prof_E/c_E$ in place of $\Prof_N$ (Definition~\ref{def:energy}).
For $E=E_\rho$ this is precisely the condition in that theorem.

We can still recover $\RCD(K,N)$ and determine every two-point
profile. The target, however, may now branch. On a tripod $\mathcal T$
no squared Wasserstein energy with non-Dirac base measure satisfies
the condition. To construct an energy that does, cut each arm at
distance $s$ from the common endpoint, evaluate $I_N$ at the mass
beyond the cut and integrate in $s$. Summing over the arms, we obtain
the desired profile $S_{\mathcal T}$ (Proposition~\ref{energy:tripod}).

For heat, under the same strip regularity, the condition amounts to
a gradient estimate for the observed mean and a growth bound for the
profile (Proposition~\ref{energy:semigroup}). For each $m\ge2$,
Example~\ref{energy:three} gives an energy on the line satisfying
both estimates for measure-valued maps supported on any fixed set of $m$ labels and the first for
all measure-valued maps, yet violating the second on $m+1$ labels.

\paragraph{Guide to the proofs.}
The starting point is the scalar differential equation
\eqref{inv:model} for the two-point profile. For a law on
the vertices of a simplex, its analogue is a pair of trace
identities,
\[
 \Sval=\hs{B}{Q},\qquad \Diss=\hs{B}{\Theta}.
\]
Here $B$ is the Jacobian of the cell masses with respect to
the Laguerre offsets, $Q$ is the Gram matrix of the lifted
sites and $\Theta$ is the Gram matrix of the differentials
of the offsets. Thus the geometry of the target and the
differential structure of the source enter through the same
matrix $B$.

The lower bound in \eqref{eq:D} follows by summing over
the interfaces of the transport cells
(Proposition~\ref{diff:aug}). For the upper bound we combine
the second variation of transport at fixed masses with the
Bochner inequality on the source. In \eqref{fwd:master} the two
calculations leave a square in $\Theta-\alpha Q$. Minimizing over
$\alpha$ gives the comparison. Setting $\alpha=1$ measures the
error $\Theta-Q$ needed for rigidity and stability of partitions.

After a change of parameter, both averaging procedures give a
flux with derivative $\int_X(\Sval-\Diss)\dd\mm$ by \eqref{true:flux}.
For a graph kernel and $K>0$ its endpoint values are the model
profile and the variation. In finite dimension equality forces
the remainders to vanish for admissible simplex weights, giving the eigenfunctions
in Theorem~\ref{thm:coordinates}.

On Gaussian space we recover an optimal coupling from the joint
law of two labels. The same argument shows that contracting the
edges of a polytope at fixed vertex exterior angles cannot increase
its mean width (Corollary~\ref{br:width}).

For the reverse implication in Theorem~\ref{thm:characterization}
one can go directly to Section~\ref{sec:local} after reading the
weak formulation at the start of Section~\ref{sec:forward},
the scalar equation \eqref{inv:model} and the construction in
Section~\ref{sec:mult} up to the point where a curvature bound
is assumed. Section~\ref{sec:energy} examines which steps still
apply to general convex energies.

For reference, we collect the main quantities associated
with the local law $v=H_\xi u$.
\[
\begin{array}{llr}
 \Sval=\Prof_N(v),\quad \Diss=-\A\Sval
 &\text{profile and dissipation}&\eqref{eq:D}\\
 B=\Hess_b\Lambda,\quad Q,\Theta
 &\text{mass Jacobian and Gram matrices}&\eqref{tar:grams}\\
 U=\int_X\Sval\dd\mm,\quad
 \mathcal J'=\int_X(\Sval-\Diss)\dd\mm
 &\text{average profile and flux derivative}&\eqref{true:flux}\\
 \Delta_\xi=U/h_N-U_\eta
 &\text{deficit at one scale}&\eqref{obs:notation}\\
 \mathcal D_{\rm mom}=\lim_{\zeta_\xi\downarrow0}2\Delta_\xi/\zeta_\xi
 &\text{first-moment deficit in Section~\ref{details:distance}}&\eqref{qu:mom}
\end{array}
\]

For $K>0$, the two averaging parameters have opposite
orientations. The spatial scale $s$ determines the flux
parameter $c=\sqrt{K+s^{-2}}$ and the variable $z=1/(Ks^2)$.
The scale $\zeta_\xi$ used to compare deficits equals $z$
for heat and is its weighted average \eqref{obs:mean}
in finite dimension.
\[
\begin{array}{c|cc|ccc}
 &\text{heat }t&\text{radius }r&s&c&z,\ \zeta_\xi\\ \hline
 \text{initial data}&0&\infty&0&\infty&\infty\\
 \text{complete averaging}&\infty&0&\infty&\sqrt K&0
\end{array}
\]
\paragraph{How this paper came about.}
Some months ago, Zhefeng~Xu shared with me two AI-assisted notes
on multi-bubble problems. In trying to understand some of the
formulas, with the help of AI tools. Then I get an early draft
\emph{Some Sharp Multiway Functional Inequalities}, 
whose title was inspired by Kei Funano's work on multi-way
isoperimetric constants~\cite{Funano} and also reflects the  results obtained at the time.

Applying the heat flow to the cell indicators, I found myself
looking at a probability distribution on the labels at each
point. It seemed natural to allow arbitrary  (target) probability measures and arbitrary source metric measure space. Then the earlier draft has received  an upgrade and I got a unified proof to multi-bubbles conjectures. However,  there remained a rather ugly variational problem, which arose  in several  recent
studies of multi-bubbles and Gaussian noise. It took me some time to realize that
I was simply varying the squared Wasserstein distance to the
standard Gaussian measure.  At that point, I thought I was studying a variational evolution problem similar to harmonic map heat flow, so I changed the title to  \emph{Heat Flow of Measure-Valued
Maps}.  Of course, we can see now that this name is not  appropriate.

But why the Gaussian? Leaving the base measure free, I found
that the heat flow comparison itself singled out the Gaussian
up to translation and dilation. Could the same comparison serve
as a synthetic definition of curvature? It turned out that
two-point tests alone recovered the curvature-dimension condition
on the source, the Euclidean structure of the target and the
base measure up to translation and dilation. I then began to
wonder how much of this would survive for a general convex energy.

I have made extensive use of Codex, ChatGPT and Kimi throughout
this work, in exploring ideas, developing and checking proofs,
and preparing the manuscript. What occupied me most, I think,
was trying to understand the mathematics for myself. This shaped
everything from the questions I asked and the definitions I
introduced to the organization of the theory and occasionally
the choice of a single symbol.  After this account of how the
paper came about, a formal declaration that I take responsibility
for it would seem rather superfluous.

\section{The two-sided differential inequality}\label{sec:forward}

Let $X$ be an $\RCD(K,N)$ probability space, $K\in\R$ and
$2<N\le\infty$. We write $\Gamma_L=\Gamma$ for the gradient product,
so $\int f Lg\dd\mm=-\int\Gamma(f,g)\dd\mm$. Recall $a=1/(N-1)$
and put
\[
 \lambda=1+2a,\qquad \delta=\frac a\lambda=\frac1{N+1},\qquad
 \beta_K(t)=2\int_0^t e^{-2Kv}\dd v,\qquad T_K(t)=e^{2Kt}\beta_K(t).
\]
Write $v(x,\xi)=(H_\xi u)_x$, where $H_t=P_t$ for $N=\infty$.
For finite $N$, $H_r$ averages the heat flow at a random time
with law depending only on $K,N,r$ (Section~\ref{sec:mult}).
In both cases $m_\Phi(v)=H_\xi m_\Phi(u)$.

Polarizing the carr\'e du champ gives
$\Gamma_\A(g,h)=\langle\diff_{\A} g,\diff_{\A} h\rangle$.
For vector-valued $g$ we write $\Gamma_\A(g)$ for the Gram matrix
$(\Gamma_\A(g_i,g_j))_{ij}$.
Thus $\|\diff_{\A} g\|_*=\tr\sqrt{\Gamma_\A(g)}$. As in
Theorem~\ref{thm:comparison}, put
\[
 \Sval(x,\xi)=\Prof_N\big(v(x,\xi)\big),\qquad
 \Diss(x,\xi)=-\A\Sval(x,\xi).
\]

An interior strip is $X\times J$ with $J$ a compact subinterval of
the open parameter interval $I$. We test $-\A\Sval=\Diss$ in distributions
against $\phi(x)\chi(\xi)$, with $\phi\in D(L)$ and $\chi$ smooth and
compactly supported in the interior, using $\mm\otimes\mathrm d\xi$.
In Section~\ref{sec:approx} we prove that $\Sval$ and $\Diss$ belong
to $L^2$ on every interior strip and that, for each $\Phi$ as in
Theorem~\ref{thm:comparison}, the weak differential of
$(m_\Phi(v),\sqrt a\,\Sval)$ exists and belongs to $L^2$ there.
We set $0/0=0$. On $\{\Sval=0\}$ it is the separate bound
$0\le\Diss\le\Sval$ that forces $\Diss=0$. When we impose
\eqref{eq:D} in Sections~\ref{sec:local} and~\ref{sec:energy}, we
include the strip regularity of the normalized profile, its dissipation
and the augmented differential.

By concavity, $H_\xi\Prof_N(u)\le\Prof_N(H_\xi u)=\Sval$.
The left side vanishes for graph kernels. For general measure-valued maps
its integral $U_0=\int_X\Prof_N(u)\dd\mm$ need not be determined
by $\bar u$. We retain the initial profile in the upper bound for $\Diss$.

\begin{theorem}[A refined comparison]\label{thm:refined}
Under the assumptions of Theorem~\ref{thm:comparison}, put
$\ell=H_\xi\Prof_N(u)$ and $q_N=1+\lambda=2+2a$. Then almost everywhere
\begin{equation*}\tag{D+}\label{eq:plus}
 \Diss+\Sval(\ell/\Sval)^{q_N}\le \Sval .
\end{equation*}
Moreover,
\begin{equation}\label{comp:main}
 (\A+1+\lambda)\Diss\ge\lambda\,\Diss^2/\Sval
\end{equation}
in distributions on the interior. For $N=\infty$ and each $t>0$,
\begin{equation}\label{heat:concave}
 \Psi_t(\tau)^2\ \text{is concave in }\beta_K(\tau),\qquad
 \Psi_t(\tau)=P_{t-\tau}\Prof_\infty(P_\tau u),\quad 0\le\tau\le t,
\end{equation}
in the sense of almost everywhere inequalities for each triple of
times. The full gradient bound \eqref{intro:bl} holds almost everywhere.
\end{theorem}

For laws on the vertices of a simplex we express $\Sval$ and $\Diss$
as sums over the same interfaces. Comparing these sums gives the
lower bound in \eqref{eq:D}. For the upper bound we apply $\A$
to $\Diss$. This brings in both the second variation of
transport at fixed masses and the Bochner inequality on $X$.

\subsection{Mass coordinates and the augmented mean}\label{sec:target}

Write $\Prof=\Prof_N$. Since the profile is invariant under isometric
embeddings, we may work in the affine span of the sites and take
$a_0=0$, with $a_1,\ldots,a_k$ a basis of $\R^k$, $k\ge1$.
Put $C=(a_i\cdot a_j)_{i,j=1}^k$. We use the masses
$p=(p_1,\ldots,p_k)$ as coordinates, with $p_0=1-\sum_{i=1}^k p_i$,
and assume for now that all $k+1$ masses are positive. Write
\[
 \eta_p=\sum_{i=0}^k p_i\delta_{a_i},\qquad
 \Prof(p)=\Prof_N(\eta_p),\qquad E(p)=E_{\rho_k}(\eta_p).
\]
For variable weights we use this notation pointwise. In particular,
$m(p)=\sum_i p_i a_i$. We call the Laguerre weights $b_i$ the
\emph{offsets}. By transport duality,
\begin{equation}\label{tar:legendre}
 \Lambda(b)=\E\max_{0\le i\le k}(a_i\cdot Z_{N,k}+b_i),\quad b_0=0,\qquad
 \Prof(p)=\min_b(\Lambda(b)-b\cdot p),\quad p=\nabla \Lambda(b).
\end{equation}
Indeed, for any assignment with masses $p_i$, the correlation
plus $b\cdot p$ is at most $\Lambda(b)$.
The minimum exists since
$\Lambda(b)-b\cdot p\ge(\min_i p_i)\|b\|_\infty$.
Ties are null, so $\partial_{b_i}\Lambda$ is the mass of the
cell where $a_i$ wins. At a minimizer these masses are $p_i$,
and the maximizing assignment attains the bound.

Write $\Omega_i=\{x:a_i\cdot x+b_i=\max_l(a_l\cdot x+b_l)\}$,
$S_{ij}=\Omega_i\cap\Omega_j$, and let $\varphi$ be the density of $\rho_k$.
Put $a_{ij}=a_i-a_j$, $\sigma_{ij}=|a_{ij}|$ and
$\ell_{ij}=\mathbf e_i-\mathbf e_j$, with $\mathbf e_0=0$.
Every change of offsets has the form $(a_i\cdot h)_{i=1}^k$ and
translates all the cells by $-h$. The masses are smooth in $b$,
as we see by differentiating the translated density. Its derivatives
of order $l$ decay as $O(|x|^{-N-k-l})$ for finite $N$ and
exponentially in the Gaussian case.
Under a variation $\dot b$, the face $S_{ij}$ moves out of $\Omega_i$
at signed speed $(\dot b_i-\dot b_j)/\sigma_{ij}$. The mass gained
by $\Omega_i$ across this face is lost by $\Omega_j$. Integrating
the speed against $\varphi$ and summing over the faces, we obtain
the Jacobian of the masses (cf.\ \cite{KMT}),
\begin{equation}\label{tar:metric}
 B(b):=\Hess_b\Lambda(b)=\sum_{i<j}W_{ij}\ell_{ij}\ell_{ij}^\top,\qquad
 W_{ij}=\frac1{\sigma_{ij}}\int_{S_{ij}}\varphi\dd\mathcal H^{k-1}.
\end{equation}

Since we can prescribe the $k$ differences
$(a_i-a_0)\cdot x+b_i-b_0$ arbitrarily, every pair of cells shares
a face of positive weight. Hence $B\succ0$. Together with existence
in \eqref{tar:legendre}, this shows that $\nabla\Lambda$ is a
diffeomorphism onto the open simplex. We may thus solve for $b=b(p)$.
Differentiating \eqref{tar:legendre} and using the fact that $E+\Prof$
is affine in $p$, we find
\[
 b=-\nabla_p\Prof(p),\qquad \Hess E(p)=-\Hess\Prof(p)=B^{-1}.
\]
Thus the Hessian metric of the energy has matrix $B^{-1}$ in the
masses and $B$ in the offsets, since $\diff p=B\,\diff b$.
We use $\hs{A}{D}=\tr(A^\top D)$ for the Hilbert--Schmidt inner product
and $\|\cdot\|_{\mathrm{HS}}$ for its norm.

\paragraph{Why heat the weights?}
On a closed smooth weighted manifold let smooth interior weights
satisfy $\partial_t p=-\operatorname{div}_\mm J$. Put $H=\Hess E(p)$.
By integration by parts, the rate of change of $\mathcal F_{\rho_k}$
plus half the squared norm of the flux in the Hessian metric is
\[
 \int_X\left(\hs{H\nabla p}{J}+
                  \tfrac12\|H^{1/2}J\|_{\mathrm{HS}}^2\right)\dd\mm .
\]
The same $H\succ0$ occurs in both terms. Up to a term independent
of $J$, the integrand is $\tfrac12\|H^{1/2}(J+\nabla p)\|_{\mathrm{HS}}^2$.
Thus the minimizing flux $J=-\nabla p$ gives $\partial_t p=Lp$.

\paragraph{From the scalar equation to the trace identity.}
Take the two sites $0,1$ with mass $p$ at $1$. Let $G_a,g_a$ be
the distribution function and density of $Z_{N,1}$. By symmetry,
$p=G_a(b)$. From
$((1+ab^2)g_a(b))'=-bg_a(b)$ we obtain
\begin{equation}\label{inv:model}
 I_N(p)=(1+ab^2)g_a(b),\qquad I_N'(p)=-b,\qquad
 -I_N I_N''=1+a(I_N')^2 .
\end{equation}

For the two sites, $g_a(b)=\diff p/\diff b$ is the weight of
their common face, and $1+ab^2$ is the squared distance between
$(0,0)$ and $(1,-\sqrt a\,b)$. For several sites put
$\Sval=\Prof(p)$ and
\begin{equation}\label{tar:lift}
 Q=C+a bb^\top,\qquad
 \dist_{ij}^2=\ell_{ij}^\top Q\ell_{ij}=\sigma_{ij}^2+a(b_i-b_j)^2.
\end{equation}
These are the Gram matrix and squared distances of the lifted sites
$(a_i,-\sqrt a\,b_i)$. Both model densities satisfy
$\operatorname{div}((\Id+a xx^\top)\varphi)=-x\varphi$.
To compute $\Sval$, we integrate this identity against the gradient
of $M(x)=\max_i(a_i\cdot x+b_i)$. On crossing $S_{ij}$ in the
direction $a_{ij}/\sigma_{ij}$ the gradient jumps by $a_{ij}$.
Since $x\cdot a_{ij}=b_j-b_i$ there, the quadratic form
$\Id+a xx^\top$ takes the value $\dist_{ij}^2$ on $a_{ij}$.
Integration by parts therefore gives
\begin{equation}\label{tar:surface}
 \Sval=\E[Z_{N,k}\cdot\nabla M(Z_{N,k})]
       =\sum_{i<j}W_{ij}\dist_{ij}^2.
\end{equation}
The cutoff error at radius $R$ is $O(R^{1-N})$ for finite $N$
and exponentially small in the Gaussian case.

Now let $f=(f_i)$ be the initial weights and suppose that
$p=H_\xi f$ takes values in the open simplex. Put
$\Theta=\Gamma_\A(b)$. Since $\diff_{\A} p=B\,\diff_{\A} b$ and $\A p=0$,
the chain rules justified in Section~\ref{sec:lift} give
\[
 \Gamma_\A(p)=B\Theta B,\qquad
 \Diss=-\hs{\Hess\Prof(p)}{\Gamma_\A(p)}
       =\hs{B^{-1}}{B\Theta B}.
\]
Combining this calculation with \eqref{tar:metric} and
\eqref{tar:surface}, we obtain
\begin{equation}\label{tar:grams}
 \Sval=\hs{B}{Q},\qquad \Diss=\hs{B}{\Theta}.
\end{equation}
Each face has the same weight $W_{ij}$ in both traces.
Thus $\Diss/\Sval$ averages the squared length ratios
$|\diff_{\A} b_i-\diff_{\A} b_j|^2/\dist_{ij}^2$ with weights
$W_{ij}\dist_{ij}^2/\Sval$.

\begin{proposition}[The augmented mean]\label{diff:aug}
For interior masses as above, every $1$-Lipschitz observation
$\Phi$ on the sites satisfies almost everywhere
\begin{equation}\label{bv:augmented}
 \big\|\diff_{\A}(m_\Phi(p),\sqrt a\,\Sval)\big\|_*^2\le\Sval\Diss,
 \qquad m_\Phi(p)=\sum_i p_i\Phi(a_i).
\end{equation}
For $\Phi=\Id$ equality holds precisely when
\begin{equation}\label{diff:contact}
 \Theta=(\Diss/\Sval)Q .
\end{equation}
\end{proposition}
\begin{proof}
Put $\widetilde a_i=(\Phi(a_i),-\sqrt a\,b_i)$ and $z_i=\diff_{\A} b_i$,
using subscripts $ij$ for differences. Since $\diff_{\A} p=B\,\diff_{\A} b$
and $\diff_{\A}\Sval=-b^\top\diff_{\A} p$, we obtain from \eqref{tar:metric}
\[
 \diff_{\A}(m_\Phi(p),\sqrt a\,\Sval)
     =\sum_{i<j} W_{ij}\,\widetilde a_{ij}\otimes z_{ij}.
\]
Each tensor has nuclear norm $W_{ij}|\widetilde a_{ij}|\,|z_{ij}|$.
The weights refer to the original sites, while $\Phi$ can only
shorten the lifted edges. By the triangle inequality,
Cauchy--Schwarz and \eqref{tar:grams},
\[
 \big\|\diff_{\A}(m_\Phi(p),\sqrt a\,\Sval)\big\|_*
 \le\sum_{i<j}W_{ij}\dist_{ij}|z_{ij}|
 \le\sqrt{\Sval\Diss}.
\]
For $\Phi=\Id$, equality in Cauchy--Schwarz forces
$|z_{ij}|^2=(\Diss/\Sval)\dist_{ij}^2$ on every edge, since
$W_{ij}>0$. Polarizing from $\widetilde a_0=z_0=0$, we obtain
\eqref{diff:contact}.

Conversely, if $\Diss>0$, \eqref{diff:contact} gives a single
isometry $R$ between the two spans such that
$z_i=\sqrt{\Diss/\Sval}\,R\widetilde a_i$. Composing the differential
on the right with $R$, we obtain a positive semidefinite operator of trace
$\sqrt{\Diss/\Sval}\sum_{i<j}W_{ij}\dist_{ij}^2=\sqrt{\Sval\Diss}$.
This trace is a lower bound for the nuclear norm by duality.
The case $\Diss=0$ is immediate.
\end{proof}

\subsection{Second variation at fixed masses}\label{tar:fluxes}

In differentiating $\Diss=\hs{B}{\Theta}$ we must respect
$\A p=0$ for $p=\nabla\Lambda(b)$. Given a symmetric matrix $Y$,
we choose the drift $v_Y$ so that the operator acting on the
offsets annihilates the masses,
\begin{equation}\label{tar:drift}
 \mathcal L_Y=\tr(Y\Hess_b)+v_Y\cdot\nabla_b,\qquad
 \mathcal L_Yp=0,\qquad Bv_Y=-\nabla_b\hs{B}{Y}.
\end{equation}
In the last derivative we hold $Y$ fixed. Since $B$ is invertible,
$v_Y$ is uniquely determined and linear in $Y$. Taking $Y=\Theta$
in the chain rule for $\A p$ gives $\A b=v_\Theta$.

In Section~\ref{sec:scale} we shall prove the identity
\begin{equation}\label{fwd:bochner}
 \A\Diss=2\hs{B}{\Gamma_2^\A(b)}-\hs{\mathcal L_\Theta B}{\Theta}.
\end{equation}
Here $\Gamma_2^\A(b)$ is the matrix obtained by polarizing the
iterated carr\'e du champ
$\Gamma_2^\A(h)=\tfrac12\A\Gamma_\A(h)-\Gamma_\A(h,\A h)$. We pair $B$ with a matrix of measures to form the scalar
measure $\hs{B}{\boldsymbol\mu}=\sum_{ij}B_{ij}\mu_{ij}$.

The dimension term in \eqref{fwd:source} contributes
$2\delta|v_\Theta|_B^2$ to \eqref{fwd:bochner}. Together with the
second term, this gives the value at $\Theta$ of the quadratic form
\begin{equation}\label{tar:form}
 \mathcal B[Y,Y]=-\hs{\mathcal L_Y B}{Y}+2\delta|v_Y|_B^2
              =-\mathrm D^4\Lambda[Y,Y]+(1+2\delta)|v_Y|_B^2 ,
\end{equation}
where $|v|_B^2=v^\top Bv$ and
$\mathrm D^4\Lambda[Y,Y]=\sum_{i,j,r,l}\partial_{ijrl}\Lambda\,Y_{ij}Y_{rl}$.
Indeed, the drift contributes $-v_Y\cdot\nabla_b\hs{B}{Y}=|v_Y|_B^2$
by \eqref{tar:drift}.

For $Y\succeq0$ let $G_Y$ be an independent centered Gaussian
of covariance $Y$. Perturb the offsets and minimize again at
fixed masses $p$,
\[
 \min_c\{\E\Lambda(c+\sqrt{2t}\,G_Y)-c\cdot p\}.
\]
The minimizing offset $c(t)$ satisfies
$\E\nabla\Lambda(c(t)+\sqrt{2t}\,G_Y)=p$. The Gaussian average
has generator $\tr(Y\Hess_b)$, so differentiating at zero gives
$c'(0)=v_Y$ by \eqref{tar:drift}. By stationarity the derivative
of the minimum is $\E\hs{B(c(t)+\sqrt{2t}\,G_Y)}{Y}$, so its second
derivative at zero is $\hs{\mathcal L_Y B}{Y}$. The right derivatives
exist by the implicit function theorem, since $B\succ0$ and all
positive-order derivatives of $\Lambda$ are bounded.
Formula \eqref{tar:form} applies to every symmetric $Y$.

We next compute the mixed term needed to complete the square
along $Q$. Since $\nabla_b\Sval=-Bb$, differentiating
$\Sval=\hs{B}{Q}$ and using \eqref{tar:drift} gives
$-Bb=-Bv_Q+2aBb$, where $2aBb$ comes from differentiating $Q$.
Applying $\mathcal L_Y$ to $\Sval=\hs{B}{Q}$ and using
$\mathcal L_Y\Sval=-\hs{B}{Y}$, we obtain
\[
 -\hs{B}{Y}=\hs{\mathcal L_Y B}{Q}
                +2a\hs{B}{Y}-2a\,b^\top Bv_Y .
\]
Indeed, the drift in $\mathcal L_Y Q$ contributes $2a\,b^\top Bv_Y$,
while the mixed derivatives contribute $-4a\,b^\top Bv_Y$ by
symmetry of $\mathrm D^3\Lambda$ and \eqref{tar:drift}.
Since $\delta\lambda=a$, we polarize \eqref{tar:form} to obtain
\begin{equation}\label{trace}
 v_Q=\lambda b,\qquad \mathcal B[Q,Y]=\lambda \hs{B}{Y} .
\end{equation}

\paragraph{Variation of the interface weights.}
To prove positivity of $\mathcal B$, we adapt the argument of
Lu et al.~\cite[Appendix~B]{LuWangWangXiaZhang} to affinely independent
sites. We retain the contribution of the normal motion of each face
in their (B.2) to estimate the squared length ratios edge by edge.
\begin{proposition}\label{tar:joint}
For every symmetric $Y$,
\begin{equation}\label{tar:coercive}
 \mathcal B[Y,Y]\ge\delta |v_Y|_B^2+
 \sum_{i<j}\frac{\kappa_{ij}}{\sigma_{ij}^2}(\ell_{ij}^\top Y\ell_{ij})^2,\quad
 \frac{\kappa_{ij}}{\sigma_{ij}^2}
 =\frac{W_{ij}}{\dist_{ij}^2}\E_{ij}\frac{N+k}{N-1+|x|^2}.
\end{equation}
Here the formula for $\kappa_{ij}$ is for finite $N$, with expectation
under the normalized density on $S_{ij}$. For $N=\infty$ put $\kappa_{ij}=W_{ij}$.
\end{proposition}
\begin{proof}
Fix a face $S_{ij}=dn+K_0$, with $n=a_{ij}/\sigma_{ij}$,
$d=-(b_i-b_j)/\sigma_{ij}$ and $K_0\subset n^\perp$ convex.
Changing $b$ by $\tau(a_l\cdot u)_{l=1}^k$ translates the face by $-\tau u$.
Write $W(\tau)$ for its weight and $u=qn+u_T$ with $u_T\perp n$.
For finite $N$, set $R^2=N-1+(d-\tau q)^2$. Then, for some $c_0>0$,
\[
 W(\tau)^{-\delta}=G(R,\tau u_T),\quad
 G(R,z)=\left[c_0\int_{K_0}(R^2+|y-z|^2)^{-(N+k)/2}\dd y\right]^{-\delta}.
\]
On $R>0$ the $-1/(N+k)$ power of the integrand is the norm
of $(R,y-z)$. By the Borell--Brascamp--Lieb inequality, integration
over the $k-1$ tangential coordinates changes the exponent to
$-1/(N+1)=-\delta$, so $G$ is convex. This is immediate for $k=1$.
At $\tau=0$, $R^2=(N-1)\dist_{ij}^2/\sigma_{ij}^2$,
$R''=(N-1)q^2/R^3$ and
$G_R=\delta(N+k)GR\,\E_{ij}[(N-1+|x|^2)^{-1}]$.
Thus from $(W^{-\delta})''\ge G_R R''$ we deduce
\[
 W''\le (1+\delta)(W')^2/W
      -(\kappa_{ij}/\sigma_{ij}^2)(a_{ij}\cdot u)^2 .
\]
For $N=\infty$ the same bound follows by factoring out
$\exp(-(d-\tau q)^2/2)$ and applying Pr\'ekopa's theorem
to the tangential integral.

Write $Y=(A+A^\top)/2$. The skew part of $A$ drops out when
we contract with the third and fourth derivatives of $\Lambda$,
but it can change the first variation of an individual face.
We use this freedom to minimize the sum of the terms $(W')^2/W$.

Choose $u_i$ with $A_{il}=u_i\cdot a_l$ and put $u_0=0$.
Denote the rows of $A$ by $A_i$ and put $A_0=0$. On $S_{ij}$ take
$u=u_i-u_j$. The direction in offset space is then the row
difference $A_i-A_j$, and
$a_{ij}\cdot u=\ell_{ij}^\top Y\ell_{ij}$. Thus $Y$ fixes the
normal term in the estimate for $W''$.
Put $m_{ij}=W'_{ij}/W_{ij}=-m_{ji}$ for $i\ne j$ and $m_{ii}=0$.
By \eqref{tar:metric} and symmetry of the third and fourth derivatives,
\begin{equation}\label{tar:contractions}
 \sum_{i<j}W'_{ij}\ell_{ij}=-Bv_Y,\qquad
 \sum_{i<j}W''_{ij}=\mathrm D^4\Lambda[Y,Y].
\end{equation}
Indeed, the two contractions are $\sum_{r,l}\partial_l B_{ir}A_{rl}$
and $\sum_{i,j,r,l}\partial_{rl}B_{ij}A_{ir}A_{jl}$.

\emph{Choosing the skew part.}
The edge flow $h_{ij}(A)=\mathrm D W_{ij}(b)[A_i-A_j]=W_{ij}m_{ij}$
has prescribed divergence $\sum_{j\ne i}h_{ij}=-(Bv_Y)_i$ for $i>0$
by \eqref{tar:contractions}. The minimizing flow is the weighted
gradient $h_{ij}=-W_{ij}\ell_{ij}^\top v_Y$, since
\[
 \sum_{i<j} W_{ij}m_{ij}^2
 =|v_Y|_B^2+\sum_{i<j} W_{ij}(m_{ij}+\ell_{ij}^\top v_Y)^2 .
\]
To realize this gradient by choosing the skew part of $A$, it
suffices to prescribe $h_{ij}$ for $1\le i<j\le k$. The divergence
then fixes the edges through zero. For $k=1$ it already determines
the only edge.

Suppose $k\ge2$. Let $S$ be skew and extend it by a zero row and
column at index $0$. Allow $b_0$ to vary temporarily. For distinct indices
$T_{ijl}=\partial_{ijl}\Lambda=-\partial_l W_{ij}>0$, since differentiating
the mass of cell $i$ in $b_j,b_l$ integrates a positive density over
a triple tie. The $i$th and $j$th entries of $S_i-S_j$ both equal
$S_{ij}$. Since adding a common constant to the offsets leaves all
cells unchanged, we may subtract $S_{ij}$ from every entry of
this direction. Hence
\[
 h_{ij}(S)=\sum_{l\ne i,j}T_{ijl}(S_{ij}+S_{jl}+S_{li}),\qquad
 \sum_{1\le i<j\le k}S_{ij}h_{ij}(S)
 =\sum_{0\le i<j<l\le k}T_{ijl}(S_{ij}+S_{jl}+S_{li})^2 .
\]
Triangles through zero already give a positive definite form, since
$S_{ij}+S_{j0}+S_{0i}=S_{ij}$.
Thus the linear map $S\mapsto(h_{ij}(S))_{1\le i<j\le k}$ is invertible.
We can therefore choose $A=Y+S$ to realize the required gradient.
For related uses of rotations and of the cycle
space see Wang~\cite[Lemma~3.2]{WangSullivan} and
Xu~\cite[(3.15)--(3.17) and \S3.3]{XuMultiBubble}.

Now $\sum_{i<j}W_{ij}m_{ij}^2=|v_Y|_B^2$. Thus the positive terms
sum to $(1+\delta)|v_Y|_B^2$, leaving $\delta|v_Y|_B^2$ in
\eqref{tar:form}. The normal terms give the sum in \eqref{tar:coercive}.
\end{proof}
Edges through zero determine the diagonal of $Y$ and the remaining
edges determine its other entries. Hence $\mathcal B$ is positive definite.

\subsection{Harmonic extension in finite dimension}\label{sec:mult}

For the heat flow $\delta=0$ and we can go directly to Section~\ref{sec:lift}.
For $2<N<\infty$ the radial variable in \eqref{ext:warp} supplies
the dimension term with $\delta=1/(N+1)$.
Since we shall recover the curvature bound from the boundary
expansion in Section~\ref{local:source}, we first construct $H_r$
and derive this expansion for any nonpositive self-adjoint generator
$L$ of a conservative Markov semigroup on $L^2(X,\mm)$. Only the
last part of this subsection assumes a curvature bound.

For $f\in L^2(X)$ we seek $p(r)=H_r f$, twice continuously differentiable
in $L^2$ and continuous in $D(L)$ on the interior, satisfying
\begin{equation}\label{radial:eq}
 \widehat Lp=0,\qquad \sup_r\|p(r)\|_2<\infty,\qquad
 p(r)\longrightarrow f\quad\text{in }L^2\text{ as }r\to+\infty .
\end{equation}
The radial interval is $(0,\infty)$ for $K>0$ and $\R$ otherwise.
For $K<0$ we prescribe the same limit $f$ at $-\infty$ and
construct an even extension.

\paragraph{The spectral multipliers.}
For a spectral parameter $\mu\ge0$ of $-L$, consider
\[
 (w^N \psi_\mu')'=\mu w^{N-2}\psi_\mu,\qquad \psi_\mu(+\infty)=1.
\]
Write $r_*=0$ for $K\ne0$ and $r_*=-\infty$ for $K=0$.
When $K<0$ we impose $\psi_\mu'(0)=0$ and extend evenly.
In the other cases boundedness forces the flux $w^N \psi_\mu'$ to
vanish at $r_*$, since $w^{N-2}$ is integrable there and $w^{-N}$
is not. Thus
\begin{equation}\label{ext:flux}
 \psi_\mu'(r)=\mu w(r)^{-N}\int_{r_*}^r w(s)^{N-2}\psi_\mu(s)\dd s .
\end{equation}

First solve on $[b,M]$ with zero derivative at $b$ and value one
at $M$. Take $b=0$ for $K<0$ and otherwise let $b\downarrow r_*$.
The solution $v$ is nondecreasing in $r$ and $0<v\le1$, as is seen by
starting at $b$ with value one and dividing by the value at $M$.
By the flux formula with lower limit $b$,
\[
 0\le 1-v(r)\le\mu\int_r^\infty w(s)^{-N}
                 \int_{r_*}^s w(x)^{N-2}\dd x\dd s .
\]
The outer integrand is $O(e^{-2s})$ at $+\infty$ uniformly in the
truncation. As $M\to\infty$ and $b\to r_*$, local ODE compactness
gives a subsequential limit $0\le\psi_\mu\le1$ with trace one.
If $\psi_\mu$ vanished at an interior point (including $r=0$ for
the even extension), its derivative would vanish there as well,
contradicting uniqueness for the initial value problem.
For the difference $g$ of two bounded solutions, $(w^N(g^2)')'\ge0$.
Since the flux vanishes at $r_*$, $g^2$ is nondecreasing from
$r_*$ to $+\infty$, where it tends to zero.
Thus the solution is unique and the whole approximation converges.

\paragraph{Averaging the heat flow at a random time.}
A positive multiplier need not preserve nonnegative functions.
For fixed $r$ we show that the truncated solution $v(r,\mu)$ is
completely monotone in $\mu$.
By smooth dependence on $\mu$ in the initial value problem, the
functions $v_j=(-\partial_\mu)^j v$, $j\ge1$, have zero derivative
at $b$, vanish at $M$ and satisfy
\[
 (\partial_{rr}+N(w'/w)\partial_r-\mu w^{-2})v_j
    =-j w^{-2}v_{j-1},\qquad v_0=v .
\]
Applying the maximum principle inductively, we find $v_j\ge0$. Since $v(r,0)=1$,
Bernstein's theorem represents $v(r,\mu)$ as the Laplace transform
of a probability measure. Take a weak limit $\nu_r$ on $[0,\infty]$
along a subsequence. Its Laplace transform at $\mu>0$ is $\psi_\mu(r)$.
Since $1-\psi_\mu(r)\le C(r,K,N)\mu$ by the integral estimate above,
letting $\mu\downarrow0$ shows that $\nu_r([0,\infty))=1$.

The operator $H_r$ defined by
\[
 H_r f=\psi_{-L}(r)f=\int_{[0,\infty)}P_t f\dd\nu_r(t)
\]
is therefore self-adjoint and preserves positivity, constants and $\mm$.
The same law $\nu_r$ works for every observation, so we may
average the measures $(P_tu)_x$ against $\nu_r$ to define $(H_ru)_x$.

For a compact interior interval choose a slightly larger one $[b_1,b_2]$.
For large $\mu$ and sufficiently small $c>0$ the sum
$e^{-c\sqrt\mu(r-b_1)}+e^{-c\sqrt\mu(b_2-r)}$ is a supersolution of
the multiplier equation, since $w^{-2}$ is bounded below there
and $w'/w$ is bounded. It dominates $\psi_\mu$ at both endpoints.
We thus obtain exponential decay in $\sqrt\mu$ on the smaller interval.
By monotonicity and \eqref{ext:flux}, $|\psi_\mu'|\le C\mu \psi_\mu$
there, with reflection for $K<0$. From the ODE we deduce exponential decay
also for every radial derivative. Thus $H_r$ depends smoothly on $r$
as an operator from $L^2$ to $D((-L)^m)$ for every integer $m\ge1$.
By spectral calculus we obtain \eqref{radial:eq} and strong convergence at
the prescribed ends. For the difference $g$ of two solutions,
\[
 (w^N(\|g\|_2^2)')'=2w^N\|g'\|_2^2-2w^{N-2}\langle g,Lg\rangle\ge0.
\]
For $K\ge0$ boundedness at $r_*$ excludes negative flux. For $K<0$
the limits at both ends are zero. In either case $g=0$.

\paragraph{Boundary expansion.}
Near the initial data we need the first term in $s^2=a/w^2$
and a bound uniform in the spectral parameter. As $r\to+\infty$,
\begin{equation}\label{ext:asympt}
 \frac{\psi_\mu'}{s^2}\longrightarrow\frac{\mu}{1-a},\qquad
 \frac{1-\psi_\mu}{s^2}\longrightarrow\frac{\mu}{2(1-a)},\qquad
 |\psi_\mu'|+|1-\psi_\mu|\le C_{K,N}\mu s^2\quad(r\ge1).
\end{equation}
Indeed, $N>2$ implies $w^{N-2}\to\infty$. As $w'/w\to1$ and
$\psi_\mu\to1$, the integral in \eqref{ext:flux} divided by
$w^{N-2}$ tends to $1/(N-2)$ by l'H\^opital's rule. For the
uniform bound we simply use $\psi_\mu\le1$. To pass from the first
limit to the second we integrate from $r$ to infinity, observing
that $(s^2)'/s^2\to-2$.

By dominated convergence in the spectral representation, with
$s^2=T_K(t)\sim 2t$ for heat,
\begin{equation}\label{ext:leading}
 \frac{H_\xi f-f}{s^2}\longrightarrow\frac{Lf}{2(1-a)}
 \quad\text{in }L^2\quad(s\downarrow0,\ f\in D(L)).
\end{equation}
When $L$ generates the heat flow of a quadratic Cheeger energy,
the convergence holds in $W^{1,2}$ for $f\in D((-L)^{3/2})$,
as we see by applying the same argument to $(-L)^{1/2}f$.
No curvature bound is needed for \eqref{ext:leading}.

\paragraph{Regularity under the curvature bound.}
Assume now that $X$ is $\RCD(K,N)$. We first regularize the
initial data in time. For any $K$, take
$f=\int\zeta(t)P_t f_0\dd t$ with $f_0$ bounded and
$\zeta\in C_c^\infty(0,\infty)$. Since the support of $\zeta$
stays away from zero, integration by parts in $t$ gives
$L^i f=P_\epsilon g_i$ with a fixed $\epsilon>0$ and bounded $g_i$.
Thus $L^i H_r f=P_\epsilon H_r g_i$ has uniformly bounded
Lipschitz norm by \cite[(3.47)]{AGS}. Using \eqref{ext:flux}
in operator form,
\[
 \partial_r L^i H_r f=-w(r)^{-N}
       \int_{r_*}^r w(v)^{N-2} L^{i+1}H_v f\dd v ,
\]
we obtain the same bound on compact interior strips for the first
radial derivative, then for all higher derivatives by the equation.
Closed balls in $\operatorname{Lip}_b(X)$ are closed in $L^2$.
Integrating each derivative bound thus gives local Lipschitz
continuity of the preceding derivative in $\operatorname{Lip}_b(X)$,
hence smoothness.

When $K>0$ the opposite endpoint $r=0$ corresponds to complete
averaging. To estimate how fast each nonconstant mode disappears,
write $\mu/(aK)=\nu_\mu(\nu_\mu+N-1)$ with $\nu_\mu\ge0$.
We claim that for any two radii
\begin{equation}\label{ext:ratio}
 \frac{\psi_\mu(r)}{\psi_\mu(R)}\le
 \left(\frac{\tanh r}{\tanh R}\right)^{\nu_\mu},\qquad 0<r\le R .
\end{equation}
Indeed, for $v=\tanh^{\nu_\mu} r$ we obtain from the radial equation
\[
 (w^N(\psi_\mu'v-\psi_\mu v'))'
 =\nu_\mu(\nu_\mu+1)w^N(\cosh r)^{-2}\psi_\mu v\ge0.
\]
The expression being differentiated vanishes at zero by
\eqref{ext:flux}. Hence $\psi_\mu/v$ is nondecreasing. This proves
\eqref{ext:ratio} and, on letting $R\to\infty$, gives
$\psi_\mu(r)\le\tanh^{\nu_\mu}r$.

Rescale to $K=N-1$. We now take any $f\in L^2(X)$ and put
$\bar f=\int_X f\dd\mm$.
On a nontrivial source the diameter is at most $\pi$ and the first
positive eigenvalue is at least $N$ \cite[Theorem~1.5(1)]{HM}, so
$\nu_\mu\ge1$ on nonconstant modes. The space is compact by
doubling and completeness. With these bounds and $\mm(X)=1$,
we obtain from \cite[Propositions~7.1--7.2]{AHPT}
$\mu_j\gtrsim_N j^{2/N}$ and $\|\phi_j\|_{\operatorname{Lip}_b}
\lesssim_N\mu_j^{(N+2)/4}$ for the positive eigenvalues in increasing
order with multiplicity and $L^2$-normalized eigenfunctions.
The constant mode contributes precisely $\bar f$, also on a one-point space.
For $0<r\le1$, we have by \eqref{ext:flux}
$\psi_\mu'\le C_N\mu \psi_\mu/r$. We sum the nonconstant modes
using $\psi_\mu(r)\le\tanh^{\nu_\mu}r\le\tanh r\,(\tanh 1)^{\nu_\mu-1}$
and obtain
\begin{equation}\label{fin:margin}
 \|H_r f-\bar f\|_{\operatorname{Lip}_b}
       +r\|\partial_r H_r f\|_\infty
 \le C_N\tanh r\,\|f\|_2,\qquad 0<r\le1 .
\end{equation}
On compact interior strips the series converges in bounded Lipschitz
norm with all radial derivatives and powers of $L$.

For $f\ge0$ of positive mean, choose $r_0$ below the strip with
$H_{r_0}f\ge\bar f/2$ by \eqref{fin:margin}, and $M$ above it.
Let $v$ be the radial harmonic function on $[r_0,M]$ with endpoint
values $\bar f/2,0$. Testing the difference equation with $(H_r f-v)_-$
against $w^N\dd r\dd\mm$ gives $H_r f\ge v$, and $v$ has a positive
minimum on the strip. Thus each initial weight of positive mean
extends to a mass bounded away from zero on the strip.

\subsection{The Bochner inequality for the extension operator}\label{sec:lift}

To bound the source term in \eqref{fwd:bochner} we need a lower bound
on $\Gamma_2^\A$. We derive it from the Bochner inequality on $X$,
retaining the squares needed for stability in Section~\ref{sec:apps}.
Since the Laplacian of a gradient product may have a singular
part, we compare measures on $X$ at each time or radius. We use
functions smooth in $r$ or $t$ with values in the test algebra
\[
 \{h\in D(L)\cap\operatorname{Lip}_b(X):Lh\in W^{1,2}\cap L^\infty\},
\]
equipped with the sum of the bounded Lipschitz norm of $h$ and the
$W^{1,2}\cap L^\infty$ norm of $Lh$. The Cheeger form is strongly
local and quasi-regular. Under $\BE(K,\infty)$, we apply Savar\'e's
lemma \cite[(2.21) and Lemma~3.2]{Sav} to obtain $\Gamma_L(h)\in W^{1,2}
\cap L^\infty$ and a finite measure $\Gamma_2^L(h)$.
The map $(h,g)\mapsto\Gamma_L(h,g)$ is continuous into
$W^{1,2}\cap L^\infty$. Indeed, continuity into $L^1$ gives a closed graph in each
argument, so we can apply the closed graph theorem and uniform
boundedness.

For $h$ in the test algebra, $Lh\in W^{1,2}$, so the integrated Bochner
inequality applies with nonnegative tests in $D(L)$ having bounded
value and Laplacian \cite[Corollaries~2.3 and~4.18]{AGS},
\cite[Theorem~7 and Definition~4.7]{EKS}. Approximate a nonnegative
$\phi\in\operatorname{Lip}_b(X)$ by smooth heat averages near zero.
After one integration by parts we can pass to the limit by strong
$W^{1,2}$ convergence and uniform boundedness, obtaining
\[
 \int\phi\dd\Gamma_2^L(h)
 =-\tfrac12\int\Gamma_L(\phi,\Gamma_L(h))\dd\mm
   -\int\phi\,\Gamma_L(h,Lh)\dd\mm
 \ge\int\phi\big(K\Gamma_L(h)+(Lh)^2/N\big)\dd\mm .
\]
Bounded Lipschitz tests determine the order of finite measures.
On each slice we identify a function $g$ with the measure $g\,\mm$.
For $D=L,\widehat L$ or $\A$ we use the same convention
$2\Gamma_2^D(h)=D\Gamma_D(h)-2\Gamma_D(h,Dh)$ and polarize
for vector-valued $h$.

\begin{proposition}[Curvature of the extension]\label{fwd:lift}
At each interior value of $r$ or $t$, as measures on $X$, we have
\begin{equation}\label{fwd:source}
 \Gamma_2^\A(h)+(1+a)\Gamma_\A(h)\ge\frac a\lambda(\A h)^2,
 \qquad \lambda=1+2a .
\end{equation}
\end{proposition}
\begin{proof}
For finite $N$ put $\omega=w^{-2}$ and $\kappa=w'/w$ in \eqref{ext:warp}.
We substitute $\Gamma_{\widehat L}(h)=h_r^2+\omega\Gamma_L(h)$
in the definition of $\Gamma_2$. Since $\omega'=-2\kappa\omega$
and $\kappa'=1-\kappa^2=-aK\omega$, we can absorb the mixed terms
$-\omega'h_r Lh+2\omega'\Gamma_L(h,h_r)$ into two squares,
\begin{equation}\label{fwd:squares}
\begin{aligned}
 &\Gamma_2^{\widehat L}(h)+N\Gamma_{\widehat L}(h)
                -\frac{(\widehat Lh)^2}{N+1}\\
 &\quad=\frac N{N+1}\left(h_{rr}-\kappa h_r-\frac{\omega}{N} Lh\right)^2
           +2\omega\,\Gamma_L(h_r-\kappa h)\\
 &\qquad\quad+\omega^2\left(\Gamma_2^L(h)-K\Gamma_L(h)
                               -\frac{(Lh)^2}{N}\right).
\end{aligned}
\end{equation}
For example, after extracting $2\omega\Gamma_L(h_r-\kappa h)$
the coefficient of $\Gamma_L(h)$ is
$\tfrac12(\omega''+N\kappa\omega')+N\omega-2\kappa^2\omega=(N-1)\kappa'\omega=-K\omega^2$.
Multiplying by $a^2$, we recover the deficit in \eqref{fwd:source}
since $aN=1+a$ and $1/(N+1)=a/\lambda$.

For $N=\infty$, the terms involving $\partial_t h$ cancel.
By \eqref{clock},
$\Gamma_2^\A(h)=T_K^2\Gamma_2^L(h)-\tfrac12 T_K'\Gamma_\A(h)$.
Since $T_K'=2(1+KT_K)$, we obtain
\[
 \Gamma_2^\A(h)+\Gamma_\A(h)
   =T_K^2\big(\Gamma_2^L(h)-K\Gamma_L(h)\big).
\]
\end{proof}

\paragraph{Admissible weights.}
We call a vector of probability weights $f$ admissible if $p=H_\xi f$
has the test regularity above and takes values in a compact subset
of the open simplex on each interior strip. For finite $N$ and
$K>0$ this holds whenever the components have positive means,
by Section~\ref{sec:mult}.
For $N=\infty$ or $K\le0$ we use smooth heat averages
$f=\int\zeta(v)P_v f_0\dd v$, with $\zeta$ a smooth probability
density compactly supported in $(0,\infty)$ and all components of $f_0$
bounded below by a positive constant. Both averages preserve this
lower bound. For heat, replace $\zeta$ by
$(-1)^i\zeta^{(i)}$ to obtain $L^i f$ and split off a fixed positive
heat time to bound all $L^ip$ and their time derivatives in bounded
Lipschitz norm \cite[(3.47)]{AGS}. For finite $N$ use Section~\ref{sec:mult}.

On each interior strip we may cut off smooth functions near the
boundary of the simplex without changing them on the range of $p$.
In particular
$b(p)$ and $B(b(p))$ inherit the test regularity, since
\[
 L\psi(p)=\psi_i Lp_i+\psi_{ij}\Gamma_L(p_i,p_j)
 \in W^{1,2}\cap L^\infty
\]
with summation over repeated indices. On a simplex of positive
dimension, $\Sval$ is bounded away from zero on each such strip
by \eqref{tar:surface}. For functions with bounded derivatives
through order two, we obtain the weak chain rule by multiplying
the test function in each equation by the corresponding partial
derivative.

\subsection{The Bochner identity and its remainders}\label{sec:scale}

By \eqref{trace}, the coefficient of the orthogonal projection of
$\Theta$ onto $\R Q$ in the inner product $\mathcal B$ is
\[
 \frac{\mathcal B[\Theta,Q]}{\mathcal B[Q,Q]}
 =\frac{\hs{B}{\Theta}}{\hs{B}{Q}}=\frac{\Diss}{\Sval}.
\]
By Proposition~\ref{diff:aug}, $\Theta$ lies on this line precisely
at equality in \eqref{bv:augmented} for $\Phi=\Id$. For optimal
partitions we need $\Theta=Q$ itself.

In the product rule for $B_{ij}\Theta_{ij}$ only the second
factor can contribute a singular measure.

\begin{lemma}[Product rule on a slice]\label{weak:slice}
Let $p=H_\xi f$ for admissible simplex weights. Put $b=b(p)$ and $\Theta=\Gamma_\A(b)$.
Then $\A b=v_\Theta$, $\A B=\mathcal L_\Theta B$ as functions.
For each $H=\Theta_{ij}$, $\A H$ is a finite signed measure on
each interior slice. For $F=B_{ij}$ we have
\[
 \A(FH)=F\,\A H+\big(H\,\A F+2\Gamma_\A(F,H)\big)\mm,\qquad
 (\A H)^\perp=2s^4\big(\Gamma_2^L(b_i,b_j)\big)^\perp ,
\]
where $\perp$ denotes the part singular to $\mm$.
\end{lemma}
\begin{proof}
By the chain rule, for a smooth function $F$ of $b$ we have
$\A F=\hs{\Hess_b F}{\Theta}+\nabla_b F\cdot\A b$.
Taking $F=p_i$, we obtain $B\A b=-\nabla_b\hs{B}{Y}|_{Y=\Theta}$,
where we hold $Y$ fixed during differentiation. Inverting $B$ gives
$\A b=v_\Theta$. We then apply the same rule to each entry of $B$.
The spatial part of $\A$ is $s^2 L$. In $H$ the term
$s^2\Gamma_L(b_i,b_j)$ has a measure-valued Laplacian by polarization.
The remaining term $a\,\partial_r b_i\,\partial_r b_j$ in finite
dimension has an $L^2$ Laplacian. Parameter derivatives of $H$
are ordinary $L^2$ derivatives by Section~\ref{sec:lift}. This proves
the formula for the singular part. For the spatial product rule,
take a bounded Lipschitz test $\phi$. We pair $LH$ with $F\phi$
and $LF$ with $H\phi\in W^{1,2}$. On expanding the two gradient
products we obtain the asserted rule, with the continuous
representative of $F$ multiplying the measure $LH$. Ordinary
differentiation gives the parameter terms.

We can integrate these identities in the parameter. For each test
family $h$, the measure $\Gamma_2^L(h)-K\Gamma_L(h)\mm$ is nonnegative
and its mass $\int((Lh)^2-K\Gamma_L(h))\dd\mm$ is locally bounded
in the parameter. Its pairings with bounded Lipschitz
functions are continuous by Section~\ref{sec:lift}. By polarization we
therefore obtain weakly measurable mixed entries with locally bounded
total variation.
\end{proof}

\Needspace{13\baselineskip}
\begin{proposition}[Comparison of the Gram matrices]\label{thm:bochner}
Let $f$ be admissible probability weights on affinely independent sites.
Then $\Diss=\hs{B}{\Theta}$. With
\begin{equation}\label{fwd:src}
 R_{\rm src}=2\hs{B}{\Gamma_2^\A(b)+(1+a)\Theta
                         -\delta(\A b)(\A b)^\top}
\end{equation}
we have for every scalar $\alpha$, as measures in the interior,
\begin{equation}\label{fwd:master}
 (\A+1+\lambda)\Diss-\lambda(2\alpha \Diss-\alpha^2 \Sval)
   =R_{\rm src}+\mathcal B[\Theta-\alpha Q,\Theta-\alpha Q].
\end{equation}
Both terms on the right are nonnegative. More precisely the second
is bounded below by
\begin{equation}\label{tar:deviation}
 \delta|\A b-\lambda\alpha b|_B^2+
 \sum_{i<j}\frac{\kappa_{ij}\dist_{ij}^4}{\sigma_{ij}^2}
     \left(\frac{\Gamma_\A(b_i-b_j)}{\dist_{ij}^2}-\alpha\right)^2 .
\end{equation}
\end{proposition}

\begin{proof}
By Lemma~\ref{weak:slice} and the chain rule,
\begin{equation}\label{fwd:dual}
 \A b=v_\Theta,\qquad \A B=\mathcal L_\Theta B,\qquad
 -\A\Sval=\hs{\Hess E(p)}{\Gamma_\A(p)}=\hs{B}{\Theta}=\Diss.
\end{equation}
To eliminate the first derivatives of $\Theta$ from $\A\hs{B}{\Theta}$,
differentiate $\A p_i=B_{ij}\A b_j+(\partial_i B_{rs})\Theta_{rs}=0$
along the gradient of $b_i$ and sum over $i$,
\[
 0=\Gamma_\A(b_i,\A p_i)
 = B_{ij}\Gamma_\A(b_i,\A b_j)
  +\Gamma_\A(B_{ij},\Theta_{ij})+\hs{\A B}{\Theta} .
\]
Here differentiation of the coefficients contributes
$-|v_\Theta|_B^2+\mathrm D^4\Lambda[\Theta,\Theta]
=\hs{\A B}{\Theta}$ by symmetry. In the product rule for
$\A\hs{B}{\Theta}$, we expand $\A\Theta$ by the definition of
$\Gamma_2^\A(b)$. The first two terms on the right above then
occur with coefficient two. Replacing their sum by
$-\hs{\A B}{\Theta}$ proves \eqref{fwd:bochner} as a measure identity.
By Lemma~\ref{weak:slice} its singular part on each slice is
$2s^4\hs{B}{(\Gamma_2^L(b))^\perp}$.

To see positivity, let $\boldsymbol\mu$ be the matrix of measures
paired with $B$ in \eqref{fwd:src} and $\nu=\sum_{ij}|\mu_{ij}|$.
By \eqref{fwd:source} applied to $v\cdot b$,
$v^\top(\mathrm d\boldsymbol\mu/\mathrm d\nu)v\ge0$ off a common
null set for rational $v$, hence for all $v$ by continuity.
Pairing with $B\succ0$ gives $R_{\rm src}\ge0$.

Adding $(1+\lambda)\Diss$ to \eqref{fwd:bochner} and using
$\A b=v_\Theta$, we obtain from \eqref{tar:form}
\[
 (\A+1+\lambda)\Diss=R_{\rm src}+\mathcal B[\Theta,\Theta].
\]
By \eqref{tar:grams} and \eqref{trace},
$\mathcal B[\Theta,Q]=\lambda\Diss$ and
$\mathcal B[Q,Q]=\lambda\Sval$. Completing the square along $Q$
proves \eqref{fwd:master}. Finally we apply \eqref{tar:coercive}
to $Y=\Theta-\alpha Q$, for which $v_Y=\A b-\lambda\alpha b$.
\end{proof}

No derivative falls on $\alpha$ in \eqref{fwd:master}.
Taking the pointwise minimizer $\alpha=\Diss/\Sval$ and then
$\alpha=1$ gives, with $D_0=\Sval-\Diss$,
\begin{align}
 (\A+1+\lambda)\Diss-\lambda \Diss^2/\Sval
   &=R_{\rm src}+\mathcal B[\Theta-(\Diss/\Sval)Q,\Theta-(\Diss/\Sval)Q],
        \label{fwd:energy}\\
 (-\A+\lambda)D_0
   &=R_{\rm src}+\mathcal B[\Theta-Q,\Theta-Q]=:\mathcal R_0 .
        \label{fwd:fixed}
\end{align}
Since $\mathcal B$ is positive definite, the target term in
\eqref{fwd:energy} vanishes exactly when $\Theta$ is proportional
to $Q$. The one in \eqref{fwd:fixed} vanishes exactly when $\Theta=Q$.

For example, take $N=\infty$ and the sites $0,1$. Then
$b=\Phi_{\rm G}^{-1}(p)$, $B=\Sval$, $Q=1$ and
$\Diss=\Sval\Gamma_\A(b)$. The first target term always vanishes.
The second is $\Sval(1-\Gamma_\A(b))^2$. For constant $0<p<1$
we have $\Gamma_\A(b)=0$. On the standard Gaussian line with $K=1$,
take instead the indicator of the positive half-line as initial
weight. Mehler's formula gives $b=x/\sqrt{e^{2t}-1}$ and hence
$\Gamma_\A(b)=1$ locally at every $t>0$.

For regular simplex sites on a smooth manifold, \eqref{fwd:fixed}
is closely related to the Schwarz lemma calculation in
\cite[(3.11), (3.16)]{LuWangWangXiaZhang}. The coefficient
$1+2/(N+1)$ in \eqref{tar:form} now has two distinct origins.
One copy of the drift square comes from preserving the masses in
transport. The rest comes from the dimension term in \eqref{fwd:squares}.

\subsection{The upper bound on a simplex and heat interpolation}

We first prove \eqref{eq:plus} for simplex weights $f$ obtained
by smooth averaging over positive heat times and mixing in a
strictly positive constant probability vector.
By concavity, $0\le\ell=H_\xi\Prof(f)\le\Sval=\Prof(H_\xi f)$.
Put $y=\ell/\Sval$. Since $\A\Sval=-\Diss$, dropping the two
nonnegative terms on the right of \eqref{fwd:energy} gives
$(\A-\lambda\Diss/\Sval)(\Diss-\Sval)\ge0$.
At the initial data $y=1$. To retain the initial profile in
the comparison we add a term of the form $\Sval y^q$ to
$\Diss-\Sval$. Using $\A\ell=0$, we find
\[
 (\A-\lambda\Diss/\Sval)(\Sval y^q)
 =(q-1-\lambda)\Diss y^q+q(q-1)\Sval y^{q-2}\Gamma_\A(y).
\]
The first term vanishes for $q=q_N=1+\lambda$. Thus for
$h=\Diss-\Sval+\Sval y^{q_N}$, we obtain from \eqref{fwd:energy}
\[
 (\A-\lambda \Diss/\Sval)h\ge q_N\lambda \Sval y^{q_N-2}\Gamma_\A(y)\ge0 .
\]
It remains to show that $\mathcal W=\int_X h_+\dd\mm$ vanishes.
Since $y\le1$, we have $0\le h_+\le\Diss$.

On interior strips $h$ is bounded in $W^{1,2}(X)\cap L^\infty$, with one $L^2$
time derivative for heat and two $L^2$ radial derivatives otherwise.
Indeed, the chain rule bounds $L\Prof(f)$ and hence
$L\ell=H_\xi L\Prof(f)$ by contraction. By spectral calculus we have
$\int\Gamma(\ell)\dd\mm\le\int\Gamma(\Prof(f))\dd\mm$.
For finite $N$ the operator form of \eqref{ext:flux} bounds
$\partial_r\ell$ locally, and the equation then bounds
$\partial_{rr}\ell$. On each interior slice the left side of
$(\A-\lambda\Diss/\Sval)h\ge0$ acts continuously on $W^{1,2}$
through $-s^2\int\Gamma_L(h,\phi)\dd\mm$ and $L^2$ pairings.
The inequality extends from nonnegative bounded Lipschitz tests to nonnegative
Sobolev tests by truncation and heat smoothing. Take $\phi=\eta'(h)$
for a smooth convex approximation of the positive part with bounded
second derivative, $\eta=0$ on $(-\infty,0]$ and $0\le\eta'\le1$.
Since $h\eta'(h)\ge0$, we have by the chain rule
\[
 \int_X\A\eta(h)\dd\mm
 \ge\int_X\eta''(h)\Gamma_\A(h)\dd\mm\ge0 .
\]
Here the radial second derivative uses the one-dimensional Sobolev
chain rule in $L^1$. Testing in the parameter and passing to the
limit as $\eta(h)\to h_+$,
we obtain $\int_X\A h_+\dd\mm\ge0$ in distributions.

For heat, the spatial integral of $\A h_+$ is $-T_K\mathcal W'$,
so $\mathcal W$ is nonincreasing. By energy contraction,
$\mathcal W\le\int_X\Diss\dd\mm
\lesssim_f T_K(t)\sum_i\int_X\Gamma(f_i)\dd\mm$.
The right side tends to zero as $t\downarrow0$, so $\mathcal W=0$.

In finite dimension we must control both ends of the radial interval.
Write $L_r=\partial_{rr}+N(w'/w)\partial_r$ and $U=\int_X \Sval\dd\mm$.
Then $L_r\mathcal W\ge0$ and
$0\le\mathcal W\le\int_X \Diss\dd\mm=-a L_r U$.
Near each infinite end, test the last inequality with a cutoff
equal to one on intervals of increasing length and with fixed
transition widths. The image of the cutoff under the adjoint
$L_r^*$ is uniformly bounded in $L^1$,
since $w'/w$ is bounded and its derivative integrable there.
As $U$ is bounded, $\mathcal W$ is integrable at that end.

Since $\mathcal W$ is integrable at $+\infty$, its nondecreasing
flux $w^N\mathcal W'$ cannot be positive anywhere. For $K\le0$
the same argument at $-\infty$ excludes negative values.
For $K>0$ a negative value would force $\mathcal W$ to be unbounded
near zero since $w^{-N}$ is not integrable there. But
\eqref{fin:margin} bounds $s\,\diff_X p$ and $\partial_r p$ near
zero, so \eqref{fwd:dual} bounds $\Diss$ there as well.
Thus $\mathcal W$ is constant and hence zero.

\paragraph{Concavity in $\beta_K$.}
Let $N=\infty$ and fix $t>0$. Write $\Sval_\tau=\Prof(P_\tau f)$ and
$g_\tau=\hs{\Hess E(P_\tau f)}{\Gamma(P_\tau f)}$. For the interpolation
in \eqref{heat:concave} we have $\Psi_t'(\tau)=P_{t-\tau}g_\tau$
in $L^2$ by \eqref{fwd:dual}. To compare the slope at $\tau$ with
the chord from $r$ to $\tau$, we restart the heat flow at $P_r f$.
For $0\le r<\tau\le t$ we obtain
$T_K(\tau-r)g_\tau\le \Sval_\tau-(P_{\tau-r}\Sval_r)^2/\Sval_\tau$
by \eqref{eq:plus} and $L^1$ continuity at positive times.
Applying $P_{t-\tau}$ and using weighted Cauchy--Schwarz on the
quotient, we obtain
\[
 \Psi_t(\tau)^2-\Psi_t(r)^2\ge T_K(\tau-r)\Psi_t(\tau)\Psi_t'(\tau)
 =\frac{\beta_K(\tau)-\beta_K(r)}{\beta_K'(\tau)}
    \frac{\mathrm d}{\mathrm d\tau}\Psi_t(\tau)^2 .
\]
For fixed $r$, the slope of the chord from $r$ to $\tau$ in the
variable $\beta_K$ thus has nonpositive derivative in $L^1$.
Integrating in $\tau$ proves \eqref{heat:concave}. We shall use
in particular the chord joining the two endpoints,
\begin{equation}\label{intro:heatuse}
 \Psi_t(\tau)^2\ge \Psi_t(0)^2+
 \frac{\beta_K(\tau)}{\beta_K(t)}\big(\Psi_t(t)^2-\Psi_t(0)^2\big).
\end{equation}

At $p=P_t f$, we combine \eqref{bv:augmented} with \eqref{eq:plus}
to obtain
\begin{equation}\label{diff:multi}
 T_K(t)\|\diff_X m(p)\|_*^2\le \Sval_t \Diss_t
 =T_K(t)\Sval_t\hs{\Hess E(p)}{\Gamma(p)}
 \le \Sval_t^2-(P_t\Prof(f))^2 .
\end{equation}
For the sites $0,1$ this is the Bakry--Ledoux inequality
\cite{BakryLedoux}. The middle term divided by $\Sval_t^2$ is
$T_K(t)\Gamma(\Phi_{\rm G}^{-1}(p_1))$.

\subsection{Approximation by simplex kernels}\label{sec:approx}

Approximation by finite supports may leave the sites affinely
dependent, so we lift them to a larger space and project back.
For measure-valued maps with $\bar u,\bar u'\in\mathcal P_2(\R^k)$ we measure
the error by
\[
 \dist_2(u,u')^2=\int_X W_2^2(u_x,u'_x)\dd\mm(x).
\]
We use $W_2^2(u,u')$ for the function
$x\mapsto W_2^2(u_x,u'_x)$. Write $\rho_k=\operatorname{Law}(Z_{N,k})$
and $c_k=\|Z_{N,k}\|_2$.
Both $P_t$ and $H_r$ act on measure-valued maps by averaging
the measures $u_x$ linearly. Their transition kernels exist by disintegration of the
joint law with marginals $\mm$ and pairings $\int gPh\dd\mm$,
where $P$ denotes either operator.

\begin{proposition}\label{fwd:general}
For each such $P$, including the identity and the projection onto constants, we have
\begin{equation}\label{fwd:coupling}
 |\Prof(Pu)-\Prof(Pu')|^2\le c_k^2 W_2^2(Pu,Pu')
                         \le c_k^2 P[W_2^2(u,u')] .
\end{equation}
There are measure-valued maps $u_l$ with admissible simplex weights in possibly
larger spaces such that, uniformly in $P$,
\[
 \|\Prof(Pu_l)-\Prof(Pu)\|_2+\dist_2(P((\pi_l)_\#u_l),Pu)\longrightarrow0 ,
\]
where $\pi_l$ is projection onto the original $\R^k$.
\end{proposition}
\begin{proof}
Take an optimal pair $(Z,V)$ in \eqref{intro:S} for $\alpha$.
Along the common marginal $V\sim\alpha$, glue it to an optimal
coupling $(V,V')$ of $\alpha$ and $\beta$. Then
$\Prof(\alpha)-\Prof(\beta)\le\E[Z\cdot(V-V')]\le c_kW_2(\alpha,\beta)$.
Interchanging the laws proves the first bound in \eqref{fwd:coupling}.
For the second, we average both marginals with the same transition
kernel. Integrating the dual transport inequalities against this
kernel gives $W_2^2(Pu,Pu')\le P[W_2^2(u,u')]$. By Jensen's inequality,
$|P\Prof(u)-P\Prof(u')|^2\le c_k^2P[W_2^2(u,u')]$.

If $\bar u$ is a point mass, $u$ is a constant kernel almost everywhere.
The approximation is then exact on a simplex of dimension zero.
Otherwise choose a dense sequence $(y_i)$ in $\supp\bar u$ and let
$T_h$ select a nearest point among its first $h$ terms, breaking
ties by index. For $(T_h)_\#u$ the squared $\dist_2$ error is at most
$\int|T_h y-y|^2\dd\bar u$, which tends to zero by dominated
convergence since $|T_h y-y|^2\le|y-y_1|^2$.
If the support is finite, repeat sites after exhausting it, allowing
zero weights before regularization.
For fixed $h$, mix a small proportion of a strictly positive
constant probability vector into the weights $p_i$ and average
over short heat times with a smooth density. The resulting
weights $p'_i$ converge to $p_i$ in $L^1$ as we remove these
two perturbations. Matching the common masses bounds the squared cost by
$\tfrac12\max_{i,l}|y_i-y_l|^2\sum_i|p'_i-p_i|$. By \eqref{fwd:coupling}
we can make both the $\dist_2$ error from smoothing and the $L^2$
error in the profiles at most $1/h$.

Finally lift $y_i$ to $(y_i,\tau\mathbf e_i)$ in $\R^{k+h}$.
The lifts are affinely independent even for repeated sites.
Coupling each label to its lift costs $\tau^2$, so by isometric
invariance and \eqref{fwd:coupling} the profile changes by at most
$\tau c_{k+h}$ even after averaging by any $P$.
Since $c_{k+h}^2=(k+h)/(1-a)$, take $\tau=\tau_h>0$
with $\tau_h\sqrt h\to0$.
Projection removes the lift exactly. By \eqref{fwd:coupling}
and invariance of $\mm$, the projected laws converge in $\dist_2$
uniformly in $P$. Jensen's inequality gives the same uniform
convergence in $L^2$ for the means of all $1$-Lipschitz observations.
\end{proof}

In particular $\Prof(H_\xi u)$ is continuous in $L^2$ in the
interior, with limit $\Prof(u)$ as $s\downarrow0$. For $K>0$
its limit at the opposite end is $\Prof(\bar u)$. Both statements
follow first on finite supports by strong continuity, using ergodicity
for the heat flow and \eqref{fin:margin} for the radial limit, then by
approximation.

\begin{proof}[Completion of the proof of Theorems~\ref{thm:comparison} and~\ref{thm:refined}]
If $\bar u$ is a point mass, all profiles and differentials vanish.
Otherwise take the approximations $u_l$ of Proposition~\ref{fwd:general}.
For each fixed triple of times the interpolated profiles converge
strongly in $L^2$, so their squares converge in $L^1$. This proves
\eqref{heat:concave} almost everywhere for that triple and in
particular gives \eqref{intro:heatuse}. In \eqref{diff:multi}
we project the means onto the original space, which can only
decrease the nuclear norm of their differentials. Since $P_t$
maps $L^2$ continuously into $W^{1,2}$ for each $t>0$, the projected
means at time $t$ converge strongly in $W^{1,2}$. Passing to the
limit in the two outer terms gives \eqref{intro:bl}.

On a fixed simplex we can retain the middle term of \eqref{diff:multi}.
Smooth and mix the weights without lifting. At fixed $t>0$ the
evolved weights and their differentials converge almost everywhere
along a subsequence. By continuity of $p\mapsto\Hess E(p)$ we
obtain the bound wherever the limit is interior.

For the remaining inequalities put $\Sval_l=\Prof(H_\xi u_l)$ and
$\Diss_l=-\A\Sval_l$. On each interior strip $\Sval_l\to\Sval$
strongly in $L^2$ and $0\le\Diss_l\le\Sval_l$ ensures weak compactness
of the dissipations in $L^2$. Testing the equation identifies every
weak limit with $\Diss=-\A\Sval$, so $0\le\Diss\le\Sval$.
We also have $H_\xi\Prof(u_l)\to\ell$ strongly in
$L^2$ by contraction. We can therefore pass to the limit in
\eqref{eq:plus}, since $\Sval(\ell/\Sval)^{q_N}$, extended by zero
at the origin, is Lipschitz on $0\le\ell\le\Sval$.

For \eqref{comp:main} fix a bounded measurable $\alpha$ before
passing to the limit. Dropping the nonnegative right side of
\eqref{fwd:master} leaves a linear inequality in $\Sval_l,\Diss_l$,
which passes to the limit against $\phi(x)\chi(\xi)$ for
nonnegative $\phi$ in the test algebra and nonnegative smooth
$\chi$ compactly supported in the interior.
For a nonnegative spatial test in $D(L)$ we first apply a smooth
heat average to bounded truncations. At fixed smoothing scale we can
remove the truncation in the graph norm by spectral calculus, and
then let the smoothing scale tend to zero. This is legitimate since
after moving $\A$ to the test all coefficients are in $L^2$.
We now take $\alpha=\Diss/\Sval$ on $\{\Sval>0\}$ and zero
elsewhere. Since $0\le\alpha\le1$, this proves \eqref{comp:main}.

For the lower bound in \eqref{eq:D}, use $\Phi\circ\pi_l$ on
the lifted sites. This observation remains $1$-Lipschitz
and its means converge in $L^2$ by the projected Wasserstein bound.
By Proposition~\ref{diff:aug} the differentials of the augmented
means are bounded in $L^2$ by $\|\Sval_l\|_2$ on each strip.
The spatial Sobolev differential and, in finite dimension, the
radial weak derivative are closed there, since $s$ is bounded
above and away from zero. Thus the strong limit of the functions
identifies every weak limit of their differentials with
$\diff_{\A}(H_\xi m_\Phi(u),\sqrt a\,\Sval)$. The constraint
$0\le \Diss\le \Sval$, $\|D\|_*^2\le \Sval \Diss$ is closed and convex in
$(\Sval,\Diss,D)$, since $\sqrt{\Sval \Diss}$ is concave on the positive quadrant.
It is therefore weakly closed in $L^2$, proving \eqref{eq:D}.
\end{proof}

The individual remainders in \eqref{tar:deviation} do not enter
the passage to the limit. In Section~\ref{sec:apps} we use them
directly on the original nondegenerate simplices.

\section{Variation and prescribed distributions}\label{sec:bv}

Let $X$ be a nontrivial $\RCD(K,N)$ probability space, $2<N\le\infty$,
and write $\Prof=\Prof_N$. For a graph kernel $\delta_f$ the profile
starts at zero. We shall recover the total variation of $f$ from
its rate of growth for any $K$. When $K>0$, the value at complete
averaging will give a lower bound depending only on the law of $f$.

\subsection{Total variation as a boundary value}\label{sec:flux}

For $f\in L^2(X,\mm;\R^k)$ we use the relaxation
\begin{equation}\label{bv:relax}
 V_\mm(f)=\inf_{f_l\to f\ \mathrm{in}\ L^2}
       \liminf_l\int_X\|\diff_X f_l\|_*\dd\mm,\qquad
 \|\diff_X f_l\|_*=\tr\sqrt{\Gamma(f_l)},\quad
 f_l\in W^{1,2}(X;\R^k),
\end{equation}
where $\Gamma(f_l)$ is the matrix of gradient products. This is total
variation for the nuclear norm \cite{Holt}. In \eqref{bv:relax} we
may restrict the infimum to bounded Lipschitz maps with bounded
Laplacian. Indeed, componentwise truncation followed by averaging
over short positive heat times with smooth weights approximates
each competitor in $W^{1,2}$. The costs converge as well, since
$\|\cdot\|_*\le\sqrt k\,\|\cdot\|_{\mathrm{HS}}$.

For scalar $f\in L^2$ this agrees with the usual variation.
We approximate each competitor in $W^{1,2}$ by Lipschitz functions with slopes
converging in $L^2$ to obtain $|\mathrm D f|(X)\le V_\mm(f)$
\cite[Theorem~6.3]{AGSch}. For indicators the reverse inequality follows
from the Lipschitz approximation in \cite[(29)]{DPMS}. The approximants
take values in $[0,1]$, so their squared error is bounded by their
absolute error. For $0\le f\le M$,
write $f=\int_0^M\one_{\{f>s\}}\dd s$ in $L^2$.
By Jensen's inequality for the convex lower semicontinuous functional
$V_\mm$, homogeneity and coarea \cite[(31)]{DPMS},
$V_\mm(f)\le\int_0^M\operatorname{Per}(\{f>s\})\dd s=|\mathrm D f|(X)$.
For general $f$ we translate its truncations to make them nonnegative and pass to the limit.

\paragraph{A common parameter for the two averages.}
We recover the initial data as $t\downarrow0$ for heat and as
$r\to\infty$ in finite dimension. In both cases $s\downarrow0$.
To put the two limits at the same end of the parameter interval, set
\[
 c=\sqrt{K+s^{-2}}=
 \begin{cases}
 w'(r)/\sqrt a & N<\infty,\\
 e^{Kt}/\sqrt{T_K(t)} & N=\infty .
 \end{cases}
\]
For finite $N$ and $K<0$ use the positive half of the even extension.
Thus $c>\sqrt{\max(K,0)}$ and $c\to\infty$ as $s\downarrow0$.
Since $\partial_r c=1/s$ in finite dimension and
$\partial_t c=-c/s^2$ for the heat flow, we obtain, with primes
denoting derivatives in $c$,
\[
 \int_X\A\Sval\dd\mm=\mathcal L U,\qquad
 \mathcal L U=a(c^2-K) U''+(1+2a)cU',\qquad U=\int_X \Sval\dd\mm .
\]

Integrating the upper bound in \eqref{eq:D} gives $U+\mathcal L U\ge0$.
Subtracting $(a(c^2-K)U')'$ cancels the second derivative and
leaves $U+cU'=(cU)'$. Thus
\begin{equation}\label{true:flux}
 \mathcal J=cU+a(c^2-K) U',\qquad
 \mathcal J'=U+\mathcal L U=\int_X(\Sval-\Diss)\dd\mm\ge0 .
\end{equation}
The flux $\mathcal J$ has a locally absolutely continuous
representative. For heat it equals $cU$. In finite dimension
\begin{equation}\label{flux:factor}
 ((c^2-K)^\alpha U)'=\frac1a (c^2-K)^{\alpha-1}\mathcal J,\qquad
 \alpha=\frac1{2a}=\frac{N-1}2 .
\end{equation}

\begin{proposition}[Boundary formula]\label{lem:boundaryflux}
For every measure-valued map $u$ with $\bar u\in\mathcal P_2(\R^k)$,
\begin{equation}\label{true:per}
 \sup_c\mathcal J(c)=\lim_{s\downarrow0}(1-a)\frac Us
 =\begin{cases}
 V_\mm(f) & u=\delta_f,\\
 +\infty & \text{otherwise}.
 \end{cases}
\end{equation}
In particular $\mathcal J\le\operatorname{Per}(E)$ for $f=\one_E$.
\end{proposition}
\begin{proof}
The first equality follows from $sc\to1$ for the heat flow. For
finite $N$, integrate \eqref{flux:factor} from a fixed interior
point $c_0$ to $c$. Since $N>2$,
\[
 \frac1a\int_{c_0}^c (v^2-K)^{\alpha-1}\dd v
 \sim\frac{(c^2-K)^{\alpha-1/2}}{1-a}.
\]
After division by this integral the term at $c_0$ vanishes
in the limit, and the weighted average of the nondecreasing flux
tends to its supremum. Now use $(c^2-K)^{1/2}=1/s$.

The profile is strictly concave under mixtures. By Brenier's
theorem~\cite{Brenier}, a mixture of optimal couplings in
\eqref{intro:S} can be optimal only if the two maps agree
$\rho_k$-almost everywhere. Splitting a non-Dirac law into two
distinct conditional laws thus shows its profile is positive.
Hence $U\to\int_X\Prof(u_x)\dd\mm(x)$ by Proposition~\ref{fwd:general},
with a positive limit unless $u$ is a graph.

\paragraph{Upper bound for a graph.}
Take $u=\delta_f$ with $f$ bounded Lipschitz and $Lf$ bounded.
Applying \eqref{ext:leading} to the components and their products, we obtain
\[
 D_s(x):=\int(y-f(x))(y-f(x))^\top\dd(H_\xi\delta_f)_x(y)
       =\frac{s^2}{1-a}\Gamma(f)(x)+o_{L^2}(s^2).
\]
In \eqref{intro:S} subtract $f(x)$ from the second variable and
apply Cauchy--Schwarz in an eigenbasis of $D_s(x)$. Since the first
variable is centered with variance $1/(1-a)$ in each unit direction,
\[
 \frac{(1-a)\Sval}{s}\le\sqrt{1-a}\,\tr\sqrt{D_s/s^2}
       \longrightarrow\|\diff_X f\|_*\quad\text{in }L^1 .
\]
Indeed the upper bound converges in measure and is bounded in $L^2$
by $(\tr\sqrt M)^2\le k\tr M$ for $M\ge0$.

To pass to the relaxation, write $\sup_c\mathcal J(c)$ as the
supremum over smooth compactly supported probability densities
$\chi$ in the parameter interval of the integrals
\[
 \int\chi\mathcal J\dd c=\int\big(c\chi-a((c^2-K)\chi)'\big)U\dd c .
\]
Each is continuous in $f$ for the $L^2$ norm by \eqref{fwd:coupling}.
Thus the supremum is lower semicontinuous and bounded by $V_\mm(f)$.

\paragraph{Lower bound from the mean.}
To recover the derivative in the flux, take $\Phi=\Id$ in
\eqref{eq:D} and pair with a block diagonal contraction.
Maximize the spatial pairing with $\diff_X H_\xi f$ and take
$-1$ on the radial block, contributing $-a\,\partial_r\Sval$
since the last coordinate is $\sqrt a\,\Sval$. Omitting this block
for heat and using $\partial_r\Sval=s^{-1}\partial_c\Sval$ otherwise,
we obtain
\[
 s\|\diff_X H_\xi f\|_*-a s^{-1}\partial_c \Sval
 \le\sqrt{\Sval \Diss}\le \Sval .
\]
Dividing by $s$, using $s^{-2}=c^2-K$ and integrating over $X$,
we find for almost every scale
\begin{equation}\label{flux:mean}
 V_\mm(H_\xi f)\le \mathcal J+(s^{-1}-c)U .
\end{equation}
The last term tends to zero since $s^{-1}-c=-K/(s^{-1}+c)$ and
$U$ is bounded. Now $H_\xi f\to f$ in $L^2$, so by lower semicontinuity
we obtain the reverse inequality in \eqref{true:per}.
\end{proof}

For comparison, when $K>0$, $N=\infty$ and $0\le f\le1$,
\cite[Proposition~4.1]{HanJMPA} gives monotonicity of
$\int_X\sqrt{I_{K,\infty}(P_t f)^2+|\diff_X P_t f|^2}\dd\mm$.
\paragraph{Proof of the gradient estimate \eqref{eq:G}.}
Take $N=\infty$ and $f\in W^{1,2}(X;\R^k)$. Write
$g=\|\diff_X f\|_*$ and $q_t=\Prof_\infty(P_t\delta_f)/\sqrt{\beta_K(t)}$.
Since $\Prof_\infty(\delta_f)=0$, we deduce from \eqref{intro:bl} and
\eqref{intro:heatuse} that for $0<\tau<t$,
\[
 e^{Kt}\|\diff_X P_tf\|_*\le q_t\le P_{t-\tau}q_\tau .
\]
The lower bound at time $\tau$ tends to $g$ in $L^2$ by strong
continuity in $W^{1,2}$. Since $c=1/\sqrt{\beta_K(\tau)}$,
\eqref{true:per} and \eqref{bv:relax} give
\[
 \int_X g\dd\mm\le\lim_{\tau\downarrow0}\int_X q_\tau\dd\mm
 =V_\mm(f)\le\int_X g\dd\mm .
\]
Thus $q_\tau-e^{K\tau}\|\diff_X P_\tau f\|_*\ge0$ tends to zero in $L^1$.
Letting $\tau\downarrow0$ in $q_t\le P_{t-\tau}q_\tau$, we obtain \eqref{eq:G}
by strong continuity in $L^1$. Both bounds now converge to $g$
in $L^2$ as $t\downarrow0$, so the same holds for $q_t$.

\subsection{The lower bound and attainment}\label{sec:scales}

For the remainder of this section we take $K>0$ in the
$\RCD(K,N)$ condition. As $c\downarrow\sqrt K$,
$H_\xi u$ tends to $\eta=\bar u$ and $U\to U_\eta:=\Prof_N(\eta)$.
By \eqref{true:flux} and concavity, $0\le\mathcal J'\le U\le U_\eta$,
so $\mathcal J$ has a finite limit. For heat $\mathcal J=cU\to
\sqrt K\,U_\eta$. In finite dimension any other limit would imply that
$U'=(\mathcal J-cU)/(a(c^2-K))$ has a nonintegrable pole at
$\sqrt K$, contradicting convergence of $U$.
Comparing the two ends by \eqref{true:per}, we obtain
\[
 \Prof_{K,N}(\eta)=\sqrt K\,U_\eta\le\sup_c\mathcal J(c)=V_\mm(f)
 \qquad\text{if }u=\delta_f .
\]
Taking the infimum proves the isoperimetric comparison \eqref{intro:bv}.

\paragraph{Compactness and attainment.}
To see that a finite infimum is attained, we need a uniform
approximation for maps of bounded variation. We use $H_\xi^2 f$,
since its error can be estimated by sampling twice from the same local law. Put
$\nu_x=(H_\xi\delta_f)_x$, $U_f(\xi)=\int_X\Prof_N(\nu_x)\dd\mm(x)$
and $C_N=2/\E|Z_{N,1}|$. We claim that
\begin{equation}\label{true:compact}
 \|f-H_\xi^2 f\|_1
 \le\int_X\iint|y-z|\dd\nu_x(y)\dd\nu_x(z)\dd\mm(x)
 \le C_N U_f(\xi).
\end{equation}
Indeed the joint law of two independent samples from $H_\xi(x,\cdot)$
given $x\sim\mm$ is $\mm(\dd x_1)H_\xi^2(x_1,\dd x_2)$ by symmetry.
We now apply Jensen's inequality to obtain the first bound. For the second, take
independent $Y,Z\sim\nu_x$ and an independent $G\sim\rho_k$.
Couple $G$ with whichever of $Y,Z$ has the larger scalar product
with $G$. For fixed distinct $Y,Z$ the symmetry of $G$ gives each point
probability $1/2$ of being chosen. Thus the selected point has law $\nu_x$ and
\[
 \Prof_N(\nu_x)\ge\E\max(G\cdot Y,G\cdot Z)
 =\tfrac12\E|G\cdot(Y-Z)|=\E|Y-Z|/C_N .
\]
Since $X$ is also $\RCD(K,\infty)$, we may use the heat flow in
\eqref{true:compact}, with $H_\xi^2=P_{2t}$.
Then $U_f(t)\le V_\mm(f)/c$ by \eqref{true:per}. At fixed $t>0$,
$P_{2t}$ maps uniformly bounded families to uniformly Lipschitz ones
\cite[(3.47)]{AGS}, precompact in $L^1$ by tightness and
Arzel\`a--Ascoli on compact sets. As $c\to\infty$ when $t\downarrow0$,
\eqref{true:compact} gives uniform approximation on families with
bounded $\|f\|_\infty+V_\mm(f)$. Such families are therefore
precompact in $L^1$ and hence in $L^2$.

For maps of a common law $\eta\in\mathcal P_2(\R^k)$, truncating
each coordinate to $[-R,R]$ does not increase variation by
\eqref{bv:relax}. The squared $L^2$ error is bounded by
$\int_{\{|y|>R\}}|y|^2\dd\eta(y)$, independently of the map.
Thus any minimizing sequence of bounded variation has an $L^2$
convergent subsequence. The law passes to the limit and variation
is lower semicontinuous, so $\Prof_X(\eta)$ is attained whenever finite.

\subsection{Comparison at one scale}\label{sec:onescale}

If the two endpoint values agree, monotonicity forces
$\mathcal J=\sqrt K\,U_\eta$ throughout.
Solving \eqref{true:flux} with $U(\sqrt K)=U_\eta$, we find
$U=U_\eta h_N$ with
\begin{equation}\label{bv:h}
 h_N(r)=\frac{N-1}{\sinh^{N-1}r}\int_0^r\sinh^{N-2}v\dd v
 \quad(N<\infty),\qquad
 h_\infty(t)=\sqrt{1-e^{-2Kt}} .
\end{equation}
For finite $N$ use \eqref{flux:factor} with $c=\sqrt K\cosh r$.
Here $\mathcal J/\sqrt K=\cosh r\,U+a\sinh r\,\partial_r U$, as in
\cite[(4.16), (4.18)]{LuWangWangXiaZhang} up to normalization after
spatial averaging and the change $\sinh r=1/\sinh t$.

To detect equality at a single scale, put
\begin{equation}\label{obs:notation}
 J(z)=\mathcal J(c)/\sqrt K,\qquad z=\frac{c^2-K}{K}=\frac1{Ks^2},
 \qquad\Delta_\xi(u)=\frac{U(\xi)}{h_N(\xi)}-U_\eta .
\end{equation}
Both $z$ and $c$ increase towards the data, and $J(0)=U_\eta$.

For heat $\Delta_t=J(z)-J(0)$ with $z=(e^{2Kt}-1)^{-1}$.
In finite dimension $z=\sinh^2 r$. Integrating \eqref{flux:factor}
from $\sqrt K$ for $U$ and $h_N$, we obtain
\begin{equation}\label{obs:finite}
 \Delta_R=\big\langle J(\sinh^2 r)-J(0)\big\rangle_R,\qquad
 \langle g\rangle_R:=
 \frac{\int_0^R g(r)\sinh^{N-2}r\dd r}{\int_0^R\sinh^{N-2}r\dd r}.
\end{equation}
The average in \eqref{obs:finite} preserves monotonicity.
To compare rates of growth, we average the argument of $J$ with
the same weight. This gives the scale
\begin{equation}\label{obs:mean}
 \zeta_R=\langle\sinh^2 r\rangle_R\quad(N<\infty),\qquad
 \zeta_t=(e^{2Kt}-1)^{-1}\quad(N=\infty).
\end{equation}
\begin{theorem}[Comparison at one scale]\label{thm:scales}
Let $X$ be an $\RCD(K,N)$ probability space with $K>0$ and $2<N\le\infty$.
For any measure-valued map $u$ of average $\eta\in\mathcal P_2(\R^k)$,
$\Delta_\xi(u)$ is nondecreasing and concave in each of the scales
$\zeta_\xi$ and $z$, with value zero at complete averaging. In particular,
\begin{equation}\label{intro:transfer}
 0\le\Delta_{\xi_1}(u)\le\Delta_{\xi_2}(u)
 \le\frac{\zeta_{\xi_2}}{\zeta_{\xi_1}}\Delta_{\xi_1}(u)
 \qquad(0<\zeta_{\xi_1}<\zeta_{\xi_2}).
\end{equation}
At the other end,
\begin{equation}\label{obs:perimeter}
 \lim_{\zeta_\xi\to\infty}\Delta_\xi(u)=
 \begin{cases}
 (V_\mm(f)-\Prof_{K,N}(\eta))/\sqrt K & u=\delta_f,\\
 +\infty & \text{otherwise}.
 \end{cases}
\end{equation}
Thus $\Delta_\xi(u)=0$ at one interior scale precisely for graph
kernels of maps with $V_\mm(f)=\Prof_{K,N}(\eta)$. For finite $N$,
equality of $U/h_N$ at two distinct positive radii is equivalent
to the same condition.
\end{theorem}

\begin{proof}
The averages in \eqref{obs:finite} and \eqref{obs:mean} preserve
limits at zero by continuity and at infinity by the infinite total
weight. Apply \eqref{true:per}. For heat use $\mathcal J=cU$.

\emph{The normalized derivative.}
Integrating \eqref{comp:main} over $X$ and using
$\mathcal J'=U+\mathcal L U$ and $\mathcal L U=-\int_X\Diss\dd\mm$,
we obtain in distributions
\begin{equation}\label{obs:flux}
 (\lambda-\mathcal L)\mathcal J'\ge
 \lambda\int_X (\Sval-\Diss)^2/\Sval\dd\mm\ge0 .
\end{equation}
Since $\mathcal L c=\lambda c$, we divide $\mathcal J'$ by $c$.
We claim that $G(z):=2J'(z)=\sqrt K\,\mathcal J'(c)/c$ is
nonincreasing. For heat the left side of \eqref{obs:flux} is
$-c^2\partial_c(\mathcal J'/c)$. In finite dimension, changing
variables to $c=\sqrt K\cosh r$ gives
$\mathcal L=a(\partial_{rr}+N\coth r\,\partial_r)$. Thus
\begin{equation}\label{obs:ground}
 -\partial_r\big(\sinh^N r\cosh^2 r\,\partial_r G\big)
 =\frac{\sinh^N r\cosh r}{a}(\lambda-\mathcal L)\mathcal J'\ge0 .
\end{equation}
Thus $P\partial_rG$ with $P=\sinh^Nr\cosh^2r$ has a nonincreasing
representative and $G$ is locally absolutely continuous. Since
$0\le G\le U_\eta/\cosh r$ and $1/P$ is not integrable at zero,
$\lim_{r\downarrow0}P\partial_rG=0$. Indeed either nonzero sign
would force $G$ to be unbounded there. Hence $\partial_rG\le0$.

\emph{Differentiating the two averages.}
Write $\Delta(\zeta_\xi)=\Delta_\xi(u)$. For heat $\zeta=z$ and
$2\Delta'=G$ almost everywhere. For finite $N$, putting $v=\sinh^2 r$
in \eqref{obs:finite} gives the weight $\dd W(v)/2$, where $W(0)=0$
and $W'(v)=v^{(N-3)/2}/\sqrt{1+v}$. Put $M_z h=W(z)^{-1}\int_0^z h\dd W$
and $D=W/W'$. Since $G$ is bounded, $J$ is absolutely continuous
up to zero. Integration by parts gives
$(M_z h)'=W'(z)W(z)^{-2}\int_0^z h'W$.
Apply this to $J$ and $\Id$. Dividing by $(M_z\Id)'>0$ and using
$(DW)'=(1+D')W$, we obtain
\begin{equation}\label{obs:factors}
 2\Delta'(\zeta_R)=\frac{\int_0^z GW}{\int_0^z W},\qquad
 \frac{\dd z}{\dd\zeta}=\frac{\int_0^z(1+D')W}{\int_0^z W},
 \qquad z=\sinh^2 R .
\end{equation}
The first average decreases from $G(0+)$. The second increases
because $D$ is convex. Indeed,
$D(z)=\int_0^1 t^{(N-3)/2}z\phi_t(1/z)\dd t$,
where $\phi_t(x)=\sqrt{(x+1)/(x+t)}$ is log-convex on $(0,\infty)$,
so $z\phi_t(1/z)$ is convex. Thus $\zeta$ is increasing and concave
in $z$, proving both assertions of concavity.

Consequently $2\Delta(\zeta)/\zeta$ decreases from $G(0+)$,
giving \eqref{intro:transfer}. A zero at one interior scale forces
$\Delta\equiv0$. In finite dimension even a constant interval forces
$G$ to vanish on an initial interval by \eqref{obs:factors}, hence
everywhere by nonnegativity and monotonicity. Now apply \eqref{obs:perimeter}.
\end{proof}

\paragraph{Control of the remainders.}
Let $2<N<\infty$ and take admissible weights on affinely independent
sites. Integrating \eqref{fwd:fixed} over $X$, we obtain
$(\lambda-\mathcal L)\mathcal J'=\overline{\mathcal R_0}$ by
\eqref{true:flux}. The bar denotes total mass on $X$, including
the singular part. Put $g(r)=G(\sinh^2 r)$. In \eqref{obs:ground}
we have $Pg'\to0$ at zero and $g\to0$ at infinity. Integrating
first from zero and then to infinity gives
\[
 g(R)=\frac1a\int_R^\infty
 \frac{\int_0^s\sinh^N r\cosh r\,\overline{\mathcal R_0}(r)\dd r}
      {\sinh^N s\cosh^2 s}\dd s
 \le 2\Delta'(\zeta_R)\le \frac{2\Delta_R}{\zeta_R}.
\]
Here we used \eqref{obs:factors} and concavity. For any compact
interval $I\subset(0,\infty)$ take $M>\max\{R,\sup I\}$.
Restricting to $s\in[M,M+1]$ and $r\in I$ gives the first estimate
below. The second follows from \eqref{intro:transfer}. Constants depend
only on $N,I,R$.
\begin{equation}\label{obs:control}
 \int_I\overline{\mathcal R_0}(r)\dd r\lesssim g(R)\le 2\Delta'(\zeta_R),
 \qquad \sup_{r\in I}\Delta_r(u)\lesssim\Delta_R(u).
\end{equation}

\paragraph{The initial profile.}
For a general measure-valued map put $U_0=\int_X\Prof_N(u_x)\dd\mm(x)$.
In both models, if $U_\eta>0$, we have
\begin{equation}\label{obs:initial}
 \mathcal J'\ge U_0^{q_N}/U^{q_N-1}\ge A:=U_0^{q_N}/U_\eta^{q_N-1},
 \qquad U\ge h_NU_\eta+(1-h_N)A .
\end{equation}
Indeed, $\int_X\ell\dd\mm=U_0$, so H\"older's inequality gives
$U_0^{q_N}\le U^{q_N-1}\int_X\Sval(\ell/\Sval)^{q_N}\dd\mm$.
The first bound follows from \eqref{true:flux}, \eqref{eq:plus}
and $U\le U_\eta$. Integrating from
$c=\sqrt K$ gives $\mathcal J\ge\sqrt K\,U_\eta+(c-\sqrt K)A$.
The right side is the flux of $h_NU_\eta+(1-h_N)A$, so the
second bound follows from \eqref{flux:factor} in finite dimension
and $\mathcal J=cU$ for heat.

\subsection{Total variation on smooth spaces and weighted perimeters}\label{bv:partitions}

\paragraph{Variation on smooth sources.}
On a complete connected Riemannian manifold without boundary
with smooth positive probability density, \eqref{bv:relax} equals
the supremum of pairings with weighted divergences of compactly
supported smooth fields of operator norm at most one. The upper
bound on each pairing follows by nuclear norm duality on Sobolev
maps and $L^2$ continuity under relaxation. For the reverse
inequality we cut off at radius $R$ at cost at most $2\|f\|_1/R$
and mollify in charts, as in the Euclidean strict approximation
argument \cite[Theorem~3.9]{AFP}. Terms from differentiating the
partition of unity cancel in the $L^1$ limit by local $L^2$ convergence.
Convexity bounds the remaining terms by averages of the variation,
up to factors tending uniformly to one by continuity of the metric
and density on the finitely many compact chart pieces. In particular,
for a smooth positive probability density $w$ on $\R^n$,
\begin{equation}\label{bv:measure}
 V_{w\dd x}(f)=\int_{\R^n}w\dd|\mathrm D f|_*,
 \qquad |\mathrm D f|_*=
 \left\|\frac{\mathrm d\mathrm D f}{\mathrm d|\mathrm D f|}\right\|_*|\mathrm D f|.
\end{equation}
Here $\mathrm D f$ is the full distributional derivative, including its
jump and Cantor parts, and $|\mathrm D f|$ uses the Hilbert--Schmidt
norm. The integral is infinite outside $\mathrm{BV}_{\rm loc}$.
The same Euclidean argument applies to any matrix norm and its dual.

For $f(x)=Ax$, \eqref{bv:measure} gives $V_{\gamma_n}(f)=\tr\sqrt{AA^\top}$
as in \eqref{intro:linear}. Averaging increment lengths as in
\cite{BPPheat} would give a multiple of $\E|AG|$ for $G\sim\gamma_n$.

\paragraph{Finite-valued maps.}

Across a smooth interface the derivative is the tensor product of
the jump and the unit normal. Its nuclear norm per unit area is
the distance between the labels.
On nonsmooth sources we use the perimeter measures of the cells.

Let $\mathcal E=(E_0,\ldots,E_k)$, $k\ge1$, be a partition with
positive volumes $\pi_i$ and finite perimeters. For distinct vectors
$a_i$ put $f=\sum a_i\one_{E_i}$, $\sigma_{ij}=|a_i-a_j|$.
Write $P_i=|\mathrm D\one_{E_i}|$, $\nu=\sum_i P_i$ and
$\Sigma_{ij}=\{\mathrm d P_i/\mathrm d\nu>0,\ \mathrm d P_j/\mathrm d\nu>0\}$.
For $K>0$ and either finite $N$ or a smooth source with $N=\infty$,
\begin{equation}\label{bv:perimeter}
 P_\sigma(\mathcal E):=\sum_{i<j}\sigma_{ij}P_i(\Sigma_{ij})
          =V_\mm(f)\ge\Prof_{K,N}\!\left(\sum_i\pi_i\delta_{a_i}\right).
\end{equation}
For a polyhedral Gaussian partition the last inequality is also
Lu's assignment inequality \cite[Proposition~7.1]{LuNoise}.
If a cell has infinite perimeter, set $P_\sigma(\mathcal E)=\infty$.
Then $V_\mm(f)=\infty$ as well. Indeed a smooth Lipschitz function selecting its label
turns the approximants in \eqref{bv:relax} into scalar approximants
with variation bounded by its Lipschitz constant times their cost.

On smooth sources the identity follows from the rank-one jump
formula \cite[Theorem~4.17]{AFP}. On a general nonsmooth
$\RCD(K,\infty)$ source we use $V_\mm(f)$ as the relaxed perimeter.

For finite $N$, $P_i\le\sum_{j\ne i}P_j$ implies
$\mathrm dP_i/\mathrm d\nu\le1/2$. Hence at least two densities
are positive $\nu$-almost everywhere. To exclude a third, recall
that at $P_i$-almost every point all tangents of $E_i$ are
Euclidean half-spaces
\cite[Theorem~3.2]{BPSboundary}. Every sequence of radii tending to
zero admits a subsequence with such a limit in local $L^1$
\cite[proof of Corollary~4.10]{ABSsets}. The limiting unit sphere is
volume-null, so the volume density of $E_i$ is $1/2$. This holds
$\nu$-almost everywhere on $\{\mathrm dP_i/\mathrm d\nu>0\}$.
By disjointness and $\sum_i\mathrm dP_i/\mathrm d\nu=1$, there are exactly
two positive derivatives, both $1/2$.

For the upper bound we approximate $f$ by $P_t f$. Since $X$
is compact, hence proper, we may apply the BV heat estimate
\cite[Remark~3.5, (3.3)--(3.4)]{GHupper} to each indicator.
The heated functions are Lipschitz, so their variation densities
are their weak gradients. Writing $f-a_j$ as a sum over $i\ne j$
and using the triangle inequality, we obtain for every $j$
\[
 \|\diff_X P_tf\|_*\,\mm\le e^{-Kt}\sum_{i\ne j}\sigma_{ij}P_t^*P_i .
\]
On compact $X$, $P_t\phi\to\phi$ uniformly for Lipschitz $\phi$
by equicontinuity, $L^2$ convergence and full support. Hence every
weak limit of the measures on the left is dominated by
$\sum_{i\ne j}\sigma_{ij}P_i$ for each $j$. On $\Sigma_{ij}$
only the $i$th term in this sum remains. Summing the resulting
bounds over the interfaces and using $P_tf\to f$ in $L^2$,
we conclude that $V_\mm(f)\le P_\sigma(\mathcal E)$.

Conversely let $\mu$ be a weak limit of $\|\diff_X f_l\|_*\,\mm$
along a recovery sequence. For each unit $v$, $\mu\ge|\mathrm D(v\cdot f)|$
by scalar BV duality \cite[Theorem~1.7]{BPSboundary}. Indeed take
$w\in D(\operatorname{div})$ with $|w|\le1$, bounded divergence and
compact support in an open set $O$. Integration by parts bounds
$\int(v\cdot f)\operatorname{div}w\dd\mm$
by $\limsup_l\int_{\supp w}\|\diff_X f_l\|_*\dd\mm\le\mu(O)$.
We may now choose $v$ separately on each interface. On $\Sigma_{ij}$
take $v=(a_i-a_j)/\sigma_{ij}$ and subtract $v\cdot a_j$.
Only the $i$th indicator contributes variation there, with coefficient
$\sigma_{ij}$. Hence $\mu\ge\sigma_{ij}P_i$ on $\Sigma_{ij}$.
Summing over $i<j$ proves the reverse bound.

\section{Brenier rearrangement and rigidity}\label{sec:rearrangement}

For a Brenier map the nuclear variation is the integral of a trace.
Gaussian integration by parts then gives equality in \eqref{intro:bv}.
How can we reverse the argument and recover an optimal coupling
from equality in a bound on variation?

First let $X$ be any $\RCD(K,\infty)$ probability space with $K>0$.
For a measure-valued map $u$ of average $\eta\in\mathcal P_2(\R^d)$ write
$U(t)=\int_X\Prof_\infty(P_tu)\dd\mm$,
$U_0=\int_X\Prof_\infty(u)\dd\mm$ and $U_\eta=\Prof_\infty(\eta)$.
Consider the curve
\begin{equation}\label{obs:chord}
 F(b)=U(t)^2,\qquad b=1-e^{-2Kt},\qquad F(0)=U_0^2,\quad F(1)=U_\eta^2 .
\end{equation}
Let the terminal time in \eqref{heat:concave} tend to infinity.
For fixed $\tau$, ergodicity gives $\Psi_t(\tau)\to U(\tau)$ in $L^2$,
so the squares converge in $L^1$. Thus $F$ is concave since
$\beta_K=b/K$. Proposition~\ref{fwd:general} gives endpoint continuity.

For $u=\delta_f$ we have $F(0)=0$ and $F'_+(0)=V_\mm(f)^2/K$ by
\eqref{true:per}. Chords from zero give \eqref{intro:interpolation}.
If $V_\mm(f)=\sqrt K\,U_\eta$, the initial slope equals the
full chord slope, so $F$ is affine.

For Sobolev weights $p$ ranging in a compact convex subset of the
open simplex on affinely independent sites,
\[
 F'_+(0)=\frac{U_0}{K}\int_X\hs{\Hess E(p)}{\Gamma(p)}\dd\mm .
\]
Indeed, integration by parts gives
$U'(t)=\int_X\hs{\Hess E(P_tp)}{\Gamma(P_tp)}\dd\mm$.
The heat flow preserves this convex set, so the Hessians stay bounded,
while strong Sobolev continuity gives $\Gamma(P_tp)\to\Gamma(p)$ in $L^1$.

\subsection{Rearrangement at a prescribed distribution}\label{br:polar}

We write $\Prof=\Prof_\infty$ and use $\Prof(Y)$ for the profile
of the law of $Y$. By \eqref{intro:S} translations and isometric
embeddings preserve the profile. Write $y_0+E$ for the affine
hull of $\supp\eta$ and $k=\dim E$. Let $T$ be the Brenier map
from $\gamma_E$ to the law of $y-y_0$ under $\eta$.

For a measure-valued map $u$ on $(\R^n,\gamma_n)$ with $\bar u=\eta$,
take $K=1$ in \eqref{obs:chord} and put
\[
 M(u)=\int m(u)(x)x^\top\dd\gamma_n(x),\qquad M_*=\|M(u)\|_* .
\]
For the local profile $\Sval(x,t)=\Prof((P_tu)_x)$ and its dissipation
$\Diss=T_1(t)(\partial_t-\Delta+x\cdot\nabla)\Sval$, write the deficit
in \eqref{eq:plus} as
\[
 \Delta_{\rm loc}=\Sval-\Diss-\ell^2/\Sval,\qquad \ell=P_t\Prof(u).
\]

\begin{theorem}[Brenier rearrangement and rigidity]\label{thm:rearrangement}
Let $\eta$ be non-Dirac, with $y_0,E,k,T$ as above.
\begin{enumerate}[label=\textup{(\roman*)},leftmargin=2em]
\item On an $\RCD(K,\infty)$ probability space with $K>0$, every
$f$ of law $\eta$ satisfies
\begin{equation}\label{br:comparison}
 V_\mm(f)\ge\sqrt K\,V_{\gamma_E}(T)=\Prof_{K,\infty}(\eta).
\end{equation}
\item On $(\R^n,\gamma_n)$ take $K=1$, $N=\infty$ and $\bar u=\eta$. For $0<b<1$,
\begin{equation*}\tag{V}\label{br:slopes}
 M_*^2\le\frac{U_\eta^2-F(b)}{1-b}\le U_\eta^2-U_0^2
 \le\frac{F(b)-U_0^2}{b}\le F'_+(0).
\end{equation*}
Equality in any one inequality for one $b$ forces equality throughout
for all $b$. The constant kernel always gives equality. All nonconstant
cases require $k\le n$ and have precisely the following form, with $R:\R^n\to E$ linear.
\begin{equation}\label{br:model}
 u=P_\tau\delta_{f_R},\qquad f_R(x)=y_0+T(Rx),\qquad
 RR^*=\Id_E,\quad
 e^{-2\tau}=1-U_0^2/U_\eta^2>0 .
\end{equation}
Equality in \eqref{br:slopes} is also equivalent to
$\operatorname*{ess\,inf}_C\Delta_{\rm loc}=0$ on some compact
interior cylinder $C$ of positive measure.
The models with $\tau=0$ are singled out by either $\Delta_t(u)=0$
at one positive time or equality $\Diss=\Sval$ at one interior
Lebesgue point, meaning that the average of $|\Diss-\Sval|$ over
shrinking space-time balls tends to zero.
For $u=\delta_f$ we have $F'_+(0)=V_{\gamma_n}(f)^2$. Equality in
\eqref{br:comparison} is possible here exactly when $k\le n$.
In that case the $f_R$ are precisely the minimizers.
\end{enumerate}
\end{theorem}

For Theorem~\ref{thm:distribution}, fixing the average and initial
energy fixes both endpoints of $F$ by \eqref{intro:gap}.
The loss $\sqrt{F(b)}-U_0$ attains the lower bound from \eqref{br:slopes}
precisely when $F(b)$ lies on the chord joining these endpoints. For $U_0<U_\eta$ this is
possible exactly when $k\le n$. In \eqref{br:model} the time
$\tau$ is determined by $U_0$ and $\eta$, independently of
the observation time $t$. If $U_0=U_\eta$, strict concavity
as in Proposition~\ref{lem:boundaryflux} forces $u$ to be constant.

For $n=d$ the ambient Brenier map is $y_0+T\circ P_E$, with $P_E$
the orthogonal projection. Extending $R^*$ orthogonally gives
$R=P_E O$, $O\in O(d)$. Each $f_R$ minimizes variation, and the
choice $O=\Id$ attains the transport supremum. The Dirac case is immediate.

\begin{proof}[Proof of Theorem~\ref{thm:rearrangement}\textup{(i)}]
For a convex gradient $T=\nabla\phi\in L^2(\gamma_m;\R^m)$,
the distributional Hessian $\Hess\phi$ is a positive semidefinite matrix measure.
Its nuclear variation is therefore its trace. With $\varphi_m$ the
Gaussian density, we obtain from \eqref{bv:measure}
\begin{equation}\label{br:trace}
 V_{\gamma_m}(T)=\int\varphi_m\dd(\tr\Hess\phi)
 =\int x\cdot T(x)\dd\gamma_m(x)=\Prof(T).
\end{equation}
In the integration by parts we use radial cutoffs equal to one
on $B_R$ with gradients bounded by $2/R$. The error tends to
zero by square integrability. The last equality follows from Brenier optimality.
Apply \eqref{br:trace} in $E$ and use \eqref{intro:bv}.
\end{proof}

On Gaussian space Mehler's formula lets us test equality in
\eqref{intro:bl} at a single point.
\begin{proposition}[Equality at one point]\label{br:point}
For $u$ as in Theorem~\ref{thm:rearrangement}\textup{(ii)}, at every $x,t$ with $t>0$,
\begin{equation}\label{br:left}
 \ell^2+g^2\le \Sval^2,\qquad
 \ell=P_t\Prof(u)(x),\quad g=\sqrt{T_1(t)}\,\|\mathrm DP_tm(u)(x)\|_*,
 \quad \Sval=\Prof((P_tu)_x).
\end{equation}
Equality at one point characterizes the same measure-valued maps as in
\eqref{br:slopes} and determines $u$ from $(P_tu)_x$ and $\mathrm DP_tm(u)(x)$.
\end{proposition}
\begin{proof}
Put $r=e^{-t}$, $h=\sqrt{1-r^2}$ and draw $G\sim\gamma_n$,
$A\mid G\sim u_{rx+hG}$. The density of $rx+hG$ relative to $\gamma_n$
is positive and, together with its $x$-derivatives, bounded uniformly
on compact interior cylinders. Thus the law $\nu$ of $A$ is equivalent
to $\eta$ and varies continuously in $W_2$ by dominated convergence.
In particular $\Sval>0$, and both $\Sval$ and $\ell$ are continuous.
Mehler's formula gives
$C=\E[(A-y_0)G^\top]=(h/r)\mathrm D P_t m(u)(x)$, so $g=\|C\|_*$.

Conditionally on $G$, couple $A-y_0$ optimally to $Z\sim\gamma_E$.
The plans depend measurably on the target by uniqueness and stability
under $W_2$ convergence. Since its conditional law is always
$\gamma_E$, $Z$ is independent of $G$ and
$\E[Z\cdot(A-y_0)]=\ell$. Take the partial polar factor
$R:\R^n\to E$ of $C$, so $\E[RG\cdot(A-y_0)]=g$.
To rotate $RG$ towards $Z$ we first fill in the missing directions
of $RG$ with an independent $G'\sim\gamma_E$. For $c,d\ge0$,
$c^2+d^2=1$, put
\[
 W=c(RG+SG')+dZ,\qquad S=(\Id_E-RR^*)^{1/2}.
\]
Then $W\sim\gamma_E$, so maximizing $cg+d\ell\le\Sval$ gives
\eqref{br:left}. In the static case $r=0$, $h=1$ we have $C=M(u)$
and obtain $M_*^2+U_0^2\le U_\eta^2$.

At equality take $c=g/\Sval$, $d=\ell/\Sval$. By optimality~\cite{Brenier},
$A-y_0=T_\nu(W)$, where $T_\nu$ is the Brenier map to the law of $A-y_0$.
If $c=0$, then $W=Z$ is independent of $G$, so $u$ is a constant kernel.
Suppose $c>0$. By monotonicity, independent copies satisfy
$(W-W')\cdot(A-A')\ge0$. Conditionally on both copies of $(G,Z,A)$,
this variable is Gaussian, so its variance $2c^2|S(A-A')|^2$ vanishes.
As the differences of points in $\supp\nu$ span $E$, we have $S=0$.
Hence $RR^*=\Id_E$, $C$ has rank $k$ and
$R=(CC^*)^{-1/2}C$, with the inverse on $E$. Conditioning on
$rx+hG=y$ now gives
\[
 u_y=\operatorname{Law}_Z\big[y_0+T_\nu(cR(y-rx)/h+dZ)\big]\quad\text{a.e.}
\]
Since $\nu$ and $\eta$ are equivalent, $\nu$ determines $y_0+E$.
For any choice of $y_0$ there, $C$ and $\nu$ determine $R,c$ and
$d=\sqrt{1-c^2}$, hence $u$.

To identify the global transport, put $D=\sqrt{c^2+h^2d^2}$
and average over $y\sim\gamma_n$. Then $(cRy+hdZ)/D$ is standard
Gaussian on $E$. The convex gradient
$w\mapsto T_\nu((Dw-crRx)/h)$ therefore transports $\gamma_E$
to the translate of $\eta$ by $-y_0$. By uniqueness it equals
$T$. Substituting back gives \eqref{br:model} with
$e^{-\tau}=c/D$, or $\tau=\tfrac12\log(1+h^2\ell^2/g^2)$.

Conversely take $A-y_0=T(\theta R(rx+hG)+\sqrt{1-\theta^2}Z)$,
$\theta=e^{-\tau}$. Conditionally on $G$ this is a convex gradient in $Z$.
Put $\sigma^2=h^2\theta^2+1-\theta^2$. As a function of the standard Gaussian
$(h\theta RG+\sqrt{1-\theta^2}Z)/\sigma$ it is again a convex gradient.
By Gaussian regression we have $\ell=\Sval\sqrt{1-\theta^2}/\sigma$ and
$\E[RG\cdot(A-y_0)]=\Sval h\theta/\sigma$, proving equality. At $r=0$ we
obtain $U_0=U_\eta\sqrt{1-\theta^2}$ as claimed. Constants are immediate.
\end{proof}

\paragraph{From slopes to local dissipation.}
The static bound applied to $P_tu$ gives the first inequality
in \eqref{br:slopes}, since $M(P_tu)=e^{-t}M(u)$ and $e^{-2t}=1-b$.
The others follow from concavity. Equality in either middle
inequality makes $F$ affine on $[0,1]$, and equality in the last
makes it affine on $[0,b]$.

To detect an initial affine interval, compare the intercept of
the tangent at $b$ with $F(0)=U_0^2$. For almost every $b$ we have
$bF'(b)=T_1(t)U(t)\partial_t U(t)=U(t)\int\Diss\dd\gamma_n$.
Using $\int\ell\dd\gamma_n=U_0$ and completing the square gives
\begin{equation}\label{br:balance}
 F-bF'-U_0^2
 =U\int\left[\Delta_{\rm loc}+\Sval(\ell/\Sval-U_0/U)^2\right]\dd\gamma_n .
\end{equation}
The first term is nonnegative by \eqref{eq:plus}, and
$U_0/U$ is the mean of $\ell/\Sval$ under $\Sval\dd\gamma_n/U$.
Integrating the left side against $\dd b/b^2$ from $b_0$ to $1$
gives the difference $(F(b_0)-F(0))/b_0-(F(1)-F(0))$ of chord slopes.

On an initial affine interval both terms must vanish. In
particular $\Delta_{\rm loc}=0$ almost everywhere there.
Yet from \eqref{eq:D} alone we can only deduce $g^2\le\Sval\Diss=\Sval^2-\ell^2$.
Why must this be an equality, as required by Proposition~\ref{br:point}?

\subsection{Distances from a joint law}\label{br:jointsec}

Label each Laguerre cell of a simplex by its site and its scaled
offset gradient. For a graph with $\Diss=\Sval$, equality in
Cauchy--Schwarz gives equal edge lengths in the two labellings
(see \eqref{br:labels}). This argument compares only cells sharing
a face. Every pair does so for a simplex, but faces can disappear
in the limit.

We compare the labels instead through their joint law. Only a first
moment bound will be available for the second label, so the distance
comparison must survive weak convergence.

\begin{proposition}[A profile inequality for joint laws]\label{br:joint}
For square integrable $Y=(Y_1,Y_2)$ with $Y_i$ in $\R^{m_i}$,
\begin{equation}\label{br:sum}
 \Prof(Y)^2\ge\Prof(Y_1)^2+\Prof(Y_2)^2 .
\end{equation}
For nonconstant marginals equality holds precisely when $Y_2=S(Y_1)$
almost surely for an affine similarity $S$ between the affine hulls
of the supports, of ratio $\Prof(Y_2)/\Prof(Y_1)$.

Fix $\alpha_i>0$ with $\alpha_1^2+\alpha_2^2=1$ and put
$D_\alpha(Y)=\Prof(Y)-\sum_i\alpha_i\Prof(Y_i)$.
If square integrable pairs $Y^{(l)}$ converge in law and
$D_\alpha(Y^{(l)})\to0$, then for any two points $p,p'$ in the
limiting support and the coordinate projections $P_i$,
\begin{equation}\label{br:dist}
 |P_i(p-p')|=\alpha_i|p-p'|,\qquad i=1,2.
\end{equation}
No uniform moment bound is required.
\end{proposition}

\begin{proof}
For a finite law on $\mathcal Y$, the Brenier map $T$ maximizes
$x\cdot p+b(p)$ over $p\in\mathcal Y$ for suitable offsets. Indeed,
\eqref{tar:legendre} requires only distinct sites and positive masses.
Each $P_iT$ has the law of $Y_i$, and each jump $v$ of $T$ satisfies
$\sum_i\alpha_i|P_iv|\le|v|$. Thus by \eqref{bv:perimeter} and \eqref{br:trace},
\[
 \sum_i\alpha_i\Prof(Y_i)\le\sum_i\alpha_i V(P_iT)\le V(T)=\Prof(Y),
\]
where $V$ denotes Gaussian variation. Optimizing over the weights
proves \eqref{br:sum}. The general inequality follows by $W_2$
approximation and \eqref{fwd:coupling}.

For \eqref{br:dist}, approximate the $l$th law by a finite law
within $1/l$ in $W_2$. This preserves the weak limit and changes
$D_\alpha$ by $o(1)$, even if the limiting law has infinite second moment.

\emph{Moving the center.}
We need to compare scores far from the origin while keeping the
deficit small. Write $X=z+sG$, with $s=1/2$, $G$ standard Gaussian
and $z\sim N(0,(1-s^2)\Id)$ independent. At fixed $z$, $Y_z=T(X)$
is optimal for $G$ with offsets $b_z(p)=(b(p)+z\cdot p)/s$.
Since $\E[G\mid X]=sX$, we have $\E_z\Prof(Y_z)=s\Prof(Y)$.

For the projections put $f_i=P_iT$ and write $z=e^{-t}x$ with
$x$ standard Gaussian and $1-e^{-2t}=s^2$. The law of $P_iY_z$
at fixed $z$ is $(P_t\delta_{f_i})_x$. Since the curve
\eqref{obs:chord} for this graph starts at zero, its endpoint
chord gives
$\big(\E_z\Prof(P_iY_z)\big)^2\ge s^2\Prof(Y_i)^2$.
Taking square roots and subtracting the weighted lower bounds
from the identity for $Y_z$, we obtain
\begin{equation}\label{br:localization}
 0\le\E_z D_\alpha(Y_z)\le sD_\alpha(Y).
\end{equation}
Given $z$, couple each $P_iY_z$ optimally to $G_i\sim\gamma_{m_i}$
by conditioning on $P_iY_z$. For $U=(\alpha_1G_1,\alpha_2G_2)$
we have $\E[U\cdot Y_z]=\sum_i\alpha_i\Prof(P_iY_z)$ without
requiring independence. The gain from reassigning the labels satisfies
\begin{equation}\label{br:scores}
 \E\left[\max_{p\in\mathcal Y}\{U\cdot p+b_z(p)\}
       -U\cdot Y_z-b_z(Y_z)\right]\le D_\alpha(Y_z).
\end{equation}
Indeed, for any random label $Y'$ in $\mathcal Y$ we have
$\E[U\cdot Y']\le\sum_i\alpha_i\Prof(P_iY')\le\Prof(Y')$.
Coupling $Y'$ optimally to a standard Gaussian, we obtain
$\Prof(Y')+\E b_z(Y')\le\E\max_{p\in\mathcal Y}\{G\cdot p+b_z(p)\}
=\Prof(Y_z)+\E b_z(Y_z)$. Take $Y'$ maximizing the score for $U$.

\emph{Comparing two labels.}
Fix distinct points $p,p'$ in the limiting support and put
$u=(p-p')/|p-p'|$. We shall move the center far in direction $-u$
so that the linear score difference dominates the offsets.
First fix $\eps>0$. By weak convergence and tightness of the Gaussian
source, there are $R<\infty$ and $q>0$ such that, for all large $l$,
the preimages under $T_l$ of the $\eps$-balls about $p,p'$ each
have Gaussian mass at least $q$ inside $B_R(0)$.
Fix $R_0$ large and let $\mu$ be the law of the center.
Since $\mu(B_1(-R_0u))>0$, by \eqref{br:localization} we can
choose $z=z_l\in B_1(-R_0u)$ with
$D_\alpha(Y^{(l)}_z)\le 2sD_\alpha(Y^{(l)})/\mu(B_1(-R_0u))=o_l(1)$.
Under $X=z+sG$ the first preimage inside $B_R(0)$ has mass at least
\[
 q\exp\big(-(R_0+1+R)^2/(2s^2)\big)
\]
by comparison of densities. For large $R_0$ the Gaussian tail
$\mathbb{P}(\max_i s|G_i|>R_0+R+3)$ is less than half this bound.
For this fixed $R_0$, the event that $X$ lies in the first preimage
inside $B_R(0)$ and both $s|G_i|\le R_0+R+3$ has probability bounded
below uniformly in $l$. By \eqref{br:scores} we can choose a
realization there with loss $o_l(1)$.

Let $y$ be its label and $y'=T_l(x')$ with $x'$ in the second
preimage inside $B_R(0)$. Put $v=y-y'$. Since
$b(y')-b(y)\ge x'\cdot v$, we test $y'$ in \eqref{br:scores} to obtain
\[
 R_0 u\cdot v-(R+1)|v|\le(x'-z)\cdot v
 \le s U\cdot v+o_l(1)
 \le (R_0+R+3)\sum_i\alpha_i|P_iv|+o_l(1).
\]
Divide by $R_0$ and use $|v-(p-p')|\le2\eps$. We first let
$l\to\infty$ with the two radii fixed, then $R_0\to\infty$
with $\eps$ fixed, and finally $\eps\downarrow0$. This gives
$|p-p'|\le\sum_i\alpha_i|P_i(p-p')|\le|p-p'|$.
Equality in Cauchy--Schwarz proves \eqref{br:dist}.

For equality in \eqref{br:sum} take the constant sequence with
$\alpha_i=\Prof(Y_i)/\Prof(Y)$. By \eqref{br:dist} the first coordinate
determines the second and their distances are proportional.
Polarization extends this correspondence to an affine similarity.
Conversely the graph of a similarity of ratio $b$ scales lengths by
$\sqrt{1+b^2}$, giving equality.
\end{proof}

\subsection{From offset gradients to optimal transport}\label{br:equality}

For graphs the second label is the scaled offset gradient.
For general measure-valued maps we add a multiple of the first label to
retain the conditional correlation $\ell$.

\begin{proposition}[Equality in the dissipation bound]\label{br:remainder}
Let $u$ be as in Theorem~\ref{thm:rearrangement}\textup{(ii)}.
If $\operatorname*{ess\,inf}_C\Delta_{\rm loc}=0$ on a compact
interior cylinder $C$ of positive measure, then
$g^2+\ell^2=\Sval^2$ at some point of $C$.
\end{proposition}

\begin{proof}
\emph{The two labels.}
Use $(G,A)$ of Proposition~\ref{br:point}. First let $A$ have distinct
sites $a_i$ of positive probabilities $p_i$. Put
\[
 \xi_i=\sqrt{T_1(t)}\,\nabla_x b_i(p),\qquad Y=\xi_i\quad\text{on }\{A=a_i\}.
\]
Formula \eqref{tar:metric} still holds for affinely dependent sites.
Indeed each cell has interior, so a triple tie cannot have
codimension one, as the middle affine function would never win
strictly. Moving the faces gives the mass derivative, continuous
by Gaussian domination on the moving hyperplanes.

Although some $W_{ij}$ may vanish, the graph of positive weights
is connected, as a generic segment between cell interiors shows.
Thus with $b_0=0$ the matrix $B$ is invertible, the offsets are
$C^1$ and the profile is $C^2$.

By Mehler's formula, $\E[G\one_{\{A=a_i\}}]=\sqrt{T_1(t)}\,\nabla_x p_i$.
Since $\mathrm dp=B\,\mathrm db$ and $-\Hess\Prof(p)=B^{-1}$,
\begin{equation}\label{br:labels}
 \E[G\cdot Y]=\sum_{i<j}W_{ij}|\xi_i-\xi_j|^2=\Diss,\qquad
 \sum_{i<j}W_{ij}|a_i-a_j|^2=\Sval .
\end{equation}
Here the first identity uses $\A p=0$ and the second is
\eqref{tar:surface} by Gaussian integration by parts on the cells.

Consider first a graph kernel with affinely independent sites.
Here $\ell=0$. Relabel the cells by $Y$. By \eqref{br:comparison},
\eqref{bv:perimeter} and Cauchy--Schwarz,
\[
 \Diss=\E[G\cdot Y]\le\Prof(Y)
 \le\sum_{i<j}W_{ij}|a_i-a_j|\,|\xi_i-\xi_j|
 \le\sqrt{\Sval\Diss}.
\]
If $\Diss=\Sval$, the coupling of $G$ and $Y$ is optimal and
$|\xi_i-\xi_j|=|a_i-a_j|$ for every pair.

For a general measure-valued map couple $A$ optimally to $Z\sim\gamma_d$
conditionally on $G$. Then $\E[Z\cdot A]=\ell$ and
$\widehat G=(Z,G)$ is standard Gaussian. Appending $\theta A$
to $Y$ adds $\theta\ell$ to the correlation and $\theta^2\Sval$
to the sum of squared lengths in \eqref{br:labels}. We choose
$\theta=\ell/\Sval$ to make them equal. Thus
\[
 V=(\theta A,Y),\qquad
 \E[\widehat G\cdot V]=\theta\ell+\Diss
 =\sum_{i<j}W_{ij}|V_i-V_j|^2=\Sval-\Delta_{\rm loc},
\]
where $V_i=(\theta a_i,\xi_i)$.
Label the original Laguerre cells by
$(a_i,V_i)$. Their interface areas are $W_{ij}|a_i-a_j|$, so we combine
\eqref{br:comparison}, \eqref{bv:perimeter} and Cauchy--Schwarz to obtain
\[
 \Prof(A,V)\le\sum_{i<j}W_{ij}|a_i-a_j|
 \sqrt{|a_i-a_j|^2+|V_i-V_j|^2}
 \le\sqrt{\Sval(2\Sval-\Delta_{\rm loc})}.
\]
Thus by \eqref{br:sum} and the arithmetic-geometric mean inequality,
\begin{equation}\label{br:gap}
 0\le
 \underbrace{\sqrt2\,\Prof(A,V)-\Sval-\Prof(V)}_{\text{joint law}}
 +\underbrace{\Prof(V)-\E[\widehat G\cdot V]}_{\text{transport}}
 \le \tfrac12\Delta_{\rm loc}.
\end{equation}
Both terms are nonnegative. By \eqref{br:dist} the first will
recover distances between \emph{all} pairs in the limiting support,
without a uniform lower bound on face areas. The second bounds
the gain from changing the coupling.

\emph{Choosing the points.}
Quantize by finite maps $q_l\to\Id$ in $L^2(\eta)$, dropping unused
sites. For $A_l=q_l(A)$ we use the density bound in Proposition~\ref{br:point}
to obtain $\sup_C\E|A_l-A|^2\to0$. Hence $\Sval_l,\ell_l,g_l$ converge
uniformly by \eqref{fwd:coupling} and Mehler's formula.
On interior strips $0\le\Diss_l\le\Sval_l$ and $\Diss_l=-\A\Sval_l$
give weak $L^2$ convergence to $\Diss$. Since $\min_C\Sval>0$,
the deficits converge weakly on $C$. Test against the indicator
of $C\cap\{\Delta_{\rm loc}<1/j\}$, a set of positive measure.
For all large $l$ the average of $\Delta_{{\rm loc},l}$ there is
below $2/j$. Choosing a point with this bound for each $j$ and
passing to a subsequence, we obtain $(x_l,t_l)\to(x,t)\in C$
with $\Delta_{{\rm loc},l}(x_l,t_l)\to0$.

\emph{Tightness and the limiting coupling.}
Evaluate the finite construction at these points. Center $Y_l$ by
translation, which preserves \eqref{br:gap}. With $Y_l'$ an independent
copy, we deduce from the two-sample bound in \eqref{true:compact} and \eqref{br:sum} that
\[
 \E|Y_l|\le\E|Y_l-Y_l'|\le C_\infty\Prof(Y_l)
 \le C_\infty\Prof(V_l)\le C_\infty\Sval_l .
\]
The last bound follows from \eqref{br:gap} and
$\E[\widehat G_l\cdot V_l]=\Sval_l-\Delta_{{\rm loc},l}$.
The other marginals have bounded second moments. By Prokhorov's theorem take
a further subsequence with $(Z_l,G,A_l,Y_l)\Rightarrow(Z,G,A,Y)$.

Before quantization, the substitution $y=rx+hG$ in Mehler's
formula and dominated convergence under the uniform density bound
give the law of $(G,A)$ at $(x,t)$ and convergence of the second
moments of $A$. The uniform $L^2$ quantization error preserves
both limits. Thus $|A_l|^2$ and $|Z_l|^2$ are uniformly integrable,
the latter by the fixed Gaussian law, so $\E[Z\cdot A]=\lim_l\ell_l=\ell$.
Also $\theta_l\to\theta=\ell/\Sval$. Apply Proposition~\ref{br:joint}
with $\alpha_1=\alpha_2=1/\sqrt2$ to the first term in \eqref{br:gap}.
On the limiting support $|V-V'|=|A-A'|$ for every pair of labels.
Hence $V=(\theta A,Y)$ is an affine isometric image of $A$, and
the linear part of $Y$ on $E$ has norm at most $\sqrt{1-\theta^2}$.
In particular $V$ is square integrable despite the mere first
moment bound on $Y_l$.

\emph{Optimality in the limit.}
We cannot pass directly to the limit in $\E[\widehat G_l\cdot V_l]$.
To test the second term in \eqref{br:gap}, take $m\ge2$ independent
copies $(w_i,v_i)$ of $(\widehat G_l,V_l)$ and put $v_{m+1}=v_1$.
Then
\[
 \E\left[\left(\sum_{i=1}^m w_i\cdot(v_{i+1}-v_i)\right)_+\right]
 \le m\left(\Prof(V_l)-\E[\widehat G_l\cdot V_l]\right).
\]
Indeed, shift the $v_i$ cyclically whenever this increases the sum.
A uniformly chosen pair retains both marginals since the shift
only permutes the list of $v_i$. By \eqref{br:gap} and lower
semicontinuity, the expected gain in the limit is zero.
A strictly improving cycle in the support would give positive
gain on a set of positive product measure. Thus the limiting
coupling is cyclically monotone and, since $V\in L^2$, optimal.
Using the isometry and pairing the linear part of $Y$ with
$\E[(A-y_0)G^\top]$, we obtain
\[
 \Sval=\Prof(V)=\E[\widehat G\cdot V]
 \le\theta\ell+\sqrt{1-\theta^2}\,g
 \le\sqrt{\ell^2+g^2}\le\Sval .
\]
\end{proof}

\begin{proof}[Completion of the proof of Theorem~\ref{thm:rearrangement}\textup{(ii)}]
Equality in any of the last three inequalities of \eqref{br:slopes}
gives $\Delta_{\rm loc}=0$ almost everywhere on an initial interval
by \eqref{br:balance}. The weaker essential infimum condition
already suffices by Propositions~\ref{br:remainder} and~\ref{br:point}.

Equality in the first inequality of \eqref{br:slopes} gives equality
in the static estimate of Proposition~\ref{br:point} for $P_tu$.
The heat flow is injective
on measure-valued maps by spectral calculus applied to a countable determining
family of bounded functions. Hence if $P_tu$ is constant, so is $u$.
Otherwise $P_tu=P_\sigma\delta_{f_R}$. If $\sigma<t$, cancelling
$P_\sigma$ would make $P_{t-\sigma}u$ a graph kernel. This is
impossible since each of its laws is equivalent to the non-Dirac
law $\eta$. Thus $\sigma\ge t$ and $u=P_{\sigma-t}\delta_{f_R}$.

Conversely $P_tu=P_{t+\tau}\delta_{f_R}$ for \eqref{br:model}.
By Gaussian regression, $F(b)=U_\eta^2(1-(1-b)e^{-2\tau})$ and $M_*=e^{-\tau}U_\eta$.
For constant kernels $F=U_\eta^2$ and $M_*=0$. In both cases
all slopes equal $M_*^2$ and \eqref{br:balance} vanishes.
For graphs the classification follows since $U_0=0$ and
$F'_+(0)=V_{\gamma_n}(f)^2$ by Proposition~\ref{lem:boundaryflux}.

Finally, if $\Diss=\Sval$ at a Lebesgue point, then the averages of
$\Delta_{\rm loc}+\ell^2/\Sval$ over shrinking balls tend to zero.
The essential infimum condition follows, and by continuity we have $\ell=0$
there. Since the heat kernel is positive, $U_0=0$. Conversely
the models with $\tau=0$ have $\Diss=\Sval$ almost everywhere
by \eqref{br:balance}. For $\Delta_t$ apply Theorem~\ref{thm:scales}.
\end{proof}

\paragraph{Equality on either side of \eqref{eq:G}.}
For $f\in L^2(\gamma_n;\R^d)$ of law $\eta$ put
$f_{x,t}(y)=f(rx+hy)$, $r=e^{-t}$, $h=\sqrt{1-r^2}$.
By \eqref{br:left} and \eqref{br:comparison},
\[
 \sqrt{T_1(t)}\,\|\mathrm D P_tf(x)\|_*
 \le\Prof(f_{x,t})\le V_{\gamma_n}(f_{x,t}).
\]
The last term is $hP_t\|\mathrm D f\|_*(x)$ for Sobolev maps.
Equality on the left at one $(x,t)$ forces $f=f_R$ almost everywhere
by Proposition~\ref{br:point} with $\ell=0$. Equality on the right
implies equality on the left. Indeed, the law of $f_{x,t}$ is
equivalent to $\eta$, so by Theorem~\ref{thm:rearrangement}\textup{(ii)}
$f_{x,t}(G)-y_0$ is a convex gradient evaluated at $RG$ with
$RR^*=\Id_E$, hence optimally coupled to $RG$. Conversely, for
$f=f_R$ the proof of Proposition~\ref{br:point} gives this form
and both equalities at every $x$ and $t>0$.

\subsection{Characterization of the nuclear norm}\label{br:norm}

Partitions cannot distinguish orthogonally invariant norms, which
agree on rank-one matrices after normalization. We use a smooth
convex gradient to vary several singular values at fixed law.

\begin{proposition}\label{br:normprop}
Let $n\ge2$ and let $\mathfrak n$ be a norm on $\R^{n\times n}$ invariant
under left and right orthogonal multiplication. Use $\mathfrak n(\mathrm D f)$
as the integrand in \eqref{bv:relax} on $\R^n$. Brenier rearrangement
does not increase $V_{\mathfrak n,\gamma_n}$ for every
$f\in L^2(\gamma_n;\R^n)$ if and only if $\mathfrak n$ is a positive
multiple of the nuclear norm. It suffices to test all $f$ with the
law of $(e^{x_1},\ldots,e^{x_n})$ under $\gamma_n$.
\end{proposition}
\begin{proof}
Sufficiency follows from \eqref{br:comparison}. For necessity take
$T_0(x)=(e^{x_1},\ldots,e^{x_n})$, the gradient of $\sum_i e^{x_i}$.
Write $b=\sum_i x_i$, $\one=(1,\ldots,1)$ and let $\Phi_t$ be the flow of
\[
 X=(n-1-|x|^2)\one+bx .
\]
The radial speed is bounded by $(n-1)\sqrt n$, so the flow is
complete. As $\operatorname{div}X=x\cdot X=(n-1)b$, $\Phi_t$
preserves $\gamma_n$ and $T_0$ is the Brenier rearrangement
of $T_0\circ\Phi_t$.

Set $q(a)=\mathfrak n(\operatorname{diag}a)$ and $h(x)=q(e^x)$, with componentwise
exponential. By invariance $\mathfrak n$ acts by $q$ on singular values.
After the change of variables $x=\Phi_t(y)$, the matrix in the
variation integral is
$\operatorname{diag}(e^x)\mathrm D\Phi_t(\Phi_{-t}x)$. Almost everywhere
the entries $e^{x_i}$ are distinct and $q$ is differentiable at $e^x$
by local Lipschitz continuity and change of variables. Differentiating
the simple eigenvalues of the Gram matrix shows that the singular value
starting at $e^{x_i}$ has derivative $e^{x_i}\partial_i X_i=e^{x_i}(b-x_i)$
at zero.

For $|t|\le1$ the radial bound and $|\mathrm D X(x)|\le C(1+|x|)$ give
$\|\mathrm D\Phi_t(\Phi_{-t}x)-\Id\|\le |t|C e^{C(1+|x|)}$.
The difference quotients of the integrand are therefore bounded
by $Ce^{C(1+|x|)}$ for a larger $C$, an integrable function under
$\gamma_n$. Using $\sum_i\partial_i h=h$ and Gaussian integration
by parts, we obtain
\begin{align*}
 \left.\frac{\mathrm d}{\mathrm d t}\right|_0 V_{\mathfrak n,\gamma_n}(T_0\circ\Phi_t)
 &=\int\sum_i(b-x_i)\partial_i h\dd\gamma_n
 =\int(h-x\cdot\nabla h)\dd\gamma_n\\
 &=-\sum_i\int(x_i-1)e^{x_i}\partial_i q(e^x)\dd\gamma_n .
\end{align*}
Fix the other coordinates and write $u=x_i$. By sign invariance
$q$ is even in its $i$th argument and hence, by convexity,
nondecreasing on $[0,\infty)$ in that argument. Thus $m_i(u)=\partial_i^+q(e^x)$ is
nondecreasing and bounded by $q(e_i)$.
Since $\int(u-1)e^u\dd\gamma_1(u)=0$, the inner integral is
\[
 \int (u-1)e^u\big(m_i(u)-m_i(1)\big)\dd\gamma_1(u)\ge0 .
\]
It vanishes only if $m_i$ is almost everywhere constant.
Since $T_0$ minimizes variation along this flow, the derivative
at zero vanishes. Every summand has the same sign, so $q$ is
affine along almost every positive coordinate line. Dividing
by the varying coordinate and letting it tend to infinity,
we find that the slope is $q(e_i)$.
Symmetry makes these slopes equal to a common $c>0$. By Euler's identity
and continuity we have $q(a)=c\sum_i a_i$ on the closed positive orthant.
Thus every other norm in the stated class has strictly negative first
variation along this same flow.
\end{proof}

\subsection{Gram matrices and mean width}\label{br:polytopes}

For spherical multi-bubbles Wang~\cite{WangSullivan} and
Xu~\cite{XuMultiBubble} use concavity in the Gram matrix of the
sites to obtain sharp moment bounds.

\begin{remark}[Gram concavity]\label{br:gram}
Use a common random index of prescribed positive probabilities to select
sites $Y_1,Y_2$ from two configurations with zeroth site at the origin.
The sites of $(\sqrt{1-t}\,Y_1,\sqrt t\,Y_2)$ have Gram matrix
$(1-t)C_1+tC_2$. From \eqref{br:sum} we deduce concavity of the squared
Gaussian profile in the Gram matrix. For $0<t<1$ the similarity in the
equality case fixes the origin, so equality for nonzero $C_1,C_2$ holds
precisely when they are proportional, including on the boundary of the
cone. Lu \cite[\S7, before the proof of Proposition~7.1]{LuNoise}
also obtains concavity of the square by a spherical limit.
For strict concavity of the unsquared profile see \cite[Theorem~3]{Kanaan}.

At $C\succ0$ we can also see the equality direction in \eqref{tar:form}.
Write $S(C)$ for the Gaussian profile at the prescribed masses.
For $Y\succeq0$ the independent noise in Section~\ref{tar:fluxes}
changes the score covariance to $C+2tY$. Along this line the first
two derivatives at zero are $\hs{B}{Y}$ and $-\mathcal B[Y,Y]$.
Since $Q=C$ and $\lambda=1$, \eqref{trace} gives
\[
 \left.\frac{\mathrm d^2}{\mathrm dt^2}\right|_{t=0}S(C+2tY)^2
 =-2S(C)\mathcal B[Y^\perp,Y^\perp],\qquad
 Y^\perp=Y-\frac{\hs{B}{Y}}{S(C)}C .
\]
Gaussian integration and $B\succ0$ give smoothness in $C$, so this
quadratic identity extends to all symmetric $Y$. The second derivative
vanishes precisely in the scaling direction.
\end{remark}

\paragraph{Edge contraction and mean width of polytopes.}
The classical comparison assumes that all pairwise distances
contract and allows the exterior angles to vary
\cite[Theorem~1.5]{Gorbovickis}. With equal exterior angles we
can use the normal cones of the first polytope to select a common
vertex index as in Remark~\ref{br:gram}. The index changes across
a facet only between the endpoints of an edge.

\begin{corollary}[Edge contraction at fixed exterior angles]\label{br:width}
Let $P,Q\subset\R^n$ be convex polytopes with corresponding vertices
$x_i,y_i$ of equal exterior angles,
$\gamma_n(N_P(x_i))=\gamma_n(N_Q(y_i))$ for all $i$.
If $|y_i-y_j|\le|x_i-x_j|$ on every edge $[x_i,x_j]$ of $P$,
then $w(Q)\le w(P)$ for the mean width in $\R^n$. Equality holds precisely
when the correspondence extends to a Euclidean isometry.
\end{corollary}
\begin{proof}
For $G\sim\gamma_n$, we use the homogeneity of the support function $h_P$,
polar coordinates and \eqref{br:trace} to obtain
\[
 W(P):=\E h_P(G)=\tfrac12\E|G|\,w(P)
 =\Prof(\nabla h_P(G))=V_{\gamma_n}(\nabla h_P).
\]
On the interior of $C_i=N_P(x_i)$ put $f=(x_i,y_i)\in\R^{2n}$. The two
marginals of $f(G)$ are the laws of $\nabla h_P(G)$ and $\nabla h_Q(G)$
by equality of the angles. The Gaussian interface area $\omega_{ij}$
of $C_i,C_j$ is positive exactly when $[x_i,x_j]$ is an edge of
$P$, since their intersection is the normal cone of the smallest
face containing $x_i,x_j$. By \eqref{br:sum}, \eqref{intro:bv}
and \eqref{bv:perimeter},
\[
 \begin{aligned}
 \sqrt{W(P)^2+W(Q)^2}
 &\le \Prof(f(G))\le V_{\gamma_n}(f)\\
 &=\sum_{i<j}\omega_{ij}\sqrt{|x_i-x_j|^2+|y_i-y_j|^2}
 \le\sqrt2\,W(P).
 \end{aligned}
\]
For equal positive widths, equality in \eqref{br:sum} extends
$x_i\mapsto y_i$ to an affine similarity of ratio $W(Q)/W(P)=1$
by Proposition~\ref{br:joint}, hence to an isometry of $\R^n$.
The zero-width case and the converse are immediate.
\end{proof}

Applying the corollary in both directions recovers Kanaan's
reconstruction theorem \cite[Theorem~2]{Kanaan}. A labelled edge graph
with edge lengths and vertex exterior angles determines the polytope
up to isometry, since embedding in a common Euclidean space preserves
the Gaussian cone masses. In dimension three these masses are the
angular defects divided by $4\pi$, as in Winter's question
\cite{WinterQuestion}. 

\section{Optimal partitions and common coordinates}\label{sec:apps}

Gaussian Laguerre cells are determined by affine functions of the
Gaussian coordinates. On a finite-dimensional $\RCD$ space,
which functions play the role of these coordinates when a partition
attains the model bound?

Let $0=a_0,a_1,\ldots,a_k$ be affinely independent with $k\ge1$.
By \eqref{bv:perimeter} their distances $\sigma_{ij}$ are the interface
costs. These determine the Gram matrix $C$ by
$2C_{ij}=\sigma_{0i}^2+\sigma_{0j}^2-\sigma_{ij}^2$.
Fix positive masses $\pi_i$ summing to one and put
$\Prof=\Prof_N$, $\eta=\sum_i\pi_i\delta_{a_i}$ and $U_\eta=\Prof(\eta)$.
For these sites the masses determine the offsets $b(\pi)$ uniquely
once we set $b_0=0$, as in \eqref{tar:legendre}.

For probability weights $f=(f_0,\ldots,f_k)$ on $X$ with $\bar f_i=\pi_i$,
write $\Prof(f)$ and $\Delta_\xi(f)$ for the corresponding quantities
of $\sum_i f_i\delta_{a_i}$. For a partition $f_i=\one_{E_i}$ this is
the graph kernel $\delta_g$ with $g=\sum_i a_i f_i$. We omit the zeroth
coordinate in matrix products. We say that $f$ selects the maximum
of a list of scores if it gives weight one to the maximizing label.
In the partitions below this label is unique almost everywhere.

\subsection{Equality for simplex partitions}\label{fin:models}

On $(\R^n,\gamma_n)$ take $K=1$ and $N=\infty$. The Brenier map on
$E=\operatorname{span}\{a_1,\ldots,a_k\}$ sends $z$ to the site $a_i$
maximizing $a_i\cdot z+b_i(\pi)$ by \eqref{tar:legendre}.
Thus by Theorem~\ref{thm:rearrangement}\textup{(ii)},
$\Delta_{t_0}(f)=0$ at some $t_0>0$ precisely when $f$ selects
the maximum of $(0,Ax+b(\pi))$ with $AA^\top=C$. Such matrices
have rows $R^*a_i$ for isometries $R^*\colon E\to\R^n$ and exist
exactly when $k\le n$. Since $A$ is onto, the offsets amount to translation.

Now take a nontrivial $\RCD(K,N)$ probability space, $K>0$, $2<N<\infty$,
and rescale the distance so that $K=N-1$.
Here we need the Gram matrix $Q_\pi=C+\beta\beta^\top$ of the
lifted sites, where $\beta=\sqrt a\,b(\pi)$. Put
$E_N=\ker(-L-N)$ and $m=\dim E_N$.

Choose a basis $\theta=(\theta_1,\ldots,\theta_m)^\top$ of $E_N$ normalized by
$\int\theta\theta^\top\dd\mm=\Id_m/(N+1)$. Then
\[
               \Gamma(\theta)+\theta\theta^\top=\Id_m .
\]
Indeed, each $u\in E_N$ is Lipschitz \cite[Proposition~7.1]{AHPT}.
Since $Lu=-Nu$ and $\int\Gamma(u)\dd\mm=N\int u^2\dd\mm$,
the nonnegative measure
$\Gamma_2^L(u)-(N-1)\Gamma(u)-(Lu)^2/N$ has zero mass.
Substitution gives $L(\Gamma(u)+u^2)=0$ weakly, so
$\Gamma(u)+u^2$ is constant. Integrating, we find that the constant
is $(N+1)\int u^2\dd\mm$. We conclude by polarization.

In particular $|\theta|\le1$. For $T=v\cdot\theta$, $|v|=1$,
integration by parts against $\psi(T)$, $\psi\in C^1([-1,1])$, gives
\begin{equation}\label{fin:moments}
 \int(1-T^2)\psi'(T)\dd\mm=N\int T\psi(T)\dd\mm .
\end{equation}
Taking monomials for $\psi$ determines all moments of $T$ recursively.
The probability density proportional to $(1-t^2)^{(N-2)/2}$ on
$(-1,1)$ satisfies the same identity. By compact support this is
the density of $T$.
Thus affine scores with distinct linear parts tie only on a null set.

\begin{proposition}[Equality for a simplex]\label{qu:general}
Let $X$ be a nontrivial $\RCD(N-1,N)$ probability space with $2<N<\infty$.
For weights $f$ of positive means $\pi$, $\Delta_R(f)=0$ at one radius
if and only if $f$ selects the maximum of $(0,A\theta+\beta)$ almost
everywhere, where $A\in\R^{k\times m}$ and $AA^\top=Q_\pi$.
Such partitions exist exactly when $m\ge k$.
\end{proposition}

\begin{proof}
\emph{Recovering the model.}
Suppose $\Delta_R(f)=0$. The positive means make $f$ admissible.
By \eqref{obs:control} both nonnegative terms in \eqref{fwd:fixed}
vanish on every compact subinterval of $(0,\infty)$. Thus
$\Theta=Q$ for $p=H_rf$ and $b=b(p)$.
Since $B\succ0$, the drift square in \eqref{tar:deviation} with
$\alpha=1$ and the first two squares in \eqref{fwd:squares} vanish
as well. With dots denoting radial derivatives, we obtain, respectively,
\[
 \widehat L b=(N+1)b,\qquad
 \ddot b-\coth r\,\dot b-\frac{Lb}{N\sinh^2 r}=0,\qquad
 \nabla_X(\dot b-\coth r\,b)=0 .
\]

Subtracting the second equation from the first and dividing by
$N+1$ gives $\coth r\,\dot b+Lb/(N\sinh^2 r)=b$. Averaging over
$X$, we obtain $\partial_r\bar b=\tanh r\,\bar b$. The third
equation and Poincar\'e's inequality give
$\partial_r(b-\bar b)=\coth r\,(b-\bar b)$. Consequently
\[
 \sqrt a\,b=\cosh r\,\beta+\sinh r\,Z,\qquad \bar Z=0.
\]
The coefficients are independent of $r$ and agree on overlaps,
since the mean determines $\beta$ and the centered part determines $Z$.
By \eqref{fin:margin}, $p\to\pi$ uniformly as $r\downarrow0$, so
$\beta=\sqrt a\,b(\pi)$.

Substitution in the first equation gives $LZ=-NZ$, so $Z=A\theta$
for some $A$. In $\Theta=Q$ the mixed products of $\beta$ and $Z$
cancel, leaving $AA^\top=\Gamma(Z)+ZZ^\top=Q_\pi\succeq C\succ0$.
Hence $m\ge k$.

\emph{Recovering the cells.}
For any $\beta,A$ with $AA^\top=C+\beta\beta^\top$, let $f_A$
select the maximum of $(0,A\theta+\beta)$, unique almost everywhere
by \eqref{fin:moments}. Omitting the zeroth probability, we claim that
\begin{equation}\label{fin:ext}
 p_A=H_r f_A=\nabla\Lambda(b_A),\qquad
 b_A=(\cosh r\,\beta+\sinh r\, A\theta)/\sqrt a .
\end{equation}
Indeed, using the identities for $\theta$ we find
$\Gamma_\A(b_A)=C+a b_A b_A^\top$ and
$\widehat L b_A=(N+1)b_A$. Thus $\A b_A=v_{Q(b_A)}$ by
\eqref{trace}, and \eqref{tar:drift} gives
$\A\nabla\Lambda(b_A)=0$.

For each $z$, dividing the scores $a_i\cdot z+(b_A)_i$ by
$(\sinh r)/\sqrt a$ gives the limit $(0,A\theta+\beta)$ as
$r\to\infty$. Since the limiting maximizer is unique almost
everywhere, the cell probabilities $\nabla\Lambda(b_A)$ converge
to $f_A$ in $L^2$ by dominated convergence. Uniqueness in
\eqref{radial:eq} proves \eqref{fin:ext}. In the equality case we
have already found $b=b_A$ throughout $(0,\infty)$. Taking the
$L^2$ traces of $H_rf=H_rf_A$ as $r\to\infty$ gives $f=f_A$.

Conversely, letting $r\downarrow0$ in \eqref{fin:ext} gives
$\int f_A\dd\mm=\nabla\Lambda(\beta/\sqrt a)$. For
$\beta=\sqrt a\,b(\pi)$ these are the prescribed masses.
Moreover $\Diss=\Sval$ by \eqref{tar:grams}, so the flux is
constant by \eqref{true:flux} and the deficit vanishes at every
radius by \eqref{obs:finite}. If $m\ge k$ we can realize
$Q_\pi$ with $m$ columns.
\end{proof}

\begin{proof}[Proof of Theorem~\ref{thm:coordinates}\textup{(i)}]
The single-site case is immediate. Otherwise translate one site
to the origin. Since every finite infimum is attained
(Section~\ref{sec:scales}), equality in \eqref{intro:bv} for $\eta$
is equivalent to the existence of a partition attaining the model
bound. By Theorem~\ref{thm:scales} this amounts to zero deficit
at one radius, and by Proposition~\ref{qu:general} such a partition
exists exactly when $\dim E_N\ge k$.
\end{proof}

\subsection{Common coordinates for prescribed distributions}\label{guided:common}

Suppose $m\ge d+1$. Choose $d+1$ components $(x,u)$ of $\theta$
and put $c=\sqrt{N-1}$.
For simplex sites in $\R^d$ take the rows of $A$ to be
$(a_i^\top,-\beta_i)$ in these coordinates and zero elsewhere.
Then $AA^\top=C+\beta\beta^\top$ and
\[
 a_i\cdot x+\beta_i(1-u)=
 \frac{1-u}{c}\left(a_i\cdot\frac{cx}{1-u}+b_i(\pi)\right).
\]
Since $u<1$ almost everywhere by \eqref{fin:moments}, the common
factor leaves the maximizing label unchanged. The Laguerre scores in
parentheses use the same $Z=cx/(1-u)$ for all sites and masses.
The map $Z$ need not be injective, as we see by taking just two
coordinate functions on the sphere.

\begin{corollary}\label{qu:common}
Let $X$ be as in Proposition~\ref{qu:general} and suppose $m\ge d+1$
for some $d\ge1$. This holds, for instance, if one partition attains
the bound for $d+2$ affinely independent sites of positive masses.
Take $d+1$ components $(x,u)$ of the normalized basis $\theta$
and put $c=\sqrt{N-1}$. Then for \emph{every} $\eta\in\mathcal P_2(\R^d)$,
\begin{equation}\label{fin:common}
 Z=\frac{cx}{1-u},\qquad Z_\#\mm=\rho_d,\qquad
 V_\mm(T_\eta\circ Z)=\Prof_X(\eta)=c\,\Prof_N(\eta),
\end{equation}
where $T_\eta$ is the Brenier map from $\rho_d$ to $\eta$.
On the unit sphere $\Sp^n$ with $N=n\ge3$ one can take $d=n$,
so $Z$ is scaled stereographic projection.
\end{corollary}
\begin{proof}
Define $Z$ arbitrarily on the null set $\{u=1\}$. For $|v|=1$
and $t\in\R$, we have by \eqref{fin:moments}
\[
 \mm(v\cdot Z>t)
 =\mm\left(\frac{c\,v\cdot x+tu}{\sqrt{c^2+t^2}}>
                  \frac{t}{\sqrt{c^2+t^2}}\right)
 =\mm\left(u>\frac{t}{\sqrt{c^2+t^2}}\right).
\]
Thus $v\cdot Z$ has the law of $cu/\sqrt{1-u^2}$, namely $\rho_1$.
By \eqref{intro:model} and the Cram\'er--Wold theorem,
$Z_\#\mm=\rho_d$.

To estimate the variation we use two identities in place of Gaussian
integration by parts in \eqref{br:trace}. Put $R=1-u$. Locally on $\{R>0\}$,
\[
 R^2\Gamma(Z)=c^2\Id_d,\qquad
 -\operatorname{div}_\mm(R\nabla Z)=c^2Z.
\]
Indeed, expanding $R\nabla Z=c\nabla x-Z\nabla R$ and using
$\Gamma(\theta)=\Id_m-\theta\theta^\top$ gives the first
identity and $\Gamma(Z,R)=-Z$. Taking the divergence of the
same expression and using $Lx=-Nx$ and $LR=Nu$ gives the second.

For a smooth convex gradient $T=\nabla\phi$ with $T,\mathrm DT$
bounded, the first identity gives the singular values of
$\diff_X(T\circ Z)$ as $c/R$ times the eigenvalues of
$\mathrm DT(Z)\succeq0$. Integrating the trace by parts with
the second identity gives
\[
 V_\mm(T\circ Z)\le\int_X\frac cR\tr\mathrm DT(Z)\dd\mm
 =c\int z\cdot T(z)\dd\rho_d(z).
\]

To justify both steps near the pole, let $\chi=\chi_\epsilon(R)$
rise linearly from zero to one on $[\epsilon,2\epsilon]$.
The Lipschitz maps $\chi T(Z)$ converge to $T(Z)$ in $L^2$.
Testing the divergence identity against these maps gives
\[
 \int\chi\,\frac cR\tr\mathrm DT(Z)\dd\mm
 =c\int\chi\,Z\cdot T(Z)\dd\mm
   -\frac1c\sum_i\int T_i(Z)R\,\Gamma(\chi,Z_i)\dd\mm .
\]
Since $\mm(R<s)\asymp s^{N/2}$ near zero by \eqref{fin:moments},
integrating $R^{-1}$ on $\{R<2\epsilon\}$ bounds the omitted trace
by $O(\|\mathrm DT\|_\infty\epsilon^{(N-2)/2})$. As $\Gamma(R)\le2R$
and $R|\nabla Z_i|=c$, the last sum and the cost of
$T(Z)\otimes\diff_X\chi$ in the relaxation are both
$O(\|T\|_\infty\epsilon^{(N-1)/2})$. We may let $\epsilon\downarrow0$
since $N>2$ and $Z\cdot T(Z)$ is integrable.

For $T_\eta=\nabla\phi$, restrict the supremum in $\phi^{**}$ to
slopes of norm at most $M$. For large $M$ we obtain a finite
$M$-Lipschitz convex function $\phi_M$. The original supporting plane
is admissible where $|T_\eta|\le M$, so almost everywhere
\[
 |\nabla\phi_M-T_\eta|\le 2|T_\eta|\one_{\{|T_\eta|>M\}} .
\]
Mollifying $\phi_M$ preserves convexity and the gradient bound
and gives a bounded Hessian for each fixed mollification scale.
Since $\rho_d$ is absolutely continuous, the mollified gradients
converge to $\nabla\phi_M$ in $L^2(\rho_d)$ by dominated convergence.
Now let $M\to\infty$ in the displayed bound to obtain convergence
to $T_\eta$ in the same space. Since $Z_\#\mm=\rho_d$,
the compositions converge in $L^2(\mm)$ and the correlations converge
by Cauchy--Schwarz. Lower semicontinuity and optimality give
$V_\mm(T_\eta\circ Z)\le c\,\Prof_N(\eta)$, with the reverse
bound from \eqref{intro:bv}.
\end{proof}

\begin{proof}[Proof of Theorem~\ref{thm:coordinates}\textup{(ii)}]
The $d+2$ sites have affine dimension $d+1$. By \textup{(i)},
equality for their law implies $m\ge d+1$. Corollary~\ref{qu:common}
then gives a single $Z$ for all laws in $\mathcal P_2(\R^d)$.
\end{proof}

\subsection{How many cells determine the sphere?}\label{fin:sphere}

In Gaussian $\R^n$ the scores use at most $n$ independent directions.
On $\Sp^n$, $n\ge3$, take $N=n$ and the $n+1$ coordinate functions
for $\theta$. The radial derivative supplies one more direction
in $\Theta$, allowing $k\le n+1$. For a regular simplex of side one,
we thus recover by \eqref{bv:perimeter} the Gaussian multi-bubble
theorem for up to $n+1$ cells \cite{MN} and the spherical theorem
for up to $n+2$ cells
\cite{MNstructure,WangSullivan,LuWangXiaZhang,XuMultiBubble}.
If the corresponding rank condition fails, the infimum for the
simplex strictly exceeds the model bound since every finite infimum
is attained (Section~\ref{sec:scales}).

To recognize the spherical partitions for general costs, write
$D_*D_*^\top=C$ with $D_*\in\R^{k\times(n+1)}$, choose $u$ with $D_*u=\beta$ and put
$c=\sqrt{1+|u|^2}$. Up to rotation or reflection,
$A=D_*(\Id+uu^\top/(1+c))$ by the Gram identity. Hence
\[
 \frac{A\theta+\beta}{c+u\cdot\theta}
 =D_*\left(\frac{\theta+u+(u\cdot\theta)u/(1+c)}{c+u\cdot\theta}\right).
\]
The denominator is positive, so the maximizing label is unchanged.
The map in parentheses is conformal with factor $(c+u\cdot\theta)^{-1}$
and inverse given by replacing $u$ by $-u$. Thus the cells are
conformal images of those for $(0,D_*\theta)$. For unit costs
the latter have equal volume by symmetry.

\paragraph{Recovering distances at one radius.}
Let $N=n\ge3$ be an integer and suppose that $\Delta_R(f)=0$ for
$n+2$ affinely independent sites of positive masses on an
$\RCD(n-1,n)$ probability space. By Theorem~\ref{thm:scales},
$f$ is a partition, so $X$ is nontrivial. Proposition~\ref{qu:general}
gives at least $n+1$ independent eigenfunctions at $n$. Hence $X$
is the unit round sphere with normalized volume~\cite[Theorem~1.5(2)]{HM}.

The continuous representatives of $H_Rf$ determine all distances
by the formulas
\begin{equation}\label{fin:distance}
 Y_R=\frac{Q_\pi^{-1/2}\big(\sqrt a\,b(H_Rf)-\cosh R\,\beta\big)}{\sinh R},
 \qquad \dist_X(x,x')=\arccos\langle Y_R(x),Y_R(x')\rangle .
\end{equation}
Indeed, by \eqref{fin:ext} we have $Y_R=Q_\pi^{-1/2}A\theta$.
Both $Q_\pi^{-1/2}A$ and the change from the standard coordinates
to $\theta$ are orthogonal.

With one fewer label, take $A=(Q_\pi^{1/2},0)$ in standard
coordinates. The two poles then have identical probabilities
by \eqref{fin:ext}. Even the closed hemisphere, a reflection
quotient with $n$ equatorial eigenfunctions at $n$, admits
equality for $n+1$ labels.

\paragraph{Two quotients with the same three-site minima.}
For $j=2,3$ let $X_j$ be the quotient of the unit $\Sp^4$ by the
involution $\operatorname{diag}(\Id_j,-\Id_{5-j})$, with the pushforward
of normalized volume. Both are $\RCD(3,4)$ spaces by
\cite[Theorem~6.2]{GQ} and \cite[Corollary~1.2]{LiGlobal}.
Sobolev functions lift isometrically onto the invariant subspace
\cite[Theorem~5.12]{GQ}. Averaging tests over the group shows that
the eigenspace at $4$ lifts onto the span of $x_1,\ldots,x_j$.
Thus $\dim E_4=j$. Both quotients attain the model bound for all
laws on at most three sites. We apply Proposition~\ref{qu:general}
to noncollinear triples and Corollary~\ref{qu:common} with $d=1$
to sites on a line. For four affinely independent sites of positive
masses, Theorem~\ref{thm:coordinates}\textup{(i)} gives equality
on $X_3$ and a strict gap on $X_2$.

\subsection{Stability from two radii}\label{sec:radius}

The slope between two radii eliminates the model value $U_\eta$.

\begin{corollary}[Spectral pinching and partition stability]\label{stab:theorem}
In the setting of Proposition~\ref{qu:general}, fix weights $f$ of means
$\pi$ and $R>0$. Write $\Delta(\zeta_r)=\Delta_r(f)$ and $e_R=\Delta'(\zeta_R)$.
List the positive eigenvalues $\lambda_i$ of $-L$ in increasing order with multiplicity. Then
\begin{equation}\label{law:pinch}
 \min\{1,\lambda_k-N\}\lesssim e_R .
\end{equation}
For $k>N+1$, $e_R$ is bounded away from zero. Put
$\gamma=\min\{1,\lambda_{m+1}-N\}$. If $m\ge k$, there is a model
partition $f_A$ of the same masses with
\begin{equation}\label{fin:distanceL}
 \int_X\sum_{i=0}^k|f_i-(f_A)_i|\dd\mm\lesssim\sqrt{e_R/\gamma}.
\end{equation}
Constants depend only on $N,R,C,\pi$. The same estimates and the
same model apply with $D_{s,t}$ in place of $e_R$, since by concavity
\[
 D_{s,t}:=\frac{U(t)/h_N(t)-U(s)/h_N(s)}{\zeta_t-\zeta_s},
 \qquad e_R\le e_t\le D_{s,t}\le\Delta_t/\zeta_t
 \quad(0<s<t\le R).
\]
In particular $\zeta_R e_R\le\Delta_R$. For partitions,
$\Delta_R\le P_\sigma(\mathcal E)/\sqrt{N-1}-U_\eta$
by \eqref{obs:perimeter} and \eqref{bv:perimeter}.
\end{corollary}

\begin{proof}
\emph{Choosing the radius.}
Put $\epsilon=e_R$ and suppose it is small. To use the tangent
at $\zeta_R$ as an upper bound on a forward slope, we choose
$r\in I=[R+1,R+2]$. By \eqref{fin:margin} and the radial comparison
that follows it, all weights of means $\pi$ extend into a fixed
compact subset of the open simplex on $I$. Thus $B$ and $\mathcal B$
are uniformly positive definite. By \eqref{obs:control} we may choose
$r$ where \eqref{fwd:fixed} holds and
$\overline{\mathcal R_0}(r)\lesssim\epsilon$. Put $p=H_rf$ and write
\[
 \sqrt a\,b(p)=\cosh r\,\beta_r+\sinh r\,Z,\qquad \bar Z=0,\qquad
 G_r=C+\beta_r\beta_r^\top .
\]
Dots denote radial derivatives of $b=b(p)$. In \eqref{fwd:fixed}
we use \eqref{tar:deviation} with $\alpha=1$ and retain the first
two squares in \eqref{fwd:squares}. We obtain
\[
 \|\Theta-Q\|_2+\|\widehat Lb-(N+1)b\|_2+
 \left\|\ddot b-\coth r\,\dot b-\frac{Lb}{N\sinh^2 r}\right\|_2+
 \left\|\nabla(\dot b-\coth r\, b)\right\|_2
 \lesssim\sqrt\epsilon .
\]

Subtracting the expression in the third norm from that in the
second and averaging over $X$ gives
$|\,\overline{\dot b}-\tanh r\,\bar b\,|\lesssim\sqrt\epsilon$.
Combining this with the gradient bound on $\dot b-\coth r\,b$
and Poincar\'e's inequality, we obtain
$\sqrt a\,\dot b=\sinh r\,\beta_r+\cosh r\,Z+O_{L^2}(\sqrt\epsilon)$.
In $\Theta-Q=a\dot b\dot b^\top+\Gamma(Z)-C-abb^\top$ the mixed
products cancel as in Proposition~\ref{qu:general}. By Cauchy--Schwarz,
\begin{equation}\label{law:chosen}
 \|\Gamma(Z)+ZZ^\top-G_r\|_1\lesssim\sqrt\epsilon .
\end{equation}

\emph{Spectral pinching.}
For a Rayleigh quotient bound of order $\epsilon$ we use the last
term of \eqref{fwd:squares}. For $v=\xi^\top Z$ we claim
\begin{equation}\label{fin:spectral}
 0\le N\int_X(\Gamma(v)-Nv^2)\dd\mm
 \le\int_X((Lv)^2-N\Gamma(v))\dd\mm\lesssim\epsilon|\xi|^2 .
\end{equation}
The first two inequalities follow by expanding $v$ in eigenfunctions,
since $\mu\ge N$ on the centered subspace. For the last inequality
the source term \eqref{fwd:src} dominates
$2a(\sinh r)^{-2}\hs{B}{\mathcal R(Z)}$, where
$\mathcal R(v)=\Gamma_2^L(v)-(N-1)\Gamma(v)-(Lv)^2/N$ is a
nonnegative measure of total mass $(N-1)/N$ times the last integral
in \eqref{fin:spectral}. Since $B$ is uniformly positive definite,
this mass is bounded by a constant times
$|\xi|^2\overline{\mathcal R_0}(r)$.

Integrating \eqref{law:chosen} and using \eqref{fin:spectral} to
replace $\int\Gamma(Z)\dd\mm$ by $N\int ZZ^\top\dd\mm+O(\epsilon)$
gives $(N+1)\int ZZ^\top\dd\mm=G_r+O(\sqrt\epsilon)$.
Since $G_r\succeq C\succ0$, for small $\epsilon$ the components of
$Z$ span a $k$-dimensional space with Rayleigh quotients at most
$N+O(\epsilon)$. The min--max principle proves \eqref{law:pinch}.

For $W=G_r^{-1/2}Z$, \eqref{law:chosen} gives
$\|\Gamma(W)+WW^\top-\Id_k\|_1\lesssim\sqrt\epsilon$. Taking the
largest eigenvalue and using $\Gamma(W)\succeq0$, we obtain
$k/(N+1)=\int|W|^2\dd\mm+O(\sqrt\epsilon)\le1+O(\sqrt\epsilon)$.
This proves the positive lower bound when $k>N+1$.

\emph{Projection and correction of the masses.}
Suppose $\mu(\mu-N)\ge N\gamma_*$ for some $0<\gamma_*\le1$
and every eigenvalue $\mu>N$ occurring in a component of $Z$.
Put $q=\sqrt{\epsilon/\gamma_*}$ and project $Z$ onto $E_N$
componentwise, writing $\Pi_N Z=M_0\theta$. Since $\bar Z=0$,
\eqref{fin:spectral} and orthogonality give
\[
 \|Z-\Pi_N Z\|_2^2\lesssim q^2,\qquad
 M_0M_0^\top=(N+1)\int ZZ^\top\dd\mm+O(q^2)
            =G_r+O(\sqrt\epsilon+q^2).
\]
As $G_r\succeq C\succ0$, small $q$ forces $M_0$ to have full row
rank, and in particular $m\ge k$.

For \eqref{fin:distanceL} take $\gamma_*=\gamma$. We may assume $q$
small since the distance is at most two. Write
$M_0=(M_0M_0^\top)^{1/2}P$, $PP^\top=\Id_k$.
Replacing $M_0$ by $G_r^{1/2}P$ costs $O(q)$. By \eqref{fin:ext}
and smoothness of $\nabla\Lambda$ on bounded offsets, the resulting
model with offset $\beta_r$ has extension within $O(q)$ of $p$ in $L^2$.
Its mean $\nabla\Lambda(\beta_r/\sqrt a)$ is within $O(q)$ of $\pi$,
so $|\beta_r-\beta|\lesssim q$ by local inversion. Taking
$A=Q_\pi^{1/2}P$ restores the masses with $\|p-H_rf_A\|_2\lesssim q$.

\emph{From scores to the original weights.}
Put $L_*=\int_X(A\theta+\beta)\cdot(f_A-f)\dd\mm\ge0$.
The supporting plane of $\Prof$ at $H_tf_A$, where $\nabla\Prof=-b$,
gives for every $t>0$
\[
 \Delta_t(f)\le
 \frac{\int_X b(H_tf_A)\cdot H_t(f_A-f)\dd\mm}{h_N(t)}
 =\frac{\sinh t\,\psi_N(t)}{\sqrt a\,h_N(t)}L_*
 =\kappa_N\zeta_t L_*,\qquad \kappa_N=\frac{N}{\sqrt{N-1}} .
\]
Indeed, $\Delta_t(f_A)=0$. In \eqref{fin:ext} the constant part
cancels by equality of the means and $H_t$ is self-adjoint.
The last equality follows from \eqref{bv:h}, \eqref{obs:mean} and
$\psi_N(t)=N\sinh^{-N}t\int_0^t\sinh^N v\dd v$, which solves the
multiplier equation with limit one at infinity.

At $r$ the Taylor error is $O(\|p-H_rf_A\|_2^2)=O(q^2)$.
Subtracting the upper bound at $R$ and using concavity, we obtain
\[
 \kappa_N(\zeta_r-\zeta_R)L_*\le\Delta_r-\Delta_R+O(q^2)
 \le(\zeta_r-\zeta_R)e_R+O(q^2).
\]
Since $r\ge R+1$ and $e_R\le q^2$, we have $L_*\lesssim q^2$.

\emph{From score loss to distance.}
For random scores $s_i$ let $I_*$ be a maximizing index and $J$ any
random index. For a distance $d_{ij}$ on the labels and any $v>0$,
\begin{equation}\label{fin:scores}
 \E d_{I_*J}\le\frac{\E(s_{I_*}-s_J)}{v}
       +\sum_{i<j}d_{ij}\mathbb{P}\{|s_i-s_j|\le v d_{ij}\}.
\end{equation}
Indeed, on $\{I_*\ne J\}$ either the loss exceeds $v d_{I_*J}$
or the pair $\{I_*,J\}$ contributes to the sum.

For $(0,A\theta+\beta)$ use the discrete metric and draw $J$ with
probabilities $f_i(x)$ given $x$. Then $\E d_{I_*J}$ is half the left
side of \eqref{fin:distanceL}. Each score difference has linear part of
length at least $\sigma_{ij}$, hence bounded density by \eqref{fin:moments}.
Optimizing $O(q^2/v+v)$ gives \eqref{fin:distanceL}.
\end{proof}

\paragraph{Dependence on the next spectral gap.}
For $n\ge3$ take the spherical suspension of the round $(n-1)$-sphere
of radius $0<\rho<1$. In coordinates $(t,\omega)\in(0,\pi)\times
\Sp^{n-1}$ it has metric
$\mathrm dt^2+\rho^2\sin^2t\,g_{\Sp^{n-1}}$ and normalized volume. It is
$\RCD(n-1,n)$ by \cite[Theorem~1.1]{Ketterer} and
\cite[Corollary~1.2]{LiGlobal}. Relative to the unit sphere the
probability measure is unchanged and the angular energy is multiplied
by $\rho^{-2}$. This comparison extends from the smooth part by cutting
off the tips at cost $O(\epsilon^{n-2})$ for bounded Lipschitz functions
and using density. On mean-zero functions the Rayleigh quotient
is at least the round one, hence at least $n$, with equality
for $\cos t$. Equality requires a round first eigenfunction
with zero angular energy, so $E_n=\operatorname{span}\{\cos t\}$.
The Rayleigh quotient of
$\sin t\,\omega_1$, orthogonal to constants and $\cos t$, tends to
$n$ as $\rho\uparrow1$. Thus the next spectral gap tends to zero.

For two sites at unit distance take the cell $\{\omega_1>0\}$ in
the angular variable. Its normalized perimeter is $\rho^{-1}$ times
that of a round hemisphere, by the area and volume factors
$\rho^{n-2}$ and $\rho^{n-1}$ (the tips cost $O(\epsilon^{n-1})$ in perimeter). By Corollary~\ref{stab:theorem},
$\zeta_R e_R\le\Delta_R\le U_\eta(\rho^{-1}-1)\to0$ for fixed $R$.
Since $E_n$ is spanned by $\cos t$ and the masses agree, the model cells are
$\{\pm\cos t>0\}$.
The angular cell is independent of $t$, so its symmetric difference
with either model cell has measure $1/2$.

\subsection{First moments at complete averaging}\label{details:distance}

In the suspension, the mode just above $N$ is hard to distinguish
from a first eigenfunction at a fixed radius. At complete averaging
it decays faster. The slope at $\zeta=0$ isolates the first moments.

In the setting of Proposition~\ref{qu:general} put
$Y=\sqrt{N+1}\,\theta$. On standard Gaussian space take $K=1$,
$N=\infty$ and $Y(x)=x$. In either case put
\[
 M=\int_X fY^\top\dd\mm,\qquad
 \alpha_N^2=1-N^{-2},\qquad
 \mathcal D_{\rm mom}(f)=U_\eta-
       \frac{\|(\Hess E(\pi))^{1/2}M\|_{\mathrm{HS}}^2}{\alpha_N^2}.
\]
Here $M$ contains the first moments of the weights $f_i$, $1\le i\le k$.
We take $\alpha_\infty=1$ and use the energy $E$ in mass coordinates
from Section~\ref{sec:target}. We claim that
\begin{equation}\label{qu:mom}
 0\le\frac{2\Delta_\xi(f)}{\zeta_\xi}\le
 \lim_{\zeta_\xi\downarrow0}\frac{2\Delta_\xi(f)}{\zeta_\xi}
 =\mathcal D_{\rm mom}(f).
\end{equation}
In particular the moment deficit vanishes precisely for the model
partitions of Section~\ref{fin:models}, by Theorem~\ref{thm:scales}.
For the regular simplex on the sphere see
\cite[Corollary~3.9]{LuWangWangXiaZhang}.

To compute the right derivative at zero write $H_\xi Y=\chi Y$,
where $\chi=e^{-t}$ for heat and $\chi=\psi_N(r)=Nr/(N+1)+O(r^3)$
in finite dimension by Section~\ref{sec:radius}.
By \eqref{bv:h} and \eqref{obs:mean},
$\zeta_\xi=\alpha_N^2\chi^2+O(\chi^4)$ and $h_N=1-\zeta_\xi/2+O(\zeta_\xi^2)$.

In finite dimension, for $\mu>N$ we have
$\psi_\mu(r)/\psi_N(r)\lesssim_N(\tanh r)^{\nu_\mu-1}\to0$
by Section~\ref{sec:mult}. The quotients are uniformly bounded,
so dominated convergence in the spectral representation gives
$(H_r-\Pi_0)/\chi\to\Pi_N$ strongly on $L^2$, where $\Pi_0,\Pi_N$
project onto constants and $E_N$. For heat the Hermite expansion
leaves just the linear functions after the same normalization.

Since the components of $Y$ are orthonormal, we obtain
\[
 H_\xi f=\pi+\chi MY+o_{L^2}(\chi),\qquad
 U=U_\eta-\tfrac12\chi^2\|(\Hess E(\pi))^{1/2}M\|_{\mathrm{HS}}^2+o(\chi^2).
\]
For $m=0$ the moment terms vanish. The fixed mean cancels the
linear term in $U$, and $\Hess\Prof=-\Hess E$ gives the quadratic
term. The Taylor remainder divided by the squared increment is
bounded on the simplex and tends to zero at $\pi$. The squared
increments divided by $\chi^2$ are uniformly integrable by the
strong $L^2$ expansion above. Dividing $U$ by $h_N$ and using
$\zeta_\xi/\chi^2\to\alpha_N^2$ proves \eqref{qu:mom}.

In the suspension the centered indicator of $\{\omega_1>0\}$ is
orthogonal to $\cos t$. Thus $\mathcal D_{\rm mom}=U_\eta$ even as
$\Delta_R\to0$ at every fixed radius.

In finite dimension \eqref{qu:mom} and Corollary~\ref{stab:theorem}
give, for $0<s<t\le R$,
\[
 \gamma\mathcal D_{\rm mom}(f)\lesssim_{N,R,C,\pi} e_R
 \le D_{s,t}\le\Delta_t/\zeta_t\le\mathcal D_{\rm mom}(f)/2 .
\]
For the first bound, if $m\ge k$ and $q^2=e_R/\gamma$ is small,
let $t\downarrow0$ in $\Delta_t\le\kappa_N\zeta_t L_*$ to get
$\mathcal D_{\rm mom}\le2\kappa_N L_*\lesssim q^2$.
Otherwise use $\mathcal D_{\rm mom}\le U_\eta$ and, for $m<k$,
$\gamma\le\min\{1,\lambda_k-N\}$ in \eqref{law:pinch}.

Conditioning on $\theta$ removes the gap from the distance bound.
\begin{corollary}[First-moment stability]\label{mom:uniform}
Under the hypotheses of Proposition~\ref{qu:general}, if $m\ge k$
there exists a model partition $f_A$ of the same masses such that
\[
 \int_X\sum_{i=0}^k|f_i-(f_A)_i|\dd\mm
     \lesssim_{N,C,\pi}\sqrt{\mathcal D_{\rm mom}(f)} .
\]
If $m<k$, then $\mathcal D_{\rm mom}(f)\ge c(N,C,\pi)>0$.
\end{corollary}
\begin{proof}
Conditioning on $\theta$ preserves means and first moments. Thus
$\widetilde f=\E[f\mid\theta]$ has the same moment deficit as $f$.
Put $\mathcal H_\theta=L^2(\sigma(\theta))$. On this subspace
$-L$ has no spectrum in $(N,2(N+1))$.
Indeed, for any polynomial $P$ the chain rule gives
\[
 L(P(\theta))=
 \big(\Delta P(x)-x^\top(\Hess P(x))x-Nx\cdot\nabla P(x)\big)_{x=\theta}.
\]
For the space $\mathcal V_j$ of polynomials in $\theta$ of degree
at most $j$ we thus have
$(L+j(j+N-1))\mathcal V_j\subset\mathcal V_{j-1}$ for $j\ge1$.
By self-adjointness $-L$ acts on $\mathcal V_j\ominus\mathcal V_{j-1}$
as $j(j+N-1)$. Polynomial density on the compact range proves
the spectral assertion and invariance of $\mathcal H_\theta$ under $H_r$.

Use the proof of Corollary~\ref{stab:theorem} at $R=1$ with
$\epsilon=e_1(\widetilde f)\le\mathcal D_{\rm mom}(f)/2$ by
\eqref{qu:mom} and concavity. For small $\epsilon$, the offsets of
$H_r\widetilde f$ and hence $Z$ are $\theta$-measurable. Thus all modes
of $Z$ above $N$ satisfy $\mu(\mu-N)\ge2(N+1)(N+2)$. Taking $\gamma_*=1$
after \eqref{fin:spectral} forces $m\ge k$ and gives the desired bound
for $\widetilde f$ with $q=\sqrt\epsilon$. For large $\epsilon$ the
distance, when a model exists, is at most two.

This bound for $\widetilde f$ transfers to $f$ without loss.
Given $\theta$, each $(f_A)_i$ is fixed at zero or one, so
$z\mapsto|z-(f_A)_i|$ is affine on $[0,1]$ and
$\E[|f_i-(f_A)_i|\mid\theta]=|\widetilde f_i-(f_A)_i|$.
\end{proof}

In finite dimension we can also express the moment deficit as
an integral of the Bochner remainder,
\begin{equation}\label{mom:integral}
 \mathcal D_{\rm mom}(f)=G(0+)=\frac1a\int_0^\infty
 \frac{\int_0^s\sinh^N r\cosh r\,\overline{\mathcal R_0}(r)\dd r}
      {\sinh^N s\cosh^2 s}\dd s .
\end{equation}
The first equality follows from \eqref{qu:mom} and the limit
after \eqref{obs:factors}. For the second let $R\downarrow0$
in the integral preceding \eqref{obs:control} and use monotone convergence.

\paragraph{From the Hessian to the nuclear norm.}
At $B=B(b(\pi))$ we have $B^{-1}=\Hess E(\pi)$ and
$\|Q_\pi^{1/2}B^{1/2}\|_{\mathrm{HS}}^2=U_\eta$ by \eqref{tar:grams}.
Applying nuclear norm duality and the Hilbert--Schmidt
Cauchy--Schwarz inequality to $(Q_\pi^{1/2}B^{1/2})(B^{-1/2}M)$
gives the first bound in
\begin{equation}\label{qu:initial}
 \frac{\|Q_\pi^{1/2}M\|_*^2}{\alpha_N^2U_\eta^2}
 \le\frac{\|(\Hess E(\pi))^{1/2}M\|_{\mathrm{HS}}^2}{\alpha_N^2U_\eta}
 \le 1-\left(\frac{U_0}{U_\eta}\right)^{q_N}.
\end{equation}
For the second bound we must retain the initial profile. Dividing
\eqref{obs:initial} by $h_N$ gives
$\Delta_\xi\ge(h_N^{-1}-1)U_0^{q_N}/U_\eta^{q_N-1}$.
We use $2(h_N^{-1}-1)/\zeta_\xi\to1$ in \eqref{qu:mom}.

In the Gaussian case $Q_\pi=C$ and $M(u)^\top M(u)=M^\top CM$
for $u_x=\sum_i f_i(x)\delta_{a_i}$. Thus \eqref{qu:initial} and
the expansion at $\pi$ give
\[
 M_*^2\le F'_-(1)=U_\eta\|(\Hess E(\pi))^{1/2}M\|_{\mathrm{HS}}^2
 \le U_\eta^2-U_0^2 .
\]
The same Hessian measures gradients at the initial end of \eqref{obs:chord}
for interior Sobolev weights. For two sites $U_\eta\Hess E(\pi)=C$,
so the first bound is always attained. For $k\le n$, equality in
\eqref{br:slopes} at $0<b<1$ characterizes the measure-valued maps minimizing
energy loss at fixed $U_0$.

\subsection{Gaussian stability at fixed initial energy}\label{sec:gaussian-stability}

On $(\R^n,\gamma_n)$ fix the simplex law $\eta$ and suppose
$k\le n$. Identify the span of the sites with $\R^k$ and let
$T$ be the Brenier map from $\gamma_k$ to $\eta$. For a measure-valued map
$u_x=\sum_i f_i(x)\delta_{a_i}$ of average $\eta$, the initial energy
determines $U_0$ by \eqref{intro:gap}. Put
$\rho=\sqrt{1-U_0^2/U_\eta^2}$ and $C_*=2\varphi_1(0)\sum_{i<j}\sigma_{ij}$,
where $\varphi_1$ is the standard Gaussian density on the line.
For some linear $R\colon\R^n\to\R^k$ with $RR^*=\Id_k$, the measure-valued map
$v_x=\operatorname{Law}_{Z\sim\gamma_k}T(\rho Rx+\sqrt{1-\rho^2}Z)$
satisfies
\begin{equation}\label{qu:stability}
 \left(\int W_1(u_x,v_x)\dd\gamma_n(x)\right)^2
 \le\frac{4C_*}{U_\eta}\big(U_\eta^2-U_0^2-M_*^2\big).
\end{equation}
By Theorem~\ref{thm:rearrangement}\textup{(ii)}, $v$ minimizes
the energy loss at every positive time under the same constraints.

In the static coupling of Proposition~\ref{br:point}, extend the
partial polar factor of $M(u)$ to a coisometry $R$. Then
$\E[RG\cdot A]=M_*$ and $\E[Z\cdot A]=U_0$. Since $Z$ is independent
of $G$, the vector $W=\rho RG+\sqrt{1-\rho^2}Z$ has law $\gamma_k$,
and conditionally on $G$ the pair $(A,T(W))$ couples $u_G$ and $v_G$.
Put $s_i=a_i\cdot W+b_i(\pi)$ and write $A=a_J$. The offsets cancel
in expectation since $A$ and $T(W)$ have the same law. Thus
\[
 \E[\max_i s_i-s_J]=U_\eta-\E[W\cdot A]=\rho(U_\eta\rho-M_*)
 \le (U_\eta^2-U_0^2-M_*^2)/U_\eta ,
\]
where we used $M_*\le\rho U_\eta$.

Apply \eqref{fin:scores} with $d_{ij}=\sigma_{ij}$ and $a_{I_*}=T(W)$.
Each $(s_i-s_j)/\sigma_{ij}$ is Gaussian of variance one, so
$\mathbb{P}\{|s_i-s_j|\le h\sigma_{ij}\}\le 2h\varphi_1(0)$ for $h>0$.
Thus the mean $W_1$ distance is bounded by
$\E\sigma_{I_*J}\le\E(s_{I_*}-s_J)/h+C_*h$.
Taking the infimum over $h>0$ proves \eqref{qu:stability}.

The square root rate in \eqref{qu:stability} is sharp even for
graphs. On the line interchange the values of $\one_{\{x>0\}}$
on $(-h,0)$ and $(0,h)$. For small $h>0$ the moment is
$2\varphi_1(h)-\varphi_1(0)=U_\eta(1-h^2+O(h^4))$. Thus the
deficit is of order $h^2$, while the least distance to the two
model graphs is $2\int_0^h\varphi_1(x)\dd x\asymp h$.

\section{Recovering the source and the target}\label{sec:local}

What can we recover from \eqref{eq:D} on two-point laws?
Testing the lower bound on every pair with small perturbations
of constant weights determines the target and its base measure.
On one fixed pair the upper bound for variable weights then recovers
the curvature-dimension condition on $X$.

Throughout this section and Section~\ref{sec:energy}, $K\in\R$ and
$2<N\le\infty$. Let $(X,\dist,\mm)$ be a nontrivial complete separable
length space with a full-support probability measure. Assume that
$W^{1,2}(X)$ is Hilbert and that every Sobolev function with weak
gradient at most one has a $1$-Lipschitz representative. The heat flow
of $\Ch(f)=\tfrac12\int_X\Gamma(f)\dd\mm$, where
$\Gamma(f)=|\nabla f|^2$, is a conservative symmetric Markov
semigroup~\cite{AGSch}. Its generator $L$ also determines the
harmonic extension in Theorem~\ref{thm:comparison}. The construction
at the beginning of Section~\ref{sec:mult} requires no curvature bound.
We interpret \eqref{eq:D} weakly as at the beginning of
Section~\ref{sec:forward}.

\subsection{A common scale for two-point profiles}

Let $Y$ be a complete separable geodesic space,
$\rho\in\mathcal P_2(Y)$ a non-Dirac measure and $W\sim\rho$.
In the notation of Theorem~\ref{thm:characterization}, $p$ is
the mass assigned to $y$, so in general we have only
$I_{z,y}(p)=I_{y,z}(1-p)$. For $y\ne z$ put
\[
 D_{y,z}=\tfrac12\big(\dist_Y^2(W,z)-\dist_Y^2(W,y)\big),\qquad
 X_{y,z}=D_{y,z}-\E D_{y,z}.
\]
The difference belongs to $L^2$ since
$2|D_{y,z}|\le\dist_Y(y,z)(2\dist_Y(W,y)+\dist_Y(y,z))$.

If we send $W$ to $y$ with conditional probability $\alpha(W)$
of mean $p$, we save $\E[(\alpha-p)D_{y,z}]=\E[\alpha X_{y,z}]$
in half the squared cost relative to the independent assignment.
To maximize this saving we choose the largest values of $X_{y,z}$,
splitting any atom at the threshold as needed. Thus, with $q_{y,z}$
the increasing rearrangement of $X_{y,z}$,
\begin{equation}\label{inv:quantile}
 I_{y,z}(p)=\sup_{0\le\alpha\le1,\ \E\alpha=p}\E[\alpha X_{y,z}]
           =\int_{1-p}^1 q_{y,z}(v)\dd v .
\end{equation}

Hence $J_{y,z}$ is concave, belongs to $H^1_0(0,1)$ and satisfies
$J_{y,z}'(p)=q_{y,z}(1-p)/\dist_Y(y,z)$ almost everywhere.
Thus \eqref{local:scale} becomes
\[
 c_\rho^2=(1-a)\sup_{y\ne z}\frac{\Var_\rho D_{y,z}}{\dist_Y(y,z)^2}.
\]
Distinct $y,z\in\supp\rho$ give positive variance since $D_{y,z}$
takes different values there. Assuming $c_\rho<\infty$, we have
$(1-a)\int_0^1(J_{y,z}')^2\dd p\le c_\rho^2$ for every pair.

Fix $y\ne z$ and write $J=J_{y,z}$. For
$u=p\delta_y+(1-p)\delta_z$ and $\Phi=\dist_Y(\cdot,z)$ we have
$m_\Phi(v)=\dist_Y(y,z)q$, where $v=H_\xi u$ and $q=H_\xi p$. The normalized
profile is $\Sval=\dist_Y(y,z)J(q)/c_\rho$. If $J$ is smooth and positive in
the interior, the two rows of $\diff_{\A}(m_\Phi(v),\sqrt a\,\Sval)$
are proportional there. The lower bound in \eqref{eq:D} gives
\[
 (c_\rho^2+aJ'(q)^2)\Gamma_\A(q)
 \le -J(q)J''(q)\Gamma_\A(q).
\]
For a concave $J$ the second derivative may have a singular part.
We therefore keep $\A J(q)$ intact. Bounding the Hilbert--Schmidt
norm by the nuclear norm in \eqref{eq:D} gives \eqref{inv:lower}
below with $c=c_\rho$. The same $c$ bounds the energy of $J$ from
above, and this will rule out any singular part.

\begin{lemma}[Rigidity of a two-point profile]\label{inv:profile}
Let $c>0$ and let $J\in H^1_0(0,1)$ be concave with
$(1-a)\int_0^1(J')^2\dd p\le c^2$. Fix a bounded nonconstant
$f\in W^{1,2}(X)$. Suppose that for almost every $b\in(0,1)$
there is a sequence $\eps\downarrow0$, possibly depending on $b$,
along which $q=b+\eps H_\xi f$ satisfies
\begin{equation}\label{inv:lower}
 c^2\Gamma_\A(q)+a\Gamma_\A(J(q))\le -J(q)\A J(q),
\end{equation}
with $\A J(q)\in L^2$ on compact interior strips.
Then $J=cI_N$.
\end{lemma}

\begin{proof}
Put $g=H_\xi f$. If the energy of $f$ were zero, applying the
Sobolev-to-Lipschitz property to all multiples of $f$ would make
$f$ constant. Since $g\to f$ in $W^{1,2}$ as $s\downarrow0$ by spectral calculus,
there is a smooth nonnegative cutoff $\chi$ supported in an
interior interval with
$\mathcal E:=\int\chi\Gamma_\A(g)\dd\mm\dd\xi>0$.
This rules out $J\equiv0$ in \eqref{inv:lower}. By concavity
$J>0$ in the interior.

For almost every $b$ the hypothesis holds and the monotone right
derivative of $J$ is differentiable. Integrating this derivative
gives a second-order expansion at $b$ with second derivative
$J''_{\rm ac}(b)$, the density of the absolutely continuous part
of $J''$. Since $g$ is bounded, the remainder at $b+\eps g$
is uniformly $o(\eps^2)$ along the sequence for $b$.
Moving $\A$ onto $\chi$ by duality and using $\A g=0$ and
$\A(g^2)=2\Gamma_\A(g)$, we obtain
\[
 -\eps^{-2}\int\chi\,\A J(q)\dd\mm\dd\xi
 \longrightarrow -J''_{\rm ac}(b)\mathcal E .
\]

On the shrinking range of $q$ the Lipschitz constant of
$J(s)-J'(b)s$ tends to zero by concavity. Hence
$\eps^{-2}\Gamma_\A(J(q))\to J'(b)^2\Gamma_\A(g)$ in $L^1$ on the
strip, including the radial part for finite $N$.
Since $J(q)\to J(b)>0$ uniformly, we can divide \eqref{inv:lower}
by $J(q)$, test with $\chi$ and pass to the limit after division
by $\eps^2$. Cancelling $\mathcal E$ gives
$-J J''_{\rm ac}\ge c^2+a(J')^2$ almost everywhere.

The singular part of $-J''$ is nonnegative by concavity. Thus
$\nu=-J''-(c^2+a(J')^2)/J$ is a nonnegative measure in $(0,1)$.
Test with $(J-\tau)_+$, $\tau>0$, which has compact support in
$(0,1)$ and admits smooth approximation both uniformly and in $H^1$.
We obtain
\[
 0\le\int(J-\tau)_+\dd\nu
 =\int_{\{J>\tau\}}(J')^2\dd p
 -\int(1-\tau/J)_+\big(c^2+a(J')^2\big)\dd p .
\]
As $\tau\downarrow0$ the right side tends to
$(1-a)\int(J')^2\dd p-c^2\le0$. By monotone convergence
$\int J\dd\nu=0$. Since $J>0$ in the interior, $\nu=0$.

The equation first gives $J\in W^{2,1}_{\rm loc}$ and then smoothness.
Both $J/c$ and $I_N$ solve \eqref{inv:model} with zero boundary
values. At a positive interior maximum of their difference the
larger function would have strictly larger second derivative.
Interchanging them proves equality.
\end{proof}

\subsection{From distances to coordinates}\label{inv:reconstruct}

Under the lower bound in Theorem~\ref{thm:characterization}\textup{(iii)},
\eqref{local:scale} and Lemma~\ref{inv:profile} give $J_{y,z}=c_\rho I_N$
for every pair.
Since $I_N'(\omega)$ has law $\rho_1$ for uniform $\omega$,
differentiating \eqref{inv:quantile} shows that $X_{y,z}$ has the
law of $c_\rho\dist_Y(y,z)Z_{N,1}$.

These laws determine the lengths of the vectors we seek. To put
the vectors in a common space, observe that all the $X_{y,z}$
are functions of the same random point $W$. Fix $o\in Y$ and put
$X_{o,o}=0$ and $\sigma_N^2=\E Z_{N,1}^2$. The identity
$X_{y,o}-X_{z,o}=X_{y,z}$ gives an isometric embedding
\[
 \iota\colon Y\longrightarrow L^2(\rho),\qquad
 \iota(y)=\frac{X_{y,o}}{c_\rho\sigma_N}.
\]
Its image contains zero, is closed by completeness and is convex
since geodesics map to straight segments.

Identify $Y$ with this image and let $H$ be its closed linear
span. We now regard $W$ as an $H$-valued random variable and put
$m_0=\E W$. Expanding the squared distances gives
\[
 X_{y,z}=\langle W-m_0,y-z\rangle
 \ \stackrel{\rm law}{=}\ c_\rho\|y-z\|Z_{N,1}.
\]
This determines all projections of $W-m_0$. Indeed, any finite
linear combination $\sum_i t_i y_i$ with $T=\sum_i|t_i|>0$
can be written as $T(y-z)$ with $y,z\in Y$. Use the positive and
negative parts of the coefficients divided by $T$ and complete
both convex combinations with the point zero. By $L^2$ continuity,
$\langle W-m_0,h\rangle\stackrel{\rm law}{=}c_\rho\|h\|Z_{N,1}$
for all $h\in H$.

By Bessel's inequality,
$k c_\rho^2\sigma_N^2\le\E\|W-m_0\|^2$ for every orthonormal
$k$-tuple. Hence $H$ has finite dimension, say $k$. The projections
identify the law of $W$ as that of $m_0+c_\rho Z_{N,k}$. Its
support is all of $H$, so the closed set $Y$ equals $H$.

In these coordinates the translation $m_0$ cancels when we subtract
the optimal cost from the independent cost. Thus for \emph{every}
$\eta\in\mathcal P_2(\R^k)$,
\begin{equation}\label{inv:all}
 \Prof_\rho(\eta)=c_\rho\sup_{Z\sim\rho_k,\,V\sim\eta}\E[Z\cdot V]
                 =c_\rho\,\Prof_N(\eta).
\end{equation}

\subsection{Recovering the curvature bound on the source}\label{local:source}

For this step we need $J_{y,z}=c_\rho I_N$ for only one pair.
Put $q=H_\xi p$, initially with $p$ bounded away from $0$ and $1$.
Cancelling $\dist_Y(y,z)$ in the upper bound of \eqref{eq:D} gives
$-\A I_N(q)\le I_N(q)$. To justify the chain rule without a
curvature bound, we use the fact that the range of $q$ stays
in a compact subinterval of $(0,1)$. We test the equation for
$q$ in space with $I_N'(q)\phi$, $\phi\in D(L)\cap L^\infty$,
and differentiate in the parameter in $L^1$. This gives
$\A I_N(q)=I_N''(q)\Gamma_\A(q)$ against bounded product tests.
These tests determine $L^1$ functions since we can approximate
any bounded spatial test $\phi$ in $L^2$ by $P_\eps\phi\in D(L)$
under a uniform bound. By \eqref{inv:model}, the upper bound is
therefore equivalent to
\begin{equation}\label{inv:gradient}
 \Gamma_\A(H_\xi p)\le
 \frac{I_N(H_\xi p)^2}{1+a I_N'(H_\xi p)^2}.
\end{equation}

We can write this as $\Gamma_\A(\mathcal T_N(q))\le1$, where
\[
 \mathcal T_N(p)=\int_{1/2}^p\frac{\sqrt{1+aI_N'(v)^2}}{I_N(v)}\dd v
 =\begin{cases}
   \Phi_{\rm G}^{-1}(p) & (N=\infty),\\
   a^{-1/2}\operatorname{arsinh}(-\sqrt a\,I_N'(p)) & (N<\infty).
 \end{cases}
\]
Extend the quotient in \eqref{inv:gradient} by zero at both endpoints.
By the spectral estimates of Section~\ref{sec:mult} and their heat
counterparts, both sides are continuous in $L^1$ at each
interior scale, so the bound holds at every such scale. Replacing
$p$ by $\eps+(1-2\eps)p$ and letting $\eps\downarrow0$ gives the
bound for all $0\le p\le1$, in particular for indicators.

Write $H=H_\xi$. To pass from sets to a variance estimate in
finite dimension, we use the radial derivative in \eqref{inv:gradient}
to modify $H$.
By \eqref{ext:warp},
\[
 \partial_r(H+\alpha\partial_r H)
 =(1-\alpha Nw'/w)\partial_r H-\alpha w^{-2}LH .
\]
As $w'/w\to1$ when $r\to\infty$, $\alpha=1/N$ cancels the leading coefficient
of $\partial_r H$. Accordingly set
\[
 A_0=1+a,\qquad
 \widetilde H=\begin{cases}H&N=\infty,\\ H+N^{-1}\partial_r H&N<\infty.\end{cases}
\]
In the variance estimate below, the term involving $H-\widetilde H$
supplies the radial contribution to the Bochner inequality.
We omit terms involving $N-2$ when $N=\infty$.

\begin{proposition}[Characterization by sets]\label{inv:source}
Fix any sequence of interior scales with $t\downarrow0$ for
$N=\infty$ or $r\to+\infty$ for $N<\infty$.
The following conditions are equivalent.
\begin{enumerate}[label=\textup{(\roman*)}]
 \item $X$ is $\RCD(K,N)$.
 \item At every interior scale \eqref{inv:gradient} holds for all
 measurable $0\le p\le1$.
 \item At each scale in the sequence \eqref{inv:gradient} holds
 for $p=\one_E$ for every Borel set $E$.
 \item At each scale in the sequence every bounded measurable $f$
 satisfies the reverse Poincar\'e inequality
 \begin{equation}\label{inv:variance}
  \frac{s^2}{A_0}\Gamma(Hf)+(N-2)\big((H-\widetilde H)f\big)^2
        \le \widetilde H(f^2)-(\widetilde Hf)^2 .
 \end{equation}
\end{enumerate}
\end{proposition}

\begin{proof}
Under (i), we apply Theorem~\ref{thm:comparison} to two points at unit distance
and obtain (ii) by the preceding calculation. Restricting to indicators
gives (iii).

\paragraph{From sets to variance.}
Assume (iii) and fix a scale in the sequence. In finite dimension
we use a rotationally invariant law to estimate the spatial and
radial derivatives together. Let $(R,Z)$ have density proportional
to $(1-R^2-Z^2)^{(N-3)/2}$ on the unit disk. The marginal density
of $R$ is proportional to $(1-R^2)^{(N-2)/2}$, so $R$ has
the law of $\sqrt a\,W/\sqrt{1+aW^2}$ for $W\sim\rho_1$.
The upper tail integral of $R$ at mass $p$ is
\[
 I_{\rm sph}(p)=\frac{I_N(p)}{N\sqrt a\sqrt{1+aI_N'(p)^2}}.
\]
Indeed the expression vanishes at zero and, by \eqref{inv:model},
its derivative is $\sqrt a\,I_N'(p)/\sqrt{1+aI_N'(p)^2}$, the
quantile of $R$ at $1-p$.

Fix a bounded $f$ and put $g=Hf$. We take the spatial derivative
in the direction of the gradient of $g$, writing
$D_g v=\Gamma(g,v)/\sqrt{\Gamma(g)}$ with value zero where
the denominator vanishes. For an indicator $p$, \eqref{inv:gradient}
then gives
\[
 \left|\left(\frac{s\,D_g Hp}{N\sqrt a},(H-\widetilde H)p\right)\right|
 \le I_{\rm sph}(Hp).
\]
Since $R\le1$, we have $|(H-\widetilde H)p|\le I_{\rm sph}(Hp)\le Hp$.
In particular $\widetilde Hp\ge0$ for every indicator. Approximation
by nonnegative simple functions in $L^2$ proves positivity of
$\widetilde H$, and $\widetilde H1=1$.

For real $\alpha,\tau$ put
\[
 D=\alpha s\,D_g H+\tau(H-\widetilde H),\qquad D_*=\alpha N\sqrt a\,R+\tau Z .
\]
Writing $-\ell \widetilde Hp=-\ell Hp+\ell(H-\widetilde H)p$ adds $\ell$ to the
coefficient of the second coordinate. Thus for either sign and $\ell\ge0$,
\begin{equation}\label{inv:tails}
 (\pm D-\ell \widetilde H)p\le \E\big[(\pm D_*-\ell(1-Z))_+\big].
\end{equation}
Indeed, by rotational invariance the upper tail integral of
$\pm D_*+\ell Z$ at mass $Hp$ is the length of its coefficient
vector times $I_{\rm sph}(Hp)$. This bounds
$(\pm D+\ell(H-\widetilde H))p$. Subtracting $\ell Hp$ and
maximizing over the mass proves \eqref{inv:tails}.
For $N=\infty$ take $\tau=Z=0$, $D=\alpha s\,D_g H$ and
$D_*=\alpha G$ with $G$ standard Gaussian. The same argument
applies since $I_\infty$ is the Gaussian upper tail integral.

For a constant $b$ take $p=\one_{\{\pm(f-b)>\ell\}}$ in
\eqref{inv:tails} with the corresponding sign. We integrate in
$\ell>0$ and add the two inequalities. Since $D1=0$, we obtain
\[
 Df-\tfrac12 \widetilde H((f-b)^2)
 \le \tfrac12\E\frac{D_*^2}{1-Z}
 =\tfrac12\left(A_0\alpha^2+\frac{\tau^2}{N-2}\right).
\]
The integration on the left is valid in $L^2$ since $D,\widetilde H$ are bounded
operators there at the fixed scale. On the right use
$\int_0^\infty(x-\ell w)_+\dd\ell=x_+^2/(2w)$ for $w>0$.

For finite $N$, we use
$\E[R^2\mid Z]=(1-Z^2)/N$ and
$(1-Z)/2\sim\operatorname{Beta}(N/2,N/2)$ to compute
$\E[R^2/(1-Z)]=1/N$ and $\E[Z^2/(1-Z)]=1/(N-2)$.
The mixed moment vanishes by symmetry.
We first take a common set of full measure for rational
$b,\alpha,\tau$. By continuity the inequality holds there for
all real parameters, so we can set $b=\widetilde Hf$ pointwise
and maximize in $\alpha,\tau$.
Since $D_g Hf=\sqrt{\Gamma(Hf)}$, we obtain \eqref{inv:variance}.

\paragraph{The dimension term.}
Assume (iv) and put $\eps=s^2$. To read off the Bochner inequality
we need terms of order $\eps^2$ in \eqref{inv:variance}. Yet $H$
need not have a second-order expansion in $\eps$. For instance,
at $K=0$, $N=3$ and $x=\sqrt{2\mu\eps}$ the radial equation gives
the multiplier $(1+x)e^{-x}$. Its cubic term is of order
$\eps^{3/2}$. This term cancels in the multiplier
$(1+x+x^2/3)e^{-x}$ of $\widetilde H$.

We can obtain the required expansion of $\widetilde H$ from the
first-order expansion of $H$ alone. Put $h=\sqrt{1+K\eps}$ and
$C_0=(1-a)^{-1}$. Near $\eps=0$ both models satisfy
\begin{equation}\label{inv:integral}
 A_0\big[\widetilde H-\Id+(h-1)H\big]
 =\int_0^\eps (L+A_0K)H(v)\,\frac{\dd v}{2h_v},
\end{equation}
where $H(v),h_v$ are evaluated at $s^2=v$. Indeed, for finite $N$
and $r$ near $+\infty$ we have $w'/w=h$, $\partial_r \eps=-2\eps h$ and
$\partial_{rr}H+Nh\partial_r H+(\eps/a)LH=0$. We differentiate
$\widetilde H=H+\partial_r H/N$ to eliminate the second derivative and obtain
\[
 A_0\partial_\eps \widetilde H=\frac{LH}{2h}-A_0(h-1)\partial_\eps H .
\]
For heat this follows from $\widetilde H=H$ and $\partial_\eps H=LH/(2h^2)$.
Adding $A_0\partial_\eps((h-1)H)$ to both sides and integrating
from zero gives \eqref{inv:integral} on $D(L)$, since $H,\widetilde H\to\Id$
by \eqref{ext:asympt} and the heat flow limit.

By \eqref{ext:leading} and commutation with $L$, for $f\in D(L^2)$
we have $Hf=f+C_0\eps Lf/2+o(\eps)$ in the graph norm of $L$.
Substituting into \eqref{inv:integral} and using $1+A_0 C_0=2C_0$, we obtain
\begin{equation}\label{inv:orders}
 L_\eps:=\frac{2A_0}\eps(\widetilde H-\Id),\qquad
 L_\eps f=Lf+\frac{C_0\eps}4(L^2-2KL)f+o(\eps)\quad\text{in }L^2 .
\end{equation}

With $\Gamma_D(f)=\tfrac12 D(f^2)-fDf$, \eqref{inv:variance} becomes
\begin{equation}\label{inv:forms}
 \Gamma_{L_\eps}(f)-\Gamma(Hf)\ge
 \frac \eps{4A_0}(L_\eps f)^2+\frac{A_0(N-2)}\eps\big((H-\widetilde H)f\big)^2 .
\end{equation}

Take $f,\phi\in D(L^2)$ with $\phi\ge0$ and $f,\phi,Lf,L\phi$ bounded.
To apply \eqref{inv:orders} without assuming $f^2\in D(L^2)$,
we use self-adjointness to move $L_\eps$ onto $\phi$ in the first term,
\[
 \int\phi\,\Gamma_{L_\eps}(f)\dd\mm
 =\tfrac12\langle L_\eps\phi,f^2\rangle-\langle L_\eps f,f\phi\rangle .
\]
In the same pairing we have
$\Gamma_{L^2}(f)=L\Gamma(f)+2\Gamma(f,Lf)+(Lf)^2$.
Indeed, replacing $L_\eps$ by $L^2$ on the right, we integrate by parts
using $fL\phi,\phi Lf,fLf\in W^{1,2}$. Here $L\Gamma(f)$ acts on
$\phi$ by integration of $\Gamma(f)$ against $L\phi$.
Since $\Gamma(Hf)=\Gamma(f)+C_0\eps\Gamma(f,Lf)+o(\eps)$ in $L^1$,
the left side of \eqref{inv:forms}, tested against $\phi$, is
\[
 \frac{C_0\eps}4\left\langle 2\Gamma_2(f)-2K\Gamma(f)+(Lf)^2,\phi\right\rangle+o(\eps),
 \qquad \Gamma_2(f)=\tfrac12 L\Gamma(f)-\Gamma(f,Lf).
\]

It remains to compare the coefficients of $(Lf)^2$. Factoring
out $C_0\eps/4$ on the right of \eqref{inv:forms}, we obtain
\[
 \frac{1}{A_0 C_0}
   +\frac{A_0(N-2)}{C_0}\big(C_0-1/A_0\big)^2
 =1+\frac2N ,
\]
with the second term omitted for heat. Indeed,
$(H-\widetilde H)f=(C_0-1/A_0)\eps Lf/2+o(\eps)$ in $L^2$
and $C_0-1/A_0=2C_0/N$. The term $(Lf)^2$ on the left cancels
the $1$. Dividing by $C_0\eps/2$ and letting $\eps\downarrow0$
along the given sequence, we obtain
\[
 \int_X\left(\tfrac12 L\phi\,\Gamma(f)-\phi\,\Gamma(f,Lf)\right)\dd\mm
 \ge\int_X\phi\left(K\Gamma(f)+\frac{(Lf)^2}N\right)\dd\mm .
\]

To extend the test class, let $0\le\phi\in D(L)$ with
$\phi,L\phi$ bounded and apply the inequality to
$(\Id-\eps L)^{-2}\phi$. These tests are nonnegative and converge
together with their Laplacians in $L^2$ under uniform bounds,
hence against all $L^1$ coefficients. For $f\in D(L)$ with
$Lf\in W^{1,2}$, first fix the resolvent parameter and approximate
$f$ in $L^2$ by bounded functions. The squared resolvent maps
$L^2$ continuously into $D(L^2)$ and sends bounded functions to
bounded functions with bounded Laplacian. We may therefore test
with $(\Id-\eps L)^{-2}f$, then let $\eps\downarrow0$ using strong
convergence in $D((-L)^{3/2})$.

For finite $N$ this is $\BE(K,N)$ in \cite[Definition~4.7]{EKS}.
The length, full-support and Sobolev-to-Lipschitz hypotheses give
Assumption~4.2 there, with the growth bound automatic for a probability
measure. Since $\Ch$ is quadratic, we can apply \cite[Theorem~7]{EKS} to obtain
$\RCD^*(K,N)$, hence $\RCD(K,N)$ by \cite[Corollary~1.2]{LiGlobal}.

For $N=\infty$ we have the test domain of
\cite[(2.22) and Corollary~2.3(i)]{AGS} for the form $2\Ch$.
In \cite[Corollary~4.18(ii)]{AGS} the metric and growth assumptions
hold on completing the Borel $\sigma$-algebra. Every Sobolev function
with weak gradient at most one has a $1$-Lipschitz representative,
unique among continuous representatives by full support. We thus obtain
$\mathrm L=\mathrm L_C$ and \textup{(ED.a)} there, hence
$\RCD(K,\infty)$.
\end{proof}

\subsection{Proof of the converse and its consequences}

\begin{proof}[Proof of Theorem~\ref{thm:characterization}]
Assume (i). In the given Euclidean coordinates, expansion of the squared
cost as in \eqref{inv:all} gives $\Prof_\rho=\sigma\Prof_N$.
For uniform $\omega$, $I_N'(\omega)$ has law $\rho_1$, so by
\eqref{intro:linear} we have $(1-a)\int_0^1(I_N')^2\dd p=1$.
Thus $c_\rho=\sigma$ in \eqref{local:scale}. Transporting the
observations by the isometry of $Y$, we obtain (ii) from
Theorem~\ref{thm:comparison}. Restriction to pairs gives (iii).

Conversely, assume (iii). Fix a bounded nonconstant Lipschitz
function $f$ on $X$. For every pair take $p=b+\eps f$ with
$0<b<1$ and $\eps$ sufficiently small. The lower bound gives
\eqref{inv:lower}. Lemma~\ref{inv:profile} and the construction
in Section~\ref{inv:reconstruct} identify $Y$ and $\rho$.
On one fixed pair the upper bound for all interior weights now
gives \eqref{inv:gradient}, hence $\RCD(K,N)$ by
Proposition~\ref{inv:source}.
\end{proof}

\begin{corollary}[Separate tests]\label{inv:separate}
In Theorem~\ref{thm:characterization} suppose $0<c_\rho<\infty$.
Fix one bounded nonconstant Lipschitz function $f$ on $X$ and
one pair of distinct points in $Y$. To deduce \textup{(i)}
of that theorem it suffices to test
\begin{enumerate}[label=\textup{(\roman*)}]
\item the lower bound on every pair for $p=b+\eps f$, for almost
every $b\in(0,1)$ along some sequence $\eps\downarrow0$ as in
Lemma~\ref{inv:profile},
\item the upper bound on the fixed pair for all $p$ with values
in compact subintervals of $(0,1)$.
\end{enumerate}
In particular, no geodesic target containing an isometric tripod
admits a squared Wasserstein energy with $0<c_\rho<\infty$ satisfying
the first test.
\end{corollary}

\begin{proof}
The proof of Theorem~\ref{thm:characterization} requires only these tests.
The first test alone embeds $Y$ isometrically in a Hilbert space.
Take three points on distinct arms of a tripod at the same positive
distance from the branch point. The branch point would be the
midpoint of every pair, which is impossible in a Hilbert space.
\end{proof}

Suppose the two tests of Corollary~\ref{inv:separate} hold for
$K>0$. Then $X$ is $\RCD(K,N)$ and $\Prof_\rho/c_\rho=\Prof_N$
in the recovered coordinates on $Y$. By \eqref{intro:bv},
\[
 \Prof_X(\eta)\ge \frac{\sqrt K}{c_\rho}\Prof_\rho(\eta)
 \qquad\text{for every }\eta\in\mathcal P_2(Y).
\]
For every measure-valued map of average $\eta$, the comparison at one scale in
Theorem~\ref{thm:scales} holds with $\Prof_\rho/c_\rho$ in place of
$\Prof_N$. These conclusions are independent of the choice of
coordinates, since variation is invariant under translations and
orthogonal transformations.

For a prescribed Euclidean model, a scalar estimate on sets suffices.

\begin{corollary}[From sets to maps]\label{inv:sets}
Let $X$ satisfy the assumptions of Theorem~\ref{thm:characterization}
on the source. Suppose that along a fixed sequence of scales
as in Proposition~\ref{inv:source}, \eqref{inv:gradient} holds
for $p=\one_E$ for every Borel set $E$. Then for every $n,m\ge1$,
\eqref{eq:D} holds in the sense of Theorem~\ref{thm:comparison}
for all measure-valued maps with $\bar u\in\mathcal P_2(\R^n)$ and all
$1$-Lipschitz maps $\Phi\colon\R^n\to\R^m$.

Suppose in addition that $2<N<\infty$ and $K=N-1$. Let
$g=\sum_{i=0}^{d+1}a_i\one_{E_i}$, where $d\ge1$, the $E_i$ form a
partition into sets of positive measure and the $a_i\in\R^{d+1}$
are affinely independent. If $\Delta_R(\delta_g)=0$ at some radius
$R>0$, there is a single map $Z\colon X\to\R^d$ with $Z_\#\mm=\rho_d$
such that for every $\eta\in\mathcal P_2(\R^d)$,
\[
 V_\mm(T_\eta\circ Z)=\Prof_X(\eta)=\sqrt{N-1}\,\Prof_N(\eta),
\]
where $T_\eta$ is the Brenier map from $\rho_d$ to $\eta$.
\end{corollary}

\begin{proof}
By Proposition~\ref{inv:source} the tests on sets imply
$\RCD(K,N)$ on $X$. Theorem~\ref{thm:comparison} now applies
in every dimension.

For the second assertion, translate the sites so that $a_0=0$.
This leaves the deficit in \eqref{obs:notation} unchanged.
Proposition~\ref{qu:general} with $k=d+1$ gives
$\dim\ker(-L-N)\ge d+1$, so we may take
the coordinates in \eqref{fin:common} of Corollary~\ref{qu:common}.
\end{proof}

\paragraph{Why the global profile does not suffice.}
Even a common coordinate giving minimizers for every scalar law
need not yield the curvature bound in Corollary~\ref{inv:sets}.

\begin{example}[The round profile without the Ricci bound]\label{ex:suspension}
For every $L>0$ there is a smooth metric $g$ on $\Sp^3$ with the
same volume form and isoperimetric profile as the unit round metric,
yet $\operatorname{Ric}_g(v,v)<-L$ for some $g$-unit vector $v$.

Write $g_0=\mathrm dr^2+s^2h$ in round polar coordinates, where
$s=\sin r$ and $h$ is the unit round metric on $\Sp^2$. For
$f\in C_c^\infty(0,\pi)$ put
\[
 F_r(\theta,\varphi)=(\theta,\varphi+f(r)\cos\theta),\qquad
 h_r=F_r^*h,\qquad g=\mathrm dr^2+s^2 h_r .
\]
The map $F_r$ rotates each latitude through an angle depending
smoothly on its height and preserves the area form $\mathrm d\sigma$ of $h$.
Thus $g=g_0$ near the poles and both volume forms are $s^2\dd r\dd\sigma$.

Away from the poles the projection onto $r$ is a Riemannian
submersion with round fibers of radius $s$. Thus the fiberwise
minimizers are caps with the same perimeter as for $g_0$. Normal
transport fixes angular coordinates and scales area by $(\sin r_2/\sin r_1)^2$.
These are the hypotheses of Morgan, Howe and Harman
\cite[Proposition~6 and Remark~7]{MHH}.
The singular fibers consist of two points of zero $\mathcal H^2$
measure. Cutting off $\epsilon$-neighborhoods of the
poles costs $O(\epsilon^2)$ in area, and the metric varies uniformly
on each remaining compact strip.

Replacing the slices of a smooth region by caps of equal area
about a fixed axis for $g_0$ preserves volume and does not increase
Minkowski perimeter. This equals area on the smooth boundary and
is bounded below on the new set by round isoperimetry.
Smooth approximation extends the lower bound to
every set of finite perimeter. The caps $\{r<t\}$ attain it at every
volume, so $I_g=I_{2,3}$ after normalization and \eqref{intro:ode}
holds with $K=2$, $N=3$ (for the forward comparison see
\cite{Bayle} and \cite{APPS}).

In fact $Z=-\sqrt2\cot r$ has law $\rho_1$ for $N=3$ by the radial
density proportional to $\sin^2r$. For every $\eta\in\mathcal P_2(\R)$
the increasing rearrangement $T_\eta(Z)$ has superlevel sets equal
up to null sets to caps about the opposite pole. Thus coarea as in
\eqref{intro:coarea} gives
$V_\mm(T_\eta\circ Z)=\Prof_X(\eta)=\sqrt2\,\Prof_3(\eta)$,
by truncation for unbounded maps.

The area form fixes the trace of the shape operator
$A=\cot r\,\Id+\tfrac12 h_r^{-1}\partial_r h_r$ at $2\cot r$.
Its trace-free part enters the radial Riccati equation,
\[
 \operatorname{Ric}_g(\partial_r,\partial_r)
 =-\partial_r\tr A-\tr(A^2)
 =2-\tfrac14\tr\big((h_r^{-1}\partial_r h_r)^2\big)
 =2-\tfrac12 f'(r)^2\sin^4\theta ,
\]
where we used $h_r=\mathrm d\theta^2+\sin^2\theta\,
(\mathrm d\varphi-f(r)\sin\theta\dd\theta)^2$.
For example, choose $f_k(r)=k^{-1}\chi(r)\sin(k^2(r-\pi/2))$
with $\chi\in C_c^\infty(0,\pi)$ equal to one near $\pi/2$.
The metrics converge uniformly to $g_0$, whereas at
$r=\theta=\pi/2$ the radial Ricci curvature is $2-k^2/2$.
\end{example}

\section{A curvature-dimension condition for convex energies}\label{sec:energy}

In the converse, squared distance differences gave coordinates
on $Y$. To recover the two-point profiles and the curvature of $X$
we used only \eqref{eq:D} and a common normalization. Which other
energies admit this comparison?

\subsection{The profile of a convex energy}

Keep the assumptions on $X$ and $Y$ of Section~\ref{sec:local},
with $K\in\R$ and $2<N\le\infty$. In place of a base measure take a
$W_2$-continuous function $E\colon\mathcal P_2(Y)\to\R$, convex under
linear mixtures, with
$|E(\nu)|\le C(1+\int_Y\dist_Y^2(y,o)\dd\nu(y))$ for some $o\in Y$.
Put
\[
 \Prof_E(\nu)=\int_Y E(\delta_y)\dd\nu(y)-E(\nu),\qquad
 J_{y,z}(p)=\frac{\Prof_E(p\delta_y+(1-p)\delta_z)}{\dist_Y(y,z)}
 \quad(y\ne z).
\]

Thus $E$ gives $\Prof_E$ directly on the target, whereas computing
$\Prof_X$ requires minimizing variation on the source. The growth
bound makes the affine term $W_2$-continuous. Hence $\Prof_E$ is
continuous and concave. It vanishes on point masses, so it is
nonnegative first on finite mixtures and then on all of $\mathcal P_2(Y)$.

We assume in addition that $J_{y,z}\in H^1_0(0,1)$ for every pair
and that $0<c_E<\infty$, where
\[
 c_E=\left((1-a)\sup_{y\ne z}\int_0^1 |J_{y,z}'(p)|^2\dd p\right)^{1/2}.
\]

\begin{definition}\label{def:energy}
We say that $(X,(Y,E))$ satisfies $\CDmv(K,N)$ if
\eqref{eq:D} holds with $\Prof_E/c_E$ in place of $\Prof_N$
for every measure-valued map $u$ with $\bar u\in\mathcal P_2(Y)$
and every $1$-Lipschitz map $\Phi\colon Y\to\R^m$, $m\ge1$.
Here $\Sval(x,\xi)=\Prof_E(v(x,\xi))/c_E$, with the strip
regularity and zero convention of Section~\ref{sec:forward}.
\end{definition}

Adding a continuous affine functional to $E$ leaves $\Prof_E$
unchanged, and positive rescaling cancels in $\Prof_E/c_E$.
For $E=E_\rho$, $\CDmv(K,N)$ is condition \textup{(ii)} of
Theorem~\ref{thm:characterization}.

\begin{corollary}\label{energy:necessary}
If $(X,(Y,E))$ satisfies $\CDmv(K,N)$, then $X$ is $\RCD(K,N)$
and for every $y,z\in Y$,
\[
 \Prof_E(p\delta_y+(1-p)\delta_z)
   =c_E\dist_Y(y,z)I_N(p) \qquad (0\le p\le1).
\]
\end{corollary}

\begin{proof}
For each $y\ne z$ we use $\Phi=\dist_Y(\cdot,z)$ in the lower
bound to obtain \eqref{inv:lower} with $c=c_E$ and $J=J_{y,z}$.
Since $J_{y,z}$ is concave and
$(1-a)\int_0^1(J_{y,z}')^2\dd p\le c_E^2$,
Lemma~\ref{inv:profile} gives $J_{y,z}=c_E I_N$.
On one pair with weights bounded away from $0$ and $1$, the
upper bound gives \eqref{inv:gradient} as in Section~\ref{local:source}.
We pass to indicators and apply Proposition~\ref{inv:source}.
\end{proof}

\subsection{An energy on a tripod}

Let $\mathcal T$ consist of three unit segments joined at $o$,
with the path metric. By Corollary~\ref{inv:separate}, no squared
Wasserstein energy with a non-Dirac base measure on $\mathcal T$
can satisfy $\CDmv(K,N)$. To construct an energy that does,
let $A_{i,s}$ be the part of arm $i$ beyond distance $s$ from $o$.
The cuts separating $y$ and $z$ trace the path between them, so
\[
 \dist_{\mathcal T}(y,z)=\sum_{i=1}^3\int_0^1
 |\one_{A_{i,s}}(y)-\one_{A_{i,s}}(z)|\dd s .
\]
We integrate the scalar profile over the same cuts and put
\[
 S_{\mathcal T}(\nu)=\sum_{i=1}^3\int_0^1 I_N(\nu(A_{i,s}))\dd s,\qquad
 E_{\mathcal T}(\nu)=3I_N(1/3)-S_{\mathcal T}(\nu).
\]

\begin{proposition}\label{energy:tripod}
For $2<N\le\infty$ and every $\RCD(K,N)$ source as above,
$(X,(\mathcal T,E_{\mathcal T}))$ satisfies
$\CDmv(K,N)$ with $\Prof_{E_{\mathcal T}}=S_{\mathcal T}$ and $c_{E_{\mathcal T}}=1$.
The refinement \eqref{eq:plus} also holds.
\end{proposition}

\begin{proof}
At each $s$ the three masses sum to at most one. By concavity of
$I_N$ and monotonicity on $[0,1/2]$, $S_{\mathcal T}\le3I_N(1/3)$
and $E_{\mathcal T}$ is convex. Bounded convergence gives continuity
since almost every cut has $\nu$-null boundary. As $S_{\mathcal T}$
vanishes on point masses, $\Prof_{E_{\mathcal T}}=S_{\mathcal T}$.
On a two-point law only the separating cuts contribute, each
giving $I_N(p)=I_N(1-p)$. Hence $J_{y,z}=I_N$ and $c_{E_{\mathcal T}}=1$.

We approximate the profile and the observation with the same cuts
$s_k=k/l$, $0\le k\le l$. Given a $1$-Lipschitz map
$\Phi\colon\mathcal T\to\R^m$, write $\Phi_i$ for its restriction
to arm $i$ in the distance coordinate. For $1\le k\le l$ put
\[
 v_{ik}=l(\Phi_i(s_k)-\Phi_i(s_{k-1})),\qquad
 \Psi_l(y)=\Phi(o)+l^{-1}\sum_{i,k}v_{ik}\one_{A_{i,s_k}}(y).
\]
Then $|v_{ik}|\le1$ and $|\Psi_l-\Phi|\le1/l$. For a measure-valued map $u$ put
$p_{ik}=u_\cdot(A_{i,s_k})$, $q_{ik}=H_\xi p_{ik}$,
$\Sval_{ik}=I_N(q_{ik})$ and $\Diss_{ik}=-\A\Sval_{ik}$. Write
\[
 \Sval_l=l^{-1}\sum_{i,k}\Sval_{ik},\qquad
 \Diss_l=l^{-1}\sum_{i,k}\Diss_{ik},\qquad
 \ell_l=l^{-1}\sum_{i,k} H_\xi I_N(p_{ik}).
\]

For each cut we apply Theorem~\ref{thm:comparison} to
$p_{ik}\delta_1+(1-p_{ik})\delta_0$ with the $1$-Lipschitz
observation $t\mapsto tv_{ik}$. Since
$H_\xi m_{\Psi_l}(u)=\Phi(o)+l^{-1}\sum v_{ik}q_{ik}$,
we have $0\le\Diss_l\le \Sval_l$ and, by the triangle inequality
and Cauchy--Schwarz,
\[
 \begin{aligned}
 \|\diff_{\A}(H_\xi m_{\Psi_l}(u),\sqrt a\,\Sval_l)\|_*
 &\le l^{-1}\sum_{i,k}
    \|\diff_{\A}(v_{ik}q_{ik},\sqrt a\,\Sval_{ik})\|_*\\
 &\le l^{-1}\sum_{i,k}\sqrt{\Sval_{ik}\Diss_{ik}}\le\sqrt{\Sval_l \Diss_l}.
 \end{aligned}
\]

The tails are monotone in $s$, so their compositions with $I_N$
are Riemann integrable. By bounded convergence,
$\Sval_l\to S_{\mathcal T}(H_\xi u)$ and
$\ell_l\to H_\xi S_{\mathcal T}(u)$ in $L^2$ on interior strips.
The means converge uniformly to $H_\xi m_\Phi(u)$. The bounds above
give weakly convergent subsequences of the dissipations and
differentials in $L^2$. As in Section~\ref{sec:approx}, the strong
limits identify the weak derivatives, and weak closedness gives
\eqref{eq:D}.

We can also sum \eqref{eq:plus} over the cuts, since
$x^{q_N}/y^{q_N-1}$ is convex and positively homogeneous of degree
one, with its lower semicontinuous extension at $y=0$. The correction
passes to the limit since $0\le\ell_l\le\Sval_l$.
\end{proof}

Since a Dirac base measure would give zero profile,
Corollary~\ref{inv:separate} rules out every squared Wasserstein
representation of $E_{\mathcal T}$, even up to positive rescaling
and addition of an affine functional.
For $K>0$ and Borel $f\colon X\to\mathcal T$, we integrate scalar
isoperimetry over the cuts to obtain
\[
 \sum_i\int_0^1\operatorname{Per}(f^{-1}A_{i,s})\dd s\ge\sqrt K\,S_{\mathcal T}(f_\#\mm).
\]

\subsection{The heat semigroup and finite sets of labels}

Can we test \eqref{eq:D} on a bounded number of labels? For heat
we can separate the gradient estimate for the observed mean from
the growth bound for the profile.

\Needspace{10\baselineskip}
\begin{proposition}[Semigroup characterization]\label{energy:semigroup}
Let $N=\infty$ and assume the interior strip regularity of
Definition~\ref{def:energy} for all measure-valued maps and observations.
Write $\widehat{\Prof}=\Prof_E/c_E$, $\Sval_t=\widehat{\Prof}(P_tu)$ and $f=m_\Phi(u)$.
Then $\CDmv(K,\infty)$ is equivalent to requiring that for all
$u,\Phi$ as above and $0<r<t$ we have almost everywhere
\begin{align}
 (P_t\widehat{\Prof}(u))^2+T_K(t)\|\diff_X P_t f\|_*^2
       &\le \Sval_t^2,\label{energy:mean}\\
 \frac{\Sval_t}{\sqrt{\beta_K(t)}}&\le
 P_{t-r}\frac{\Sval_r}{\sqrt{\beta_K(r)}} .\label{energy:growth}
\end{align}
\end{proposition}

\begin{proof}
Fix $0<\delta<t$ and put $\Psi_t(\tau)=P_{t-\tau}\Sval_\tau$.
We test the weak equation for $\Sval_\tau$ with $\chi(\tau)P_{t-\tau}\phi$,
$\chi\in C_c^\infty(0,t)$, $\phi\in D(L^2)$, approximating
in $C^1$ with values in $D(L)$ by finite sums of product tests.
We obtain
\[
 \Psi_t'(\tau)=P_{t-\tau}\Diss_\tau/T_K(\tau)
 \quad\text{in }L^2([\delta,t];L^2(X)).
\]
By strip regularity $\Psi_t\in W^{1,2}([\delta,t];L^2)$, so
we can differentiate $\Psi_t^2$ in $L^1$.

As in Section~\ref{sec:approx}, finite quantization and strong
continuity on the weights give continuity of $P_\tau u$ in the
integrated $W_2$ distance down to zero. By quadratic growth and
uniform integrability of the second moments, $\Sval_\tau$ is
continuous in $L^1$ with initial value $\widehat{\Prof}(u)$.
This suffices at zero, since along a sequence $\tau\downarrow0$
we have $\Psi_t(\tau)\to P_t\widehat{\Prof}(u)$ almost everywhere.

Assume \eqref{eq:D}. By Corollary~\ref{energy:necessary} the
source is $\RCD(K,\infty)$. We apply the gradient contraction
in \eqref{eq:G} to $P_\tau f$ for time $t-\tau$, then use
\eqref{eq:D} and Cauchy--Schwarz to obtain
\[
 e^{2K(t-\tau)}\|\diff_X P_t f\|_*^2
 \le (P_{t-\tau}\|\diff_X P_\tau f\|_*)^2
 \le \Psi_t(\tau)\Psi_t'(\tau)\le \Psi_t(\tau)^2/T_K(\tau).
\]
Since $\beta_K'(\tau)=2e^{-2K\tau}$,
$\Psi_t(\tau)^2-e^{2Kt}\beta_K(\tau)\|\diff_X P_t f\|_*^2$
is nondecreasing. Comparing its value at $t$ with the limit along
this sequence proves \eqref{energy:mean}. By
$\Diss_\tau\le\Sval_\tau$ we have $\Psi_t'\le\Psi_t/T_K(\tau)$.
Since $(\log\sqrt{\beta_K})'=1/T_K$, the ratio
$\Psi_t(\tau)/\sqrt{\beta_K(\tau)}$ is nonincreasing,
giving \eqref{energy:growth}.

Conversely, apply \eqref{energy:mean} to $P_{t-h}u$ for time $h$
and take $r=t-h$ in \eqref{energy:growth}. In both cases we use
\[
 \frac{\Sval_t-P_h\Sval_{t-h}}h=\frac1h\int_0^h P_v
 \left(\frac{\Diss_{t-v}}{T_K(t-v)}\right)\dd v
 \longrightarrow \frac{\Diss_t}{T_K(t)}
\]
strongly in $L^2$ on interior strips by continuity of time
translations and the heat flow. In \eqref{energy:mean} we multiply
this quotient by $(\Sval_t+P_h\Sval_{t-h})/2$. The product
converges in $L^1$, so $T_K(h)/(2h)\to1$ gives
$T_K(t)\|\diff_X P_t f\|_*^2\le\Sval_t\Diss_t$.
In \eqref{energy:growth} the quotient is bounded above by
$\Sval_t(1-\sqrt{\beta_K(t-h)/\beta_K(t)})/h$, which tends to
$\Sval_t/T_K(t)$. The difference quotient is nonnegative by
concavity of $\widehat{\Prof}$. Thus $0\le\Diss_t\le\Sval_t$
also on the zero set of $\Sval_t$.
\end{proof}

\paragraph{How many labels suffice?}
\begin{example}\label{energy:three}
Take $X=(\R,\gamma_1)$, $Y=\R$, $K=1$ and $N=\infty$.
Given an integer $m\ge2$, put $q=m+1$. Choose continuous
$\chi_i\colon\R\to[0,1]$, $1\le i\le q$, with disjoint supports
and $\chi_i(i)=1$. For $\eps>0$ put
\[
 G(\nu)=\left(\prod_{i=1}^q\int\chi_i\dd\nu\right)^{1/q},\qquad
 E_\eps(\nu)=\tfrac12 W_2^2(\gamma_1,\nu)+\eps(1-G(\nu)).
\]
The geometric mean is concave, so $E_\eps$ is convex under mixtures
with profile $\Prof_\infty+\eps G$. If the $u_x$ are supported on a
common set of at most $m$ labels, one factor vanishes even after
averaging. Thus $c_{E_\eps}=1$ and \eqref{eq:D} holds for all such measure-valued maps.

For $\Prof_\infty$, Theorem~\ref{thm:comparison} and
Proposition~\ref{energy:semigroup} give \eqref{energy:mean} for every
measure-valued map and observation. The square root on the left is a Euclidean
norm. Adding $\eps P_tG(u)$ to its first component increases it by
at most $\eps P_tG(u)\le\eps G(P_tu)$, so \eqref{energy:mean} persists.

For strip regularity put $p_i=P_t\int\chi_i\dd u_\cdot$. Unless a
factor vanishes identically, all are positive for $t>0$. By the
chain rule $G_t=G(P_tu)$ satisfies
$0\le(\partial_t-L)G_t\le G_t\sum_i|\nabla\log p_i|^2/q$.
This is bounded on interior strips by \eqref{inv:gradient}, since
$G_t\le p_i^{1/q}$ and $I_\infty(p)^2\lesssim p^2(1+|\log p|)$.

Let $f$ take the values $1,\ldots,q$ on successive intervals of
positive length with first and last cuts at $-d,d$, $d>0$. Put
$\eta=f_\#\gamma_1$, $u_t=P_t\delta_f$ and $b=1-e^{-2t}$.
Since $f$ is the increasing rearrangement, Theorem~\ref{thm:distribution}
with $U_0=0$ gives
$\int\Prof_\infty(u_t)\dd\gamma_1=\sqrt b\,\Prof_\infty(\eta)$.
All intervals have positive probability under the Gaussian of mean
$e^{-t}x$ and variance $b$. One outer interval is at distance at
least $d$ from the mean, so
$0<G((u_t)_x)\le\exp(-d^2/(2qb))$.

By invariance, \eqref{energy:growth} would make
\[
 \frac1{\sqrt b}\int\Prof_{E_\eps}(u_t)\dd\gamma_1
 =\Prof_\infty(\eta)+\frac{\eps}{\sqrt b}\int G(u_t)\dd\gamma_1
\]
nonincreasing in $t$. Yet it exceeds its limit at zero for every
$t>0$. Thus \eqref{energy:growth} and hence \eqref{eq:D} fail on
this $q$-valued map.
\end{example}



\begin{thebibliography}{99}
\small\raggedright
\setlength{\itemsep}{2.5pt}
\addcontentsline{toc}{section}{References}
\bibitem{ABSsets}
L. Ambrosio, E. Bru\`e and D. Semola,
Rigidity of the $1$-Bakry--\'Emery inequality and sets of finite perimeter in $\RCD$ spaces,
\emph{Geom. Funct. Anal.} \textbf{29} (2019), 949--1001.
\href{https://arxiv.org/abs/1812.07890v2}{arXiv:1812.07890v2}.

\bibitem{AFP}
L. Ambrosio, N. Fusco and D. Pallara,
\emph{Functions of Bounded Variation and Free Discontinuity Problems},
Oxford Mathematical Monographs, Oxford University Press, 2000.

\bibitem{AGS}
L. Ambrosio, N. Gigli and G. Savar\'e,
Bakry--\'Emery curvature-dimension condition and Riemannian Ricci curvature bounds,
\emph{Ann. Probab.} \textbf{43} (2015), 339--404.
\href{https://arxiv.org/abs/1209.5786}{arXiv:1209.5786}.

\bibitem{AGSch}
L. Ambrosio, N. Gigli and G. Savar\'e,
Calculus and heat flow in metric measure spaces and applications to spaces with Ricci bounds from below,
\emph{Invent. Math.} \textbf{195} (2014), 289--391.
\href{https://arxiv.org/abs/1106.2090}{arXiv:1106.2090}.

\bibitem{AHPT}
L. Ambrosio, S. Honda, J. W. Portegies and D. Tewodrose,
Embedding of $\RCD^*(K,N)$ spaces in $L^2$ via eigenfunctions,
\emph{J. Funct. Anal.} \textbf{280} (2021), 108968.
\href{https://arxiv.org/abs/1812.03712}{arXiv:1812.03712}.

\bibitem{AMiso}
L. Ambrosio and A. Mondino,
Gaussian-type isoperimetric inequalities in $\RCD(K,\infty)$ probability
spaces for positive $K$,
\emph{Rend. Lincei Mat. Appl.} \textbf{27} (2016), 497--514.
\href{https://doi.org/10.4171/RLM/745}{DOI}.

\bibitem{APPS}
G. Antonelli, E. Pasqualetto, M. Pozzetta and D. Semola,
Sharp isoperimetric comparison on non-collapsed spaces with lower Ricci bounds,
\emph{Ann. Sci. \'Ec. Norm. Sup\'er.} (4) \textbf{58} (2025), 1--52.
\href{https://doi.org/10.24033/asens.2601}{DOI}.
\href{https://arxiv.org/abs/2201.04916}{arXiv:2201.04916}.

\bibitem{BakryLedoux}
D. Bakry and M. Ledoux,
L\'evy--Gromov's isoperimetric inequality for an infinite dimensional
diffusion generator,
\emph{Invent. Math.} \textbf{123} (1996), 259--281.
\href{https://doi.org/10.1007/s002220050026}{DOI}.

\bibitem{Bayle}
V. Bayle,
A differential inequality for the isoperimetric profile,
\emph{Int. Math. Res. Not.} \textbf{2004} (2004), no.~7, 311--342.
\href{https://doi.org/10.1155/S1073792804130079}{DOI}.

\bibitem{Bertrand}
J. Bertrand, Prescription of Gauss curvature using optimal mass transport,
\href{https://arxiv.org/abs/1505.04821v1}{arXiv:1505.04821v1}.

\bibitem{BPPheat}
C. Brena, E. Pasqualetto and A. Pinamonti,
Sobolev and BV functions on RCD spaces via the short-time behavior of the heat kernel,
\emph{Commun. Contemp. Math.} \textbf{27} (2025), 2550002.
\href{https://doi.org/10.1142/S0219199725500026}{DOI}.

\bibitem{Brenier}
Y. Brenier, Polar factorization and monotone rearrangement of vector-valued functions,
\emph{Comm. Pure Appl. Math.} \textbf{44} (1991), 375--417.
\href{https://doi.org/10.1002/cpa.3160440402}{DOI}.

\bibitem{BPSboundary}
E. Bru\`e, E. Pasqualetto and D. Semola,
Rectifiability of the reduced boundary for sets of finite perimeter over $\RCD(K,N)$ spaces,
\emph{J. Eur. Math. Soc.} \textbf{25} (2023), 413--465.
\href{https://arxiv.org/abs/1909.00381v1}{arXiv:1909.00381v1}.

\bibitem{CMiso}
F. Cavalletti and A. Mondino,
Isoperimetric inequalities for finite perimeter sets under lower Ricci curvature bounds,
\emph{Rend. Lincei Mat. Appl.} \textbf{29} (2018), 413--430.
\href{https://doi.org/10.4171/RLM/814}{DOI}.

\bibitem{DPMS}
N. De Ponti, A. Mondino and D. Semola,
The equality case in Cheeger's and Buser's inequalities on $\RCD$ spaces,
\emph{J. Funct. Anal.} \textbf{281} (2021), 109022.
\href{https://arxiv.org/abs/2008.12358}{arXiv:2008.12358}.

\bibitem{EKS}
M. Erbar, K. Kuwada and K.-T. Sturm, On the equivalence of the entropic curvature-dimension condition and Bochner's inequality on metric measure spaces,
\emph{Invent. Math.} \textbf{201} (2015), 993--1071.
\href{https://arxiv.org/abs/1303.4382}{arXiv:1303.4382}.

\bibitem{Funano}
K. Funano, Eigenvalues of Laplacian and multi-way isoperimetric constants
on weighted Riemannian manifolds,
\href{https://arxiv.org/abs/1307.3919}{arXiv:1307.3919}.

\bibitem{GigliCalc}
N. Gigli, Lecture notes on differential calculus on $\RCD$ spaces,
\emph{Publ. Res. Inst. Math. Sci.} \textbf{54} (2018), 855--918.
\href{https://doi.org/10.4171/PRIMS/54-4-4}{DOI}.
\href{https://arxiv.org/abs/1703.06829}{arXiv:1703.06829}.

\bibitem{GHupper}
N. Gigli and B.-X. Han, Independence on $p$ of weak upper gradients on $\RCD$ spaces,
\emph{J. Funct. Anal.} \textbf{271} (2016), 1--11.
\href{https://arxiv.org/abs/1407.7350v1}{arXiv:1407.7350v1}.

\bibitem{GQ}
F. Galaz-Garc\'ia, M. Kell, A. Mondino and G. Sosa,
On quotients of spaces with Ricci curvature bounded below,
\emph{J. Funct. Anal.} \textbf{275} (2018), 1368--1446.
\href{https://doi.org/10.1016/j.jfa.2018.06.002}{DOI}.
\href{https://arxiv.org/abs/1704.05428}{arXiv:1704.05428}.

\bibitem{Gorbovickis}
I. Gorbovickis, Strict Kneser--Poulsen conjecture for large radii,
\href{https://arxiv.org/abs/1006.0531}{arXiv:1006.0531}.

\bibitem{HanJMPA}
B.-X. Han,
Rigidity of some functional inequalities on RCD spaces,
\emph{J. Math. Pures Appl.} \textbf{145} (2021), 163--203.
\href{https://doi.org/10.1016/j.matpur.2020.07.004}{DOI}.

\bibitem{HM}
S. Honda and I. Mondello, Sphere theorems for RCD and stratified spaces,
\emph{Ann. Sc. Norm. Super. Pisa Cl. Sci.} (5) \textbf{22} (2021), 903--923.
\href{https://doi.org/10.2422/2036-2145.201908_005}{DOI}.
\href{https://arxiv.org/abs/1907.03482}{arXiv:1907.03482}.

\bibitem{Holt}
K. M. Holt, Total nuclear variation and Jacobian extensions of total variation for vector fields,
\emph{IEEE Trans. Image Process.} \textbf{23} (2014), 3975--3989.
\href{https://doi.org/10.1109/TIP.2014.2332397}{DOI}.

\bibitem{Kanaan}
D. Kanaan, Convex polytopes from edge lengths and normal cone masses,
\href{https://hexagonmath.org/2612.08003v1}{Hexagon 2612.08003v1} (2026).

\bibitem{KMT}
J. Kitagawa, Q. M\'erigot and B. Thibert,
Convergence of a Newton algorithm for semi-discrete optimal transport,
\emph{J. Eur. Math. Soc.} \textbf{21} (2019), 2603--2651.
\href{https://arxiv.org/abs/1603.05579v2}{arXiv:1603.05579v2}.

\bibitem{Ketterer}
C. Ketterer, Cones over metric measure spaces and the maximal diameter theorem,
\emph{J. Math. Pures Appl.} \textbf{103} (2015), 1228--1275.
\href{https://arxiv.org/abs/1311.1307v3}{arXiv:1311.1307v3}.

\bibitem{Lavenant}
H. Lavenant, Harmonic mappings valued in the Wasserstein space,
\emph{J. Funct. Anal.} \textbf{277} (2019), 688--785.
\href{https://doi.org/10.1016/j.jfa.2019.05.003}{DOI}.

\bibitem{LiGlobal}
Z. Li, The globalization theorem for $\CD(K,N)$ on locally finite spaces,
\emph{Ann. Mat. Pura Appl.} (4) \textbf{203} (2024), 49--70.
\href{https://doi.org/10.1007/s10231-023-01352-9}{DOI}.
\href{https://arxiv.org/abs/2212.07962v2}{arXiv:2212.07962v2}.

\bibitem{LW}
H. Li and Y. Wei, $f$-minimal surface and manifold with positive
$m$-Bakry--\'Emery Ricci curvature,
\emph{J. Geom. Anal.} \textbf{25} (2015), 421--435.
\href{https://doi.org/10.1007/s12220-013-9434-5}{DOI}.
\href{https://arxiv.org/abs/1209.0895}{arXiv:1209.0895}.

\bibitem{LuWangWangXiaZhang}
C. Lu, Gaoming Wang, Guofang Wang, C. Xia and X. Zhang,
L\'evy--Gromov isoperimetric inequalities for clusters,
\href{https://arxiv.org/abs/2612.38858}{arXiv:2612.38858} (2026).

\bibitem{LuWangXiaZhang}
C. Lu, G. Wang, C. Xia and X. Zhang, Spherical and Euclidean multi-bubble problem: critical case,
\href{https://arxiv.org/abs/2612.11573v1}{arXiv:2612.11573v1} (2026).

\bibitem{LuNoise}
Z. Lu, Symmetry breaking and phase transitions in Gaussian noise stability,
\href{https://arxiv.org/abs/2612.31389v1}{arXiv:2612.31389v1} (2026).

\bibitem{MHH}
F. Morgan, S. Howe and N. Harman,
Steiner and Schwarz symmetrization in warped products and fiber bundles with density,
\emph{Rev. Mat. Iberoam.} \textbf{27} (2011), 909--918.
\href{https://doi.org/10.4171/RMI/657}{DOI}.
\href{https://arxiv.org/abs/0911.1938v1}{arXiv:0911.1938v1}.

\bibitem{MN}
E. Milman and J. Neeman,
The Gaussian double-bubble and multi-bubble conjectures,
\emph{Ann. of Math.} \textbf{195} (2022), 89--206.
\href{https://doi.org/10.4007/annals.2022.195.1.2}{DOI}.

\bibitem{MNstructure}
E. Milman and J. Neeman,
The structure of isoperimetric bubbles on $\R^n$ and $\Sp^n$,
\href{https://arxiv.org/abs/2205.09102}{arXiv:2205.09102}.

\bibitem{Sav}
G. Savar\'e, Self-improvement of the Bakry--\'Emery condition and Wasserstein contraction of the heat flow in $\RCD(K,\infty)$ metric measure spaces,
\emph{Discrete Contin. Dyn. Syst.} \textbf{34} (2014), 1641--1661.
\href{https://arxiv.org/abs/1304.0643}{arXiv:1304.0643}.

\bibitem{SturmMaps}
K.-T. Sturm, A semigroup approach to harmonic maps,
\emph{Potential Anal.} \textbf{23} (2005), 225--277.
\href{https://doi.org/10.1007/s11118-004-7740-z}{DOI}.

\bibitem{WangSullivan}
Z. Wang, Sullivan's multi-bubble isoperimetric conjecture and its spherical analogue (2026),
\href{https://arxiv.org/abs/2612.10723v1}{arXiv:2612.10723v1}.

\bibitem{WinterQuestion}
M. Winter, Is a convex polyhedron determined by its edge lengths and
angular defects? \href{https://mathoverflow.net/q/466455}{MathOverflow 466455} (2024).

\bibitem{XuMultiBubble}
Z.-F. Xu, The critical case of the spherical and Euclidean multi-bubble inequalities (2026),
\href{https://arxiv.org/abs/2612.13811v1}{arXiv:2612.13811v1}.

\end{thebibliography}
\end{document}